\documentclass[a4paper,oneside,11pt]{article}

\usepackage{amsmath,amssymb,amsthm}
\usepackage{mathtools}
\usepackage{graphicx}
\usepackage{geometry}
\usepackage{enumitem}
\usepackage{booktabs}
\usepackage{xcolor}
\usepackage{subcaption}
\usepackage[bookmarks,hypertexnames=false]{hyperref}
\usepackage{tikz}

\allowdisplaybreaks
\DeclareMathOperator{\sgn}{sgn}

\newcommand{\R}{\mathbb{R}}
\newcommand{\NSK}{Navier--Stokes--Korteweg}

\numberwithin{equation}{section}
\newtheorem{definition}{Definition}[section]
\newtheorem{theorem}{Theorem}[section]
\newtheorem{lemma}{Lemma}[section]
\newtheorem{proposition}{Proposition}[section]
\newtheorem{corollary}{Corollary}[section]
\newtheorem{remark}{Remark}[section]

\title{Admissible Phase-Transition Shocks of the van der Waals Euler Equations: Viscosity--Capillarity Kinetic Relations and Noncommuting Singular Limits}
\date{}
\author{Yazhou \textsc{Chen}$^1$,\quad Boqiang \textsc{L\"u}$^2$,\quad Xiaoding \textsc{Shi}$^{1*}$,\quad Xiaoping \textsc{Wang}$^3$ \\[3mm]
\scriptsize$^{1}$ College of Mathematics and Physics, Beijing University of
Chemical Technology, Beijing 100029, China\\
\scriptsize$^{2}$ School of Mathematics and Computer Science, Nanchang University, Nanchang 330031, Jiangxi, China\\
\scriptsize$^{3}$ School of Science and Engineering, The Chinese University of Hong Kong, Shenzhen, Guangdong 518055, China}

\begin{document}
\setlength{\emergencystretch}{2em}
\maketitle

\renewcommand{\thefootnote}{\fnsymbol{footnote}}
\footnotetext[1]{Corresponding author.\\
Email: chenyz@mail.buct.edu.cn (Y.~Chen), lvbq86@163.com (B.~L\"u),
shixd@mail.buct.edu.cn (X.~Shi), wangxiaoping@cuhk.edu.cn (X.~Wang).}

\begingroup\emergencystretch=2em
\begin{abstract}
We study the vanishing viscosity--capillarity limits of phase-transition traveling-wave profiles for the one-dimensional isothermal Navier--Stokes--Korteweg system with subcritical van der Waals pressure. For undercompressive shocks, taking viscosity to zero first and then capillarity yields the sharp-interface step shock, pointwise and in \(L^q_{\mathrm{loc}}\) for every \(1\le q<\infty\), with an explicit power-law convergence rate, whereas at zero capillarity no purely viscous connection joins the same end states. For classical shocks, the two iterated limits of a single two-parameter family do not commute: one order gives the step shock, while the other returns to the left state along a homoclinic orbit. These limits rest on a kinetic relation that, for the left states considered, selects a unique monotone speed at every positive viscosity, and on the small-viscosity and near-Maxwell asymptotics. The proofs use phase-plane shooting, the implicit function theorem, and energy estimates.
\end{abstract}
\endgroup

\medskip
\noindent\textbf{Keywords:} Compressible Navier--Stokes--Korteweg system;
van der Waals equation of state; viscous--capillary phase-transition shock
wave; viscosity--capillarity vanishing limits; sharp interface.

\noindent\textbf{AMS subject classifications:} 35Q35; 35B65; 76N10; 35M10;
35B40; 35C20; 76T10.

\section{Introduction}


\hspace{2em} In the modeling and simulation of two-phase flow, the physically admissible phase boundary is not determined by the inviscid equations alone: it is selected by the internal structure of the transition layer, supplied in numerical practice by artificial-viscosity or viscosity--capillarity regularizations. For the classical Euler equations, phase boundaries are sharp discontinuities satisfying the Rankine--Hugoniot conditions. For an ideal gas the pressure is strictly decreasing in the specific volume, the sound speed is real everywhere, and the system is strictly hyperbolic. A van der Waals fluid differs: below the critical temperature its isothermal pressure law is nonconvex and nonmonotone, with a local maximum and a local minimum. Hyperbolicity consequently fails on an intermediate spinodal interval, and the Riemann problem admits nonunique weak solutions for which the classical Lax entropy criterion is not a sufficient selection principle (Glimm~\cite{glimm1988}; Shearer~\cite{shearer1986}). The precise spinodal, Maxwell, and hyperbolic regions are defined below.

This nonuniqueness has a physical basis: phase boundaries have finite thickness, of the order of a few molecular diameters, and the internal structure of the transition layer determines the admissible discontinuity; an inviscid model does not resolve it. Viscosity alone does not suffice. In the Lagrangian setting pure viscosity gives a chord condition---the isotherm must lie strictly on one side of the Rankine--Hugoniot chord---which fails near the Maxwell line (defined below), where the chord crosses the isotherm at an intermediate equilibrium, so no monotone traveling wave connects the coexisting states~\cite{slemrod1983}. A liquid--vapor interface carries surface tension, a capillarity effect rather than a dissipative one; viscosity cannot supply the interfacial free energy needed to select an undercompressive boundary.

The Navier--Stokes--Korteweg (NSK) equations add a capillarity stress to the momentum equation. In Eulerian coordinates its divergence reduces to $\sigma\rho\nabla\Delta\rho$, a third-order spatial derivative that resists abrupt density changes and replaces the sharp Euler discontinuity by a finite, smooth transition layer, a diffuse interface. The capillarity stress has a physical basis: van der Waals and Korteweg derived a density-gradient stress, and Dunn--Serrin~\cite{dunnserrin1985} gave a thermodynamically consistent derivation through the notion of interstitial working; their entropy inequality provides the thermodynamic basis for the NSK model.
We now consider the isothermal barotropic NSK model in detail:
\begin{equation}
\begin{cases}
\rho_t+\operatorname{div}(\rho\mathbf{u})=0,\\[2mm]
(\rho\mathbf{u})_t+\operatorname{div}(\rho\mathbf{u}\otimes\mathbf{u})
+\nabla p(\rho)
-\nu_1\Delta\mathbf{u}
-(\nu_1+\nu_2)\nabla\operatorname{div}\mathbf{u}
=\sigma\rho\nabla\Delta\rho.
\end{cases}
\end{equation}
Here $\rho$ denotes the mass density and $\mathbf{u}$ the flow velocity. The
parameters $\nu_1>0$ and $\nu_2$ are the shear and bulk viscosity
coefficients, satisfying the thermodynamic constraint
$\nu_2+\frac{2\nu_1}{d}\ge0$, where $d$ is the spatial dimension; $\sigma>0$ is the capillarity coefficient, which measures the strength of the surface-tension stress in the Korteweg term and sets the thickness of the diffuse interface; and $p$ is the pressure. Under the isothermal assumption, the pressure is given by the van der Waals
equation of state \cite{vanwaals1873},
\begin{equation}
 p(v)=\frac{R\theta}{v-b}-\frac{a}{v^2},
\label{eq:vdw_p}
\end{equation}
where $v=1/\rho$ denotes the specific volume, $\theta>0$ the absolute
temperature, held fixed by the isothermal assumption, $R>0$ the gas
constant, and $a>0$ and $b>0$ the parameters measuring the intermolecular attractive
forces and the excluded molecular volume, respectively.

\begin{figure}[htbp]
\centering
\includegraphics[width=0.7\textwidth]{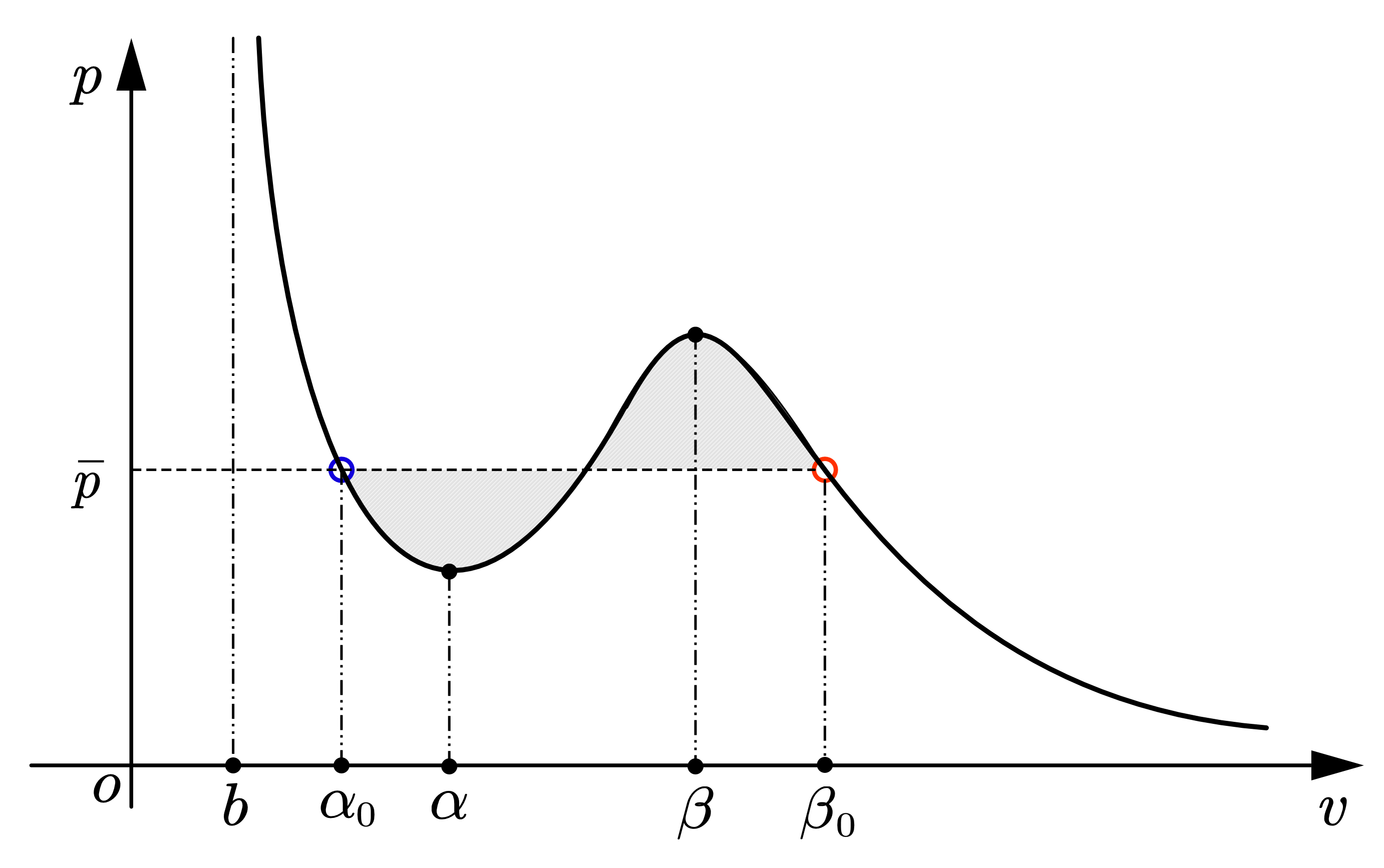}
\caption{van der Waals $p$-$v$ isotherm}
\label{fig:vdw-pv}
\end{figure}

Monotonicity of the pressure in $v$ separates classical from phase-transition behavior. For an ideal gas, $p(v)=R\theta/v$, so $p'(v)<0$ everywhere: the sound speed is real, the Euler system is strictly hyperbolic, and the classical theory applies. The van der Waals pressure is monotone decreasing in $v$ above the critical temperature $\theta_c=\frac{8a}{27Rb}$, where the fluid behaves like an ideal gas and no phase transition occurs; for $0<\theta<\theta_c$, the isotherm develops a local maximum and a local minimum.

Phase transitions below the critical temperature are common: carbon dioxide, whose critical temperature is about $31\,^\circ$C, liquefies under isothermal compression at room temperature, and the vapor cone around a supersonic aircraft forms when water vapor condenses in the cooled low-pressure region. The interval between these two extrema is the spinodal zone, in which a homogeneous state is unstable and separates into coexisting liquid and vapor phases.

Denoting by $\alpha<\beta$ the two distinct real roots of $p'$ (the
spinodal points), we define the spinodal interval
\begin{equation}
\Omega_{\mathrm{spinodal}}:=(\alpha,\beta),
\label{eq:spinodal}
\end{equation}
also
referred to as the spinodal zone or the mechanically unstable region, on
which $p'(v)>0$ and the homogeneous phase is mechanically unstable (see Figure~\ref{fig:vdw-pv}; see also the original van der Waals treatment~\cite{vanwaals1873}). We also restrict the pressure to positive values, $p(v)>0$ for all $v>b$; a negative pressure would place the fluid in tension rather than compression, a regime we do not consider here.
A direct calculation gives the lower bound
$\theta_{*}=a/(4bR)$, below which the isotherm becomes negative on a subset of
$v>b$; under this restriction, throughout this paper we take
\begin{equation}\label{thetarange}
\theta_{*}=\frac{a}{4bR}<\theta<\theta_c=\frac{8a}{27Rb}.
\end{equation}
The pressure then satisfies the monotonicity conditions
\begin{equation}
p'(v)<0\quad\text{for }v\in(b,\alpha)\cup(\beta,+\infty),
\qquad
p'(v)>0\quad\text{for }v\in(\alpha,\beta).
\end{equation}
The interval $(\alpha,\beta)$ is important
in the mathematical theory of propagating phase boundaries; see
Slemrod~\cite{slemrod1983}. There exists a unique Maxwell coexistence state $(\alpha_0,\beta_0,\bar p)$ (see Figure~\ref{fig:vdw-pv}), determined by the equal-area construction of Maxwell~\cite{Maxwell1875}, satisfying
\begin{equation}
p(\alpha_0)=p(\beta_0)=\bar p,
\qquad
\int_{\alpha_0}^{\beta_0}(\bar p-p(v))\,dv=0,
\end{equation}
with $b<\alpha_0<\alpha<\beta<\beta_0$.
By the equal-area construction, the horizontal
line $\bar p$ (the Maxwell line) cuts the isotherm into two lobes of equal
area, so that the coexistence pressure balances the free energies of the two
phases. The interval between the two coexistence states,
\(\Omega_{\mathrm{Maxwell}}:=(\alpha_0,\beta_0)\),
is called the Maxwell region~\cite{Maxwell1875}. It consists of the mechanically unstable spinodal
zone $(\alpha,\beta)$ introduced above, together with the metastable intervals
$(\alpha_0,\alpha)\cup(\beta,\beta_0)$ of superheated liquid and supercooled
vapor; see the numerical studies of Hsieh--Wang~\cite{hsiehwang1997} and
He--Liu--Shi~\cite{heliushi2018}, and Figure~\ref{fig:vdw-pv}.

Following the terminology of the theory of the Euler equations, we
refer to
\(\Omega_{\mathrm{hyp}}:=(b,\alpha)\cup(\beta,+\infty)\)
as the \emph{hyperbolic region}: on $\Omega_{\mathrm{hyp}}$ we have
$p'(v)<0$, the sound speed $\sqrt{-p'(v)}$ is real, and the inviscid
Euler system is hyperbolic. On the spinodal interval
$\Omega_{\mathrm{spinodal}}=(\alpha,\beta)$ of \eqref{eq:spinodal} we
have $p'(v)>0$, the sound speed is not real, and hyperbolicity is
lost; thus $\Omega_{\mathrm{spinodal}}$ is exactly the mechanically
unstable zone introduced above, while $\Omega_{\mathrm{hyp}}$ consists
of the hyperbolic liquid and vapor branches, including both their stable and metastable parts.

For Korteweg-type compressible systems the existence theory has two strands. Locally near a constant state, Danchin--Desjardins proved well-posedness in critical Besov-type spaces for a general pressure law, including nonhyperbolic regimes with spinodal points \cite{danchindesjardins2001}; Kobayashi--Tsuda obtained global existence and time-decay estimates under the critical condition that the pressure derivative vanishes at the reference state \cite{kobayashitsuda2021}. For a strictly monotone pressure ($p'<0$), global smooth solutions near a stable equilibrium were further established in \cite{hattorili1996,songxu2023}, and multidimensional large-data strong solutions were proved under special structural (Bohm-type) assumptions and parameter restrictions in \cite{guhuangmengzhou2026}. None of these results addresses a nonmonotone van der Waals law together with whole-line traveling-wave selection and sharp-interface limits.

The nonmonotone van der Waals law is the setting in which phase transitions occur. In the inviscid regime, mixed-type Riemann problems were studied for a van der Waals fluid \cite{hattori1986} and for systems of conservation laws of mixed type \cite{shearer1986,hsiao1990}, with the general hyperbolic-wave background presented in \cite{glimm1988}; the selection of admissible waves through a limiting artificial viscosity was developed in \cite{slemrod1989,fan1992}. For Korteweg capillarity, nonisothermal dynamic phase transitions were treated in \cite{grinfeld1989}, and smooth solutions without an increasing-pressure law, which allow the nonmonotone case, in \cite{huanghongshi2020}.

Traveling-wave admissibility was initiated by Slemrod~\cite{slemrod1983,slemrod1984}: in the Lagrangian setting pure viscosity gives a chord condition that fails near the Maxwell line, whereas Korteweg capillarity reduces the traveling wave to a damped Newtonian system for which phase-plane and shooting arguments yield a unique speed and right state together with the entropy inequality. The variational and viscosity--capillarity developments of \cite{carrgurtinslemrod1984,haganslemrod1983} assume constant capillarity and monotone profiles; more recently, \cite{giga2025} studied periodic traveling waves with and without phase transitions. Further existence and stability results are given in \cite{thanh2014,zhang2007,zumbrun2000,hoffkhodja1993}. The orbit theory for general damping coefficients, covering monotone and multi-turn connections, is due to \cite{bedjaoui2005}; in their hyperbolic-elliptic model the kinetic function is non-monotone and multivalued, whereas for the physical NSK system we prove a strictly monotone kinetic relation that selects a unique speed at every positive viscosity (Corollary~\ref{cor:kinetic}). The scalar diffusive--dispersive theory is developed in \cite{laforest2026}. Near the Maxwell line, \cite{benzoni1999} proved nonuniqueness via a five-dimensional augmented system and the dynamic-pressure implicit-function argument of Lin~\cite{lin1990}; further subsonic phase-boundary results are in \cite{benzoni1999subsonic,wangxin2003}.

A central theme of this paper is the singular limit that identifies an admissible Euler shock with the limit of an NSK traveling wave as $\mu$ and $\sigma$ vanish. Related limits are reached in different settings: variationally, the energy minimizers of a finite-interval phase-transition model converge to the Maxwell single-interface solution as capillarity vanishes \cite{carrgurtinslemrod1984}; for strong solutions under a monotone pressure, a global vanishing-capillarity argument in critical Besov spaces recovers the Navier--Stokes solution rather than an Euler discontinuity \cite{xiexu2026}. For scalar nonconvex diffusive--dispersive models, the order in which the diffusion and dispersion parameters disappear selects the limit, including the homoclinic turning orbit \cite{lefloch2002,laforest2026,bedjaoui2005}; the phase-plane classification of \cite{laforest2026} remains confined to scalar equations. In this paper the noncommuting iterated limits are lifted to the density-dependent, variable-coefficient NSK system: we give an explicit phase-plane construction of the single and sharp-interface limits and the two iterated limits, with limiting profiles and quantitative rates, including the noncommutation for a classical wave (Theorems~\ref{thm:under-forward}--\ref{thm:classical-limits}).

Time-asymptotic stability is a separate question, in which the traveling wave is taken as given and the time evolution of perturbations is studied. For a monotone pressure on the stable liquid branch ($p'<0$, $p''>0$), convergence to a viscous-dispersive shock and to a composite rarefaction-shock wave was established in \cite{han2024,han2025}; for a van der Waals fluid, the dynamic stability of periodic coexisting-phase admissible solutions was proved in \cite{chenheniupengshi2026b}. These results are confined to the pressure laws and wave strengths they assume and do not address the whole-line existence or the analysis of profile limits of \eqref{eq:NSK}.

The motivation of this paper is that the spinodal zone makes the inviscid Riemann problem nonunique and the Lax criterion insufficient to select the undercompressive phase boundary, so admissibility must be selected by the internal structure of the viscous--capillary traveling waves. In this paper we study phase-transition shock waves of the \NSK{} system with the van der Waals pressure \eqref{eq:vdw_p}, that is, traveling-wave profiles connecting the liquid and vapor states across the spinodal zone. The analysis addresses three questions: which criterion replaces the Lax condition for an undercompressive wave, which monotone connection is selected at fixed viscosity, and what the singular limits are as $\mu,\sigma\to0$.

\section{Problem formulation and traveling-wave reduction}

\hspace{2em}This section formulates the traveling-wave reduction in Lagrangian
coordinates: we fix the end states, introduce the Rayleigh line and its
signed-area potential, and reduce the problem to the damped Newtonian
system ($\sigma>0,\mu>0$) and its Hamiltonian counterpart
($\sigma>0,\mu=0$). In Lagrangian coordinates, with the specific volume
$v=1/\rho$ and the particle velocity $u$, the one-dimensional
Navier--Stokes--Korteweg system reads
\begin{equation}\label{eq:NSK}
\begin{cases}
v_t-u_x=0,\\[2mm]
u_t+p(v)_x
=\mu\left(\dfrac{u_x}{v}\right)_x
+\sigma\left(-\dfrac{v_{xx}}{v^5}+\dfrac{5v_x^2}{2v^6}\right)_x,
\end{cases}
\end{equation}
where $\mu=2\nu_1+\nu_2$ is the effective one-dimensional viscosity.
We consider the Cauchy problem for \eqref{eq:NSK} with initial data
\[(v,u)(x,0)=(v_0,u_0)(x),\] satisfying
\begin{equation}
\lim_{x\to\pm\infty}(v_0,u_0)(x)=(v_\pm,u_\pm).
\end{equation}

Throughout this paper we assume that the end states $(v_-,u_-)$ and $(v_+,u_+)$ satisfy the \emph{Rankine--Hugoniot condition}
\begin{equation}\label{eq:rankine-hugoniot}
u_+-u_-+s(v_+-v_-)=0,\qquad p(v_+)-p(v_-)=s(u_+-u_-),
\end{equation}
for some wave speed $s\in\mathbb{R}$, and that the end states are ordered by
\begin{equation}\label{inequality:v}
v_+>\beta>\alpha>v_-.
\end{equation}
We refer to \eqref{inequality:v} as the \emph{phase-transition condition}: the end states lie on opposite sides of the spinodal interval $(\alpha,\beta)$, namely $v_-$ in the liquid region and $v_+$ in the vapor region, so that any connecting phase-transition shock wave must cross the mechanically unstable zone.

The traveling-wave equation is invariant under the reflection
\begin{equation}
\widetilde V(\xi)=V(-\xi),\qquad
\widetilde U(\xi)=-U(-\xi),\qquad
\widetilde s=-s,
\label{eq:reflection}
\end{equation}
which interchanges the left and right end states and reverses the sign of the speed. For the monotone shooting construction in Section~\ref{sec:fixedvisc} we focus on liquid-left profiles with positive speed; reflection gives the corresponding vapor-left profiles with negative speed. Liquid-left negative-speed profiles are not covered by this reflection: they form a separate branch, treated near the Maxwell state in Theorem~\ref{thm:degenerate}, and reflection preserves the number of turns of a profile.

\medskip
Setting
\begin{equation}\label{eq:F}
F(\zeta;s):=s^2(\zeta-v_-)+p(\zeta)-p(v_-),\qquad\forall\zeta\in(b,+\infty),
\end{equation}
we have $F(\zeta;s)=p(\zeta)-p_R(\zeta;s)$, where
\begin{equation}
p_R(\zeta;s):=p(v_-)-s^2(\zeta-v_-)
\end{equation}
is the \emph{Rayleigh line} with slope $-s^2$ (see Courant--Friedrichs~\cite{courantfriedrichs1948}). By the Rankine--Hugoniot condition \eqref{eq:rankine-hugoniot}, the vapor end state lies on the Rayleigh line. We also introduce the associated potential
\begin{equation}
\Phi(v;s):=\int_{v_-}^{v}F(\zeta;s)\,d\zeta,
\label{eq:PhiDef}
\end{equation}
so that $\Phi$ is the signed area between the isotherm and the Rayleigh line. 
These algebraic conditions characterize the end states and the wave speed; we next reduce the traveling-wave problem to a planar dynamical system. We seek traveling-wave solutions of the form
\[
u(x,t)=U_\mu(\xi),\qquad v(x,t)=V_\mu(\xi),\qquad \xi=x-st.
\]
Substituting the traveling-wave ansatz into \eqref{eq:NSK}, the mass equation gives
\[
U_\mu=-sV_\mu+u_-+sv_-.
\]
Integrating the momentum equation once and using the far field at
$\xi=-\infty$, together with the definition \eqref{eq:F} of $F$, yields
\[
\sigma\left(-\frac{V_\mu''}{V_\mu^5}+\frac{5(V_\mu')^2}{2V_\mu^6}\right)
=F(V_\mu;s)+\frac{\mu s}{V_\mu}V_\mu'.
\]
For $\sigma>0$, solving this identity for $V_\mu''$ gives
\begin{equation}\label{eq:twODE}
\displaystyle V_\mu''=\frac{5}{2}\frac{(V_\mu')^2}{V_\mu}
-\frac{V_\mu^5}{\sigma}F(V_\mu;s)
-\frac{\mu s}{\sigma}V_\mu^4V_\mu'.
\end{equation}
For $\sigma=0$, the identity before division reduces instead to the first-order equation $(\mu s/V_\mu)V_\mu'=-F(V_\mu;s)$, which is the purely viscous layer treated below. Here and in what follows, a prime on a traveling-wave profile such as $V$ denotes differentiation with respect to $\xi$; a prime on $F$ or $p$ denotes differentiation with respect to the specific-volume variable with $s$ held fixed, so that $F'(V;s)=s^2+p'(V)$. The equation is considered together with the end states
\begin{equation}
\lim_{\xi\rightarrow\pm\infty}V_\mu(\xi)=v_\pm.
\end{equation}
Eliminating $u_+-u_-$ from \eqref{eq:rankine-hugoniot} yields the scalar Rankine--Hugoniot condition at the right end state,
\begin{equation}\label{eq:RH}
F(v_+;s)=0.
\end{equation}
To eliminate the quasilinear term in \eqref{eq:twODE}, we first introduce
\begin{equation}\label{eq:eta}
\eta_\mu=V_\mu^{-5/2}V_\mu',
\end{equation}
and then reparametrize the independent variable. Since $V_\mu>0$, we may define
\begin{equation}\label{eq:ydef}
dy:=V_\mu^{5/2}\,d\xi,
\qquad\text{and write}\qquad
\dot{\ }:=\frac{d}{dy}.
\end{equation}
Since $dy/d\xi=V_\mu^{5/2}>0$, the map $\xi\mapsto y$ is strictly increasing. Moreover, along the monotone heteroclinic orbits considered here, $V_\mu$ stays in a compact subinterval of $(0,\infty)$, hence $y\to\pm\infty$ if and only if $\xi\to\pm\infty$. A direct computation gives
\[
\dot V_\mu=V_\mu^{-5/2}V_\mu'=\eta_\mu,\qquad
\dot\eta_\mu
=V_\mu^{-5/2}\eta_\mu'
=-\frac1\sigma F(V_\mu;s)
-\frac{\mu s}{\sigma}V_\mu^{3/2}\eta_\mu,
\]
where the second identity uses \eqref{eq:twODE}. Hence, for $\sigma>0$, \eqref{eq:twODE} is equivalent to the damped Newtonian system
\begin{equation}\label{eq:2Dsystem}
\begin{cases}
\dot V_\mu=\eta_\mu,\\[4pt]
\dot\eta_\mu=-\dfrac{1}{\sigma}F(V_\mu;s)
-\dfrac{\mu s}{\sigma}\,V_\mu^{3/2}\,\eta_\mu.
\end{cases}
\end{equation}
We consider this system together with the end states
\begin{equation}
\lim_{y\rightarrow\pm\infty}\big(V_\mu(y),\eta_\mu(y)\big)=(v_\pm,0),
\label{eq:2DsystemBC}
\end{equation}
so that a heteroclinic orbit of \eqref{eq:2Dsystem} from $(v_-,0)$ to
$(v_+,0)$ is precisely a solution of \eqref{eq:2Dsystem} that satisfies
the boundary conditions \eqref{eq:2DsystemBC}.
For brevity, we write $\eta$ for $\eta_\mu$ whenever the dependence on
$\mu$ is clear from the context.

\medskip
Further, we consider the inviscid capillary system obtained from \eqref{eq:NSK} by setting $\mu=0$, the Euler--Korteweg system
\begin{equation}\label{eq:EK}
\begin{cases}
v_t-u_x=0,\\[2mm]
u_t+p(v)_x
=\sigma\left(-\dfrac{v_{xx}}{v^5}+\dfrac{5v_x^2}{2v^6}\right)_x,
\end{cases}
\end{equation}
A traveling wave of speed $s$ again has the form
\begin{equation}
  v=V(\xi),\ \ \  u=U(\xi),\qquad \xi=x-st.
\end{equation}
Repeating the same integrations as above, the mass equation gives $U=-sV+u_-+sv_-$, and integrating the momentum equation once and using the far field at $\xi=-\infty$ yields the second-order equation
\begin{equation}
\displaystyle V''=\frac{5}{2}\frac{(V')^2}{V}
-\frac{V^5}{\sigma}\,F(V;s),
\label{eq:vode}
\end{equation}
with $F(V;s)=s^2(V-v_-)+p(V)-p(v_-)$, and the same end states $\displaystyle\lim_{\xi\to\pm\infty}V(\xi)=v_\pm$.
Using the same changes of variables \eqref{eq:eta} and \eqref{eq:ydef}, namely $\eta=V^{-5/2}V'$ and $dy=V^{5/2}\,d\xi$, a direct computation gives the Hamiltonian system
\begin{equation}
\begin{cases}
\displaystyle \dot V=\eta,\\
\displaystyle \dot\eta=-\frac{1}{\sigma}F(V;s),
\end{cases}
\label{eq:ham}
\end{equation}
with the same end states $\displaystyle\lim_{y\to\pm\infty}(V,\eta)=(v_\pm,0)$ and the Hamiltonian energy
\begin{equation}\label{H}
  H(V,\eta;s):=\frac12\eta^2+\frac1\sigma\Phi(V;s),
\end{equation}
where $\Phi$ is defined in \eqref{eq:PhiDef}. For a solution of the damped system \eqref{eq:2Dsystem} one has
\[
\frac{d}{dy}H(V_\mu,\eta_\mu;s)
=-\frac{\mu s}{\sigma}V_\mu^{3/2}\eta_\mu^2,
\qquad\text{(see Lemma~\ref{lem:energy})}
\]
whereas for a solution of the Hamiltonian system \eqref{eq:ham} the right-hand side vanishes. The equilibria of both systems are precisely the roots of $F(V;s)=0$, i.e.\ the states on the Rayleigh line, so the end states again satisfy the Rankine--Hugoniot condition.

\medskip
\begin{definition}\textbf{[Phase-transition shock wave]}\label{def:vcp-shock}
Fix $\sigma\geq0$ and $\mu\geq0$ with $(\sigma,\mu)\neq(0,0)$. When $\mu=0$ the governing system is the Euler--Korteweg system \eqref{eq:EK}, and when $\mu>0$ it is the Navier--Stokes--Korteweg system \eqref{eq:NSK}; for $\sigma=0<\mu$ the capillarity term is absent and a wave of this type is a purely viscous layer. A phase-transition shock wave with speed $s\in\mathbb{R}$ is a traveling-wave solution of the corresponding system,
\[
(v,u)(x,t)=(V,U)(\xi),\qquad \xi=x-st,
\]
where $(V,U)\in C^\infty(\mathbb{R})$, $V>b$, and
\[
\lim_{\xi\to\pm\infty}(V,U)(\xi)=(v_\pm,u_\pm),
\]
with the end states $(v_\pm,u_\pm)$ satisfying the Rankine--Hugoniot conditions \eqref{eq:rankine-hugoniot} and the phase-transition condition \eqref{inequality:v}. Such a wave is called a \emph{capillarity phase-transition shock} when $\mu=0$, a \emph{viscous--capillary phase-transition shock} when $\mu>0$ and $\sigma>0$, and a \emph{purely viscous phase-transition shock} when $\sigma=0<\mu$.
\end{definition}

\medskip
At the hyperbolic end states $p'(v_\pm)<0$, where the Lagrangian sound speed $c(v):=\sqrt{-p'(v)}$ takes the positive values $c_\pm:=c(v_\pm)=\sqrt{-p'(v_\pm)}$, we single out the undercompressive waves, following the terminology of LeFloch~\cite{lefloch2002}.

\medskip
\begin{definition}\textbf{[Undercompressive phase-transition shock]}
The phase-transition shock wave in Definition~\ref{def:vcp-shock} with speed $s$ is called undercompressive if
\[
|s|<c_-\qquad\text{and}\qquad |s|<c_+,
\]
and the Rayleigh line $F(\cdot;s)=0$ has, besides $v_-$ and $v_+$, a unique intermediate root $v_c\in(\alpha,\beta)$ inside the spinodal zone.
\end{definition}

Our selection rule is the viscosity--capillarity criterion. For $\sigma>0$, the discontinuity is admissible if and only if the traveling-wave system \eqref{eq:2Dsystem} has a heteroclinic profile from $(v_-,0)$ to $(v_+,0)$; for $\sigma=0$, admissibility is instead decided by the first-order purely viscous equation $V_\xi=-VF(V;s)/(\mu s)$ with $\mu s\ne0$. The Rankine--Hugoniot conditions then hold automatically, since reconstructing the smooth profile from the heteroclinic orbit via \eqref{eq:ydef} and $U_\mu=-sV_\mu+u_-+sv_-$ forces its end states to satisfy \eqref{eq:rankine-hugoniot}.

\section{Main results}

\subsection{Existence, persistence, and the near-Maxwell expansion}

\hspace{2em} We first collect the admissibility conditions imposed on the zero-viscosity undercompressive reference data, and then state the existence criterion at $\mu=0$ and its persistence for small $\mu>0$. The two conditions imposed on the end states and the wave speed are
\begin{align}
&s^2+p'(v_\pm)<0,
&&\text{(subsonic condition)},\tag{H1}\label{eq:H1}\\[2mm]
&\int_{v_-}^{v_+}\big(s^2(\zeta-v_-)+p(\zeta)-p(v_-)\big)\,d\zeta=0,
&&\text{(generalized Maxwell equal-area rule)}.\tag{H2}\label{eq:H2}
\end{align}
Since $F'(v_\pm;s)=s^2+p'(v_\pm)$, condition \eqref{eq:H1} means that the isotherm intersects the Rayleigh line transversely at the end states, which are saddle equilibria, and it is equivalent to the subsonic condition $|s|<\sqrt{-p'(v_\pm)}$. Condition \eqref{eq:H2} is the traveling-wave form of the Maxwell construction, reducing to the classical equal-area rule on the Maxwell line when $s=0$. The phase-plane construction also uses the sign condition
\begin{equation}
\Phi(\zeta;s)<0\quad\forall\,\zeta\in(v_-,v_+),
\tag{H3}\label{eq:H3}
\end{equation}
which in the subcritical van der Waals model follows from \eqref{eq:H1}, \eqref{eq:H2} and the phase-transition condition by Corollary~\ref{cor:potential-vdw}.
\begin{figure}[htbp]
\centering
\begin{subfigure}{0.48\textwidth}
\centering
\begin{tikzpicture}[scale=0.8, every node/.style={font=\small}]
  \draw[->] (-0.2,0) -- (6.5,0) node[right] {$v$};
  \draw[->] (0,-0.2) -- (0,5.2) node[above] {$p$};
\fill[gray!18] (1.550,1.850) -- (1.583,1.766) -- (1.615,1.691) -- (1.647,1.624) -- (1.680,1.566) -- (1.712,1.514) -- (1.745,1.470) -- (1.777,1.433) -- (1.810,1.401) -- (1.842,1.375) -- (1.875,1.354) -- (1.907,1.337) -- (1.940,1.324) -- (1.972,1.315) -- (2.005,1.308) -- (2.037,1.304) -- (2.070,1.301) -- (2.103,1.300) -- (2.135,1.300) -- (2.168,1.302) -- (2.201,1.307) -- (2.234,1.316) -- (2.267,1.328) -- (2.300,1.343) -- (2.334,1.361) -- (2.367,1.381) -- (2.400,1.404) -- (2.433,1.429) -- (2.466,1.456) -- (2.499,1.485) -- (2.532,1.516) -- (2.565,1.548) -- (2.598,1.582) -- (2.631,1.616) -- (2.665,1.652) -- (2.698,1.688) -- (2.731,1.725) -- (2.764,1.763) -- (2.797,1.800) -- (2.830,1.837) -- (2.841,1.850) -- (1.550,1.850) -- cycle;
  \fill[gray!18] (2.841,1.850) -- (2.863,1.875) -- (2.896,1.912) -- (2.929,1.948) -- (2.962,1.984) -- (2.996,2.018) -- (3.029,2.052) -- (3.062,2.084) -- (3.095,2.115) -- (3.128,2.144) -- (3.161,2.171) -- (3.194,2.196) -- (3.227,2.219) -- (3.260,2.239) -- (3.293,2.257) -- (3.327,2.272) -- (3.360,2.284) -- (3.393,2.293) -- (3.426,2.298) -- (3.459,2.300) -- (3.493,2.299) -- (3.526,2.298) -- (3.560,2.295) -- (3.594,2.291) -- (3.628,2.286) -- (3.661,2.280) -- (3.695,2.273) -- (3.729,2.265) -- (3.763,2.256) -- (3.796,2.246) -- (3.830,2.235) -- (3.864,2.223) -- (3.897,2.211) -- (3.931,2.197) -- (3.965,2.183) -- (3.999,2.167) -- (4.032,2.151) -- (4.066,2.134) -- (4.100,2.116) -- (4.133,2.098) -- (4.167,2.079) -- (4.201,2.059) -- (4.235,2.038) -- (4.268,2.017) -- (4.302,1.995) -- (4.336,1.972) -- (4.370,1.949) -- (4.403,1.925) -- (4.437,1.901) -- (4.471,1.876) -- (4.504,1.850) -- (2.841,1.850) -- cycle;
  \draw[thick] plot coordinates {
    (0.950,5.000)(0.983,4.531)(1.017,4.119)(1.050,3.762)(1.083,3.454)(1.117,3.191)(1.150,2.969)%
    (1.183,2.782)(1.217,2.627)(1.250,2.500)(1.283,2.395)(1.317,2.309)(1.350,2.237)(1.383,2.174)%
    (1.417,2.117)(1.450,2.060)(1.483,2.000)(1.517,1.931)(1.550,1.850)(1.583,1.766)(1.615,1.691)%
    (1.647,1.624)(1.680,1.566)(1.712,1.514)(1.745,1.470)(1.777,1.433)(1.810,1.401)(1.842,1.375)%
    (1.875,1.354)(1.907,1.337)(1.940,1.324)(1.972,1.315)(2.005,1.308)(2.037,1.304)(2.070,1.301)%
    (2.103,1.300)(2.135,1.300)(2.168,1.302)(2.201,1.307)(2.234,1.316)(2.267,1.328)(2.300,1.343)%
    (2.334,1.361)(2.367,1.381)(2.400,1.404)(2.433,1.429)(2.466,1.456)(2.499,1.485)(2.532,1.516)%
    (2.565,1.548)(2.598,1.582)(2.631,1.616)(2.665,1.652)(2.698,1.688)(2.731,1.725)(2.764,1.763)%
    (2.797,1.800)(2.830,1.837)(2.863,1.875)(2.896,1.912)(2.929,1.948)(2.962,1.984)(2.996,2.018)%
    (3.029,2.052)(3.062,2.084)(3.095,2.115)(3.128,2.144)(3.161,2.171)(3.194,2.196)(3.227,2.219)%
    (3.260,2.239)(3.293,2.257)(3.327,2.272)(3.360,2.284)(3.393,2.293)(3.426,2.298)(3.459,2.300)%
    (3.493,2.299)(3.526,2.298)(3.560,2.295)(3.594,2.291)(3.628,2.286)(3.661,2.280)(3.695,2.273)%
    (3.729,2.265)(3.763,2.256)(3.796,2.246)(3.830,2.235)(3.864,2.223)(3.897,2.211)(3.931,2.197)%
    (3.965,2.183)(3.999,2.167)(4.032,2.151)(4.066,2.134)(4.100,2.116)(4.133,2.098)(4.167,2.079)%
    (4.201,2.059)(4.235,2.038)(4.268,2.017)(4.302,1.995)(4.336,1.972)(4.370,1.949)(4.403,1.925)%
    (4.437,1.901)(4.471,1.876)(4.504,1.850)(4.538,1.823)(4.571,1.793)(4.604,1.763)(4.637,1.731)%
    (4.670,1.698)(4.704,1.664)(4.737,1.629)(4.770,1.593)(4.803,1.556)(4.836,1.519)(4.869,1.480)%
    (4.903,1.442)(4.936,1.403)(4.969,1.364)(5.002,1.325)(5.035,1.286)(5.069,1.247)(5.102,1.208)%
    (5.135,1.170)(5.168,1.131)(5.201,1.094)(5.235,1.057)(5.268,1.021)(5.301,0.986)(5.334,0.952)%
    (5.367,0.919)(5.400,0.887)(5.434,0.857)(5.467,0.827)(5.500,0.800)
  };
  \draw[thick,dashed] (0.5,1.85) -- (5.5,1.85)
    node[right,black] {$\bar p$};
  \draw[thin,dashed,gray] (0.888,0) -- (0.888,4.9);
  \node at (0.888,-0.45) {$b$};
  \draw[thin,densely dotted,gray] (1.55,1.85) -- (1.55,0);
  \draw[thin,densely dotted,gray] (2.135,1.3) -- (2.135,0);
  \draw[thin,densely dotted,gray] (3.459,2.3) -- (3.459,0);
  \draw[thin,densely dotted,gray] (4.504,1.85) -- (4.504,0);
  \draw[fill=white,thick] (2.135,1.3) circle (2.5pt);
  \draw[fill=white,thick] (3.459,2.3) circle (2.5pt);
  \node at (1.55,-0.45) {$\alpha_0$};
  \node at (2.135,-0.45) {$\alpha$};
  \node at (3.459,-0.45) {$\beta$};
  \node at (4.504,-0.45) {$\beta_0$};
  \node at (1.90,1.45) {$S_l$};
  \node at (3.55,2.02) {$S_g$};
  \node[font=\scriptsize] at (2.85,0.45) {$S_l=S_g$};
  \fill (1.55,1.85) circle (2pt);
  \fill (4.504,1.85) circle (2pt);
\end{tikzpicture}
\caption{Maxwell equal-area rule ($s=0$); $S_l,S_g$ denote positive area magnitudes.}
\end{subfigure}\hfill
\begin{subfigure}{0.48\textwidth}
\centering
\begin{tikzpicture}[scale=0.8, every node/.style={font=\small}]
  \draw[->] (-0.2,0) -- (6.5,0) node[right] {$v$};
  \draw[->] (0,-0.2) -- (0,5.2) node[above] {$p$};
\fill[gray!18] (1.300,2.352) -- (1.317,2.309) -- (1.350,2.237) -- (1.383,2.174) -- (1.417,2.117) -- (1.450,2.060) -- (1.483,2.000) -- (1.517,1.931) -- (1.550,1.850) -- (1.583,1.766) -- (1.615,1.691) -- (1.647,1.624) -- (1.680,1.566) -- (1.712,1.514) -- (1.745,1.470) -- (1.777,1.433) -- (1.810,1.401) -- (1.842,1.375) -- (1.875,1.354) -- (1.907,1.337) -- (1.940,1.324) -- (1.972,1.315) -- (2.005,1.308) -- (2.037,1.304) -- (2.070,1.301) -- (2.103,1.300) -- (2.135,1.300) -- (2.168,1.302) -- (2.201,1.307) -- (2.234,1.316) -- (2.267,1.328) -- (2.300,1.343) -- (2.334,1.361) -- (2.367,1.381) -- (2.400,1.404) -- (2.433,1.429) -- (2.466,1.456) -- (2.499,1.485) -- (2.532,1.516) -- (2.565,1.548) -- (2.598,1.582) -- (2.631,1.616) -- (2.665,1.652) -- (2.698,1.688) -- (2.731,1.725) -- (2.764,1.763) -- (2.797,1.800) -- (2.830,1.837) -- (2.863,1.875) -- (2.891,1.906) -- (1.300,2.352) -- cycle;
  \fill[gray!18] (2.891,1.906) -- (2.896,1.912) -- (2.929,1.948) -- (2.962,1.984) -- (2.996,2.018) -- (3.029,2.052) -- (3.062,2.084) -- (3.095,2.115) -- (3.128,2.144) -- (3.161,2.171) -- (3.194,2.196) -- (3.227,2.219) -- (3.260,2.239) -- (3.293,2.257) -- (3.327,2.272) -- (3.360,2.284) -- (3.393,2.293) -- (3.426,2.298) -- (3.459,2.300) -- (3.493,2.299) -- (3.526,2.298) -- (3.560,2.295) -- (3.594,2.291) -- (3.628,2.286) -- (3.661,2.280) -- (3.695,2.273) -- (3.729,2.265) -- (3.763,2.256) -- (3.796,2.246) -- (3.830,2.235) -- (3.864,2.223) -- (3.897,2.211) -- (3.931,2.197) -- (3.965,2.183) -- (3.999,2.167) -- (4.032,2.151) -- (4.066,2.134) -- (4.100,2.116) -- (4.133,2.098) -- (4.167,2.079) -- (4.201,2.059) -- (4.235,2.038) -- (4.268,2.017) -- (4.302,1.995) -- (4.336,1.972) -- (4.370,1.949) -- (4.403,1.925) -- (4.437,1.901) -- (4.471,1.876) -- (4.504,1.850) -- (4.538,1.823) -- (4.571,1.793) -- (4.604,1.763) -- (4.637,1.731) -- (4.670,1.698) -- (4.704,1.664) -- (4.737,1.629) -- (4.770,1.593) -- (4.803,1.556) -- (4.836,1.519) -- (4.869,1.480) -- (4.903,1.442) -- (4.936,1.403) -- (4.969,1.364) -- (5.002,1.325) -- (5.013,1.312) -- (2.891,1.906) -- cycle;
  \draw[thick] plot coordinates {
    (0.950,5.000)(0.983,4.531)(1.017,4.119)(1.050,3.762)(1.083,3.454)(1.117,3.191)(1.150,2.969)%
    (1.183,2.782)(1.217,2.627)(1.250,2.500)(1.283,2.395)(1.317,2.309)(1.350,2.237)(1.383,2.174)%
    (1.417,2.117)(1.450,2.060)(1.483,2.000)(1.517,1.931)(1.550,1.850)(1.583,1.766)(1.615,1.691)%
    (1.647,1.624)(1.680,1.566)(1.712,1.514)(1.745,1.470)(1.777,1.433)(1.810,1.401)(1.842,1.375)%
    (1.875,1.354)(1.907,1.337)(1.940,1.324)(1.972,1.315)(2.005,1.308)(2.037,1.304)(2.070,1.301)%
    (2.103,1.300)(2.135,1.300)(2.168,1.302)(2.201,1.307)(2.234,1.316)(2.267,1.328)(2.300,1.343)%
    (2.334,1.361)(2.367,1.381)(2.400,1.404)(2.433,1.429)(2.466,1.456)(2.499,1.485)(2.532,1.516)%
    (2.565,1.548)(2.598,1.582)(2.631,1.616)(2.665,1.652)(2.698,1.688)(2.731,1.725)(2.764,1.763)%
    (2.797,1.800)(2.830,1.837)(2.863,1.875)(2.896,1.912)(2.929,1.948)(2.962,1.984)(2.996,2.018)%
    (3.029,2.052)(3.062,2.084)(3.095,2.115)(3.128,2.144)(3.161,2.171)(3.194,2.196)(3.227,2.219)%
    (3.260,2.239)(3.293,2.257)(3.327,2.272)(3.360,2.284)(3.393,2.293)(3.426,2.298)(3.459,2.300)%
    (3.493,2.299)(3.526,2.298)(3.560,2.295)(3.594,2.291)(3.628,2.286)(3.661,2.280)(3.695,2.273)%
    (3.729,2.265)(3.763,2.256)(3.796,2.246)(3.830,2.235)(3.864,2.223)(3.897,2.211)(3.931,2.197)%
    (3.965,2.183)(3.999,2.167)(4.032,2.151)(4.066,2.134)(4.100,2.116)(4.133,2.098)(4.167,2.079)%
    (4.201,2.059)(4.235,2.038)(4.268,2.017)(4.302,1.995)(4.336,1.972)(4.370,1.949)(4.403,1.925)%
    (4.437,1.901)(4.471,1.876)(4.504,1.850)(4.538,1.823)(4.571,1.793)(4.604,1.763)(4.637,1.731)%
    (4.670,1.698)(4.704,1.664)(4.737,1.629)(4.770,1.593)(4.803,1.556)(4.836,1.519)(4.869,1.480)%
    (4.903,1.442)(4.936,1.403)(4.969,1.364)(5.002,1.325)(5.035,1.286)(5.069,1.247)(5.102,1.208)%
    (5.135,1.170)(5.168,1.131)(5.201,1.094)(5.235,1.057)(5.268,1.021)(5.301,0.986)(5.334,0.952)%
    (5.367,0.919)(5.400,0.887)(5.434,0.857)(5.467,0.827)(5.500,0.800)
  };
  \draw[thick,dashed] (0.9,2.464) -- (5.5,1.176);
  \draw[thin,dashed,gray] (0.888,0) -- (0.888,4.9);
  \node at (0.888,-0.45) {$b$};
  \draw[thin,densely dotted,gray] (1.30,2.352) -- (1.30,0);
  \draw[thin,densely dotted,gray] (2.135,1.3) -- (2.135,0);
  \draw[thin,densely dotted,gray] (3.459,2.3) -- (3.459,0);
  \draw[thin,densely dotted,gray] (5.012,1.313) -- (5.012,0);
  \draw[fill=white,thick] (2.135,1.3) circle (2.5pt);
  \draw[fill=white,thick] (3.459,2.3) circle (2.5pt);
  \node at (1.30,-0.45) {$v_-$};
  \node at (2.135,-0.45) {$\alpha$};
  \node at (3.459,-0.45) {$\beta$};
  \node at (5.012,-0.45) {$v_+$};
  \node at (2.07,1.80) {$S_l$};
  \node at (3.90,1.87) {$S_g$};
  \node[font=\scriptsize] at (2.85,0.45) {$S_l=S_g$};
  \fill (1.30,2.352) circle (2pt);
  \fill (5.012,1.313) circle (2pt);
\end{tikzpicture}
\caption{Generalized Maxwell equal-area rule ($s\neq 0$); $S_l,S_g$ are positive area magnitudes relative to the Rayleigh line.}
\end{subfigure}
\caption{The generalized Maxwell equal-area rule; equality of the two area magnitudes is equivalent to cancellation of the corresponding signed integrals.}
\label{fig:H2}
\end{figure}
\medskip
\begin{remark}

The subsonic condition \eqref{eq:H1} is treated as an independent
hypothesis, not as a consequence of the generalized Maxwell equal-area rule
\eqref{eq:H2}: even for the subcritical van der Waals pressure,
\eqref{eq:H2} does not imply \eqref{eq:H1}\footnote{For $a=b=R=1$,
$v_-=2$, $v_+=10$,
$\theta=\frac{16/25}{40/9-\ln 9}\in(\frac14,\frac{8}{27})$ and
$s^2=\frac{\theta}{9}-\frac{3}{100}>0$, the Rayleigh line meets the
isotherm at two vapor roots, $v\approx8.649$ and $v_+=10$; \eqref{eq:H2}
holds for the latter, while $F'(10;s)=\frac{8\theta}{81}-\frac{7}{250}>0$,
so \eqref{eq:H1} fails there.}. Condition \eqref{eq:H1} is therefore listed as an explicit hypothesis in the undercompressive theorems.
\end{remark}

We now turn to the zero-viscosity case $\mu=0$, keeping the capillarity coefficient $\sigma>0$ fixed.

\medskip
\begin{theorem}
\label{thm:mu0}
Fix $\sigma>0$, let $p$ be the van der Waals pressure \eqref{eq:vdw_p} in the subcritical range \eqref{thetarange}, let $s\in\R$, and let the end states
$(v_\pm,u_\pm)$ satisfy the Rankine--Hugoniot condition
\eqref{eq:rankine-hugoniot}, the phase-transition condition
\eqref{inequality:v}, the generalized Maxwell equal-area rule
\eqref{eq:H2}, and the subsonic condition \eqref{eq:H1}.
Then the Euler--Korteweg system \eqref{eq:EK} admits a capillarity phase-transition shock wave
$(v,u)(x,t)=(V,U)(\xi)$ with $\xi=x-st$, unique up to translation,
where $(V,U)\in C^\infty(\R)$, $V'(\xi)>0$ for all $\xi\in\R$, and
$\displaystyle\lim_{\xi\to\pm\infty}(V,U)(\xi)=(v_\pm,u_\pm)$.
Moreover, there exist $C_\pm>0$ and spatial exponential decay rates
$\Lambda_\pm>0$ such that
\[
|V(\xi)-v_\pm|+|V'(\xi)|\le C_\pm e^{-\Lambda_\pm|\xi|}\quad(\xi\to\pm\infty),
\qquad
\Lambda_\pm:=v_\pm^{5/2}\sqrt{\frac{-(s^2+p'(v_\pm))}{\sigma}}>0.
\]
\end{theorem}

\medskip
Fix $v_-\in(b,\alpha_0)$ with $p(v_-)<p(\beta)$, so that the subsonic vapor root $v_+(0)$ exists. For every $s$ for which it is defined, $v_+(s)$ is the root of the scalar Rankine--Hugoniot equation \eqref{eq:RH} in $(\beta,+\infty)$, characterized by $F'(v_+(s);s)=s^2+p'(v_+(s))<0$; since $F$ depends only on $s^2$, $v_+(-s)=v_+(s)$.
Let $s_0>0$ satisfy the equal-area rule \eqref{eq:H2}, $\Phi(v_+(s_0);s_0)=0$, together with the subsonic condition \eqref{eq:H1}, and set $v_+:=v_+(s_0)$; Theorem~\ref{thm:mu0} then gives the capillarity phase-transition shock from $v_-$ to $v_+$ at speed $s_0$. The speed is unique when it exists, since $s\mapsto\Phi(v_+(s);s)$ is strictly increasing:
\begin{equation}
\frac{d}{ds}\Phi(v_+(s);s)
=F(v_+(s);s)\,v_+'(s)+\int_{v_-}^{v_+(s)}2s(\zeta-v_-)\,d\zeta
=s\bigl(v_+(s)-v_-\bigr)^2>0,
\label{eq:Phis}
\end{equation}
where the boundary term vanishes because $F(v_+(s);s)=0$. Such an $s_0$ exists when $v_-$ is sufficiently close to $\alpha_0$ (Lemma~\ref{lem:nonempty}); in this subsection we assume it exists.
For the capillarity profile $V_0$ of Theorem~\ref{thm:mu0}, we denote its
$\eta$-component \eqref{eq:eta} by $\eta_0:=V_0^{-5/2}V_0'$. We also use the
dissipation functional, defined for every admissible traveling-wave profile
$V$ (with $V>b$ and $(V')^2/V\in L^1(\mathbb R)$),
\begin{equation}
\mathcal{I}(V):=\int_{-\infty}^{\infty}\frac{V'(\xi)^2}{V(\xi)}\,d\xi
=\int_{-\infty}^{\infty}V^{3/2}\eta^2\,dy>0,
\label{eq:Idef}
\end{equation}
where $\eta:=V^{-5/2}V'$ and $dy=V^{5/2}\,d\xi$ as in \eqref{eq:ydef}. 

\begin{theorem}
\label{thm:persist}
Under the hypotheses of Theorem~\ref{thm:mu0}, let $V_0$ be the capillarity profile given by that theorem, with speed $s_0>0$ and right end state $v_+$, and set $\mathcal I_0=\mathcal I(V_0)$. There exists $\mu_0>0$ such that for each
$\mu\in(0,\mu_0)$ there is a unique wave speed near $s_0$ on the positive branch
\begin{equation}
s(\mu)=s_0-\frac{\mu \mathcal{I}_0}{(v_+-v_-)^2}+O(\mu^2),
\label{eq:smu}
\end{equation}
and the Navier--Stokes--Korteweg system \eqref{eq:NSK} admits a viscous--capillary phase-transition shock wave $(v,u)(x,t)=(V_\mu,U_\mu)(\xi)$ with
\[
\lim_{\xi\to-\infty}(V_\mu,U_\mu)(\xi)=(v_-,u_-),\qquad
\lim_{\xi\to+\infty}(V_\mu,U_\mu)(\xi)=\bigl(v_+(\mu),u_+(\mu)\bigr),
\]
where $v_+(\mu):=v_+(s(\mu))$ and
$u_+(\mu):=u_--s(\mu)(v_+(\mu)-v_-)$ denote the right end state.
Moreover $v_+(\mu)=v_++O(\mu)$ and $u_+(\mu)=u_++O(\mu)$, the end states
satisfy the Rankine--Hugoniot conditions \eqref{eq:rankine-hugoniot} at
every $\mu$, and the wave is unique, up to translation, among
profiles in a neighborhood of $V_0$, and depends smoothly
on $\mu$.
Finally, there exist positive constants $C_\pm$ and spatial exponential
decay rates $\Lambda_\pm$ such that
\[
|V_\mu(\xi)-v_-|+|V_\mu'(\xi)|\le C_-e^{-\Lambda_-|\xi|}\quad(\xi\to-\infty),
\]
\[
|V_\mu(\xi)-v_+(s(\mu))|+|V_\mu'(\xi)|\le C_+e^{-\Lambda_+|\xi|}\quad(\xi\to+\infty).
\]
\end{theorem}

\medskip
We now turn to the stationary wave on the Maxwell line, where the speed is $s=0$ (hence $u_-=u_+$) and the end states are the coexistence states $(\alpha_0,\beta_0,\bar p)$. Since the hypotheses of Theorem~\ref{thm:mu0} hold at $s=0$, that theorem gives a unique stationary capillarity shock from $\alpha_0$ to $\beta_0$, with increasing profile $\bar V$ and phase-plane component
\[
\bar\eta:=\bar V^{-5/2}\bar V'>0.
\]
For this profile set
\[
\mathcal R:=\frac{\mathcal I(\bar V)}{(\beta_0-\alpha_0)^2}>0,
\]
where $\mathcal I$ is the dissipation functional in \eqref{eq:Idef}.

\medskip
\begin{theorem}
\label{thm:degenerate}
Fix $\sigma>0$ and a reference velocity $u_-$, and let $p$ be the van der Waals pressure \eqref{eq:vdw_p} in the subcritical range \eqref{thetarange}. With the stationary profile $\bar V$ and the ratio $\mathcal R$ defined above, there exists $\delta>0$ such that for every $(s,\mu)$ with
$|s|<\delta$ and $0<\mu<\delta$ the Navier--Stokes--Korteweg system \eqref{eq:NSK} admits a viscous--capillary phase-transition shock wave $(v,u)(x,t)=(V_\mu,U_\mu)(\xi)$ with $\xi=x-st$ and end states
\[
\lim_{\xi\to\pm\infty}(V_\mu,U_\mu)(\xi)=\bigl(v_\pm(s,\mu),u_\pm(s,\mu)\bigr).
\]
The left velocity is fixed at $u_-$, $u_-(s,\mu)=u_-$, and the right velocity is determined by the Rankine--Hugoniot relation \eqref{eq:rankine-hugoniot},
\[
u_+(s,\mu)=u_--s\bigl(v_+(s,\mu)-v_-(s,\mu)\bigr).
\]
The end states depend smoothly on $(s,\mu)$ and admit the expansions
\begin{align}
v_-(s,\mu)-\alpha_0
&=\frac{\beta_0-\alpha_0}{-p'(\alpha_0)}\Big(-\frac{s^2}{2}-s\mu\mathcal{R}\Big)
+O\bigl((s^2+|s\mu|)^2\bigr),
\label{eq:vmexpand}\\
v_+(s,\mu)-\beta_0
&=\frac{\beta_0-\alpha_0}{-p'(\beta_0)}\Big(\frac{s^2}{2}-s\mu\mathcal{R}\Big)
+O\bigl((s^2+|s\mu|)^2\bigr).
\label{eq:vpexpand}
\end{align}
For fixed $\mu>0$, $v_-(s,\mu)$ is strictly decreasing on the positive-speed branch $0<s<\delta$; consequently, a prescribed left end state in the range of this branch determines the positive wave speed uniquely.
There exist positive constants $C_\pm$ and spatial exponential decay
rates $\Lambda_\pm$ such that
\[
|V_\mu(\xi)-v_\pm(s,\mu)|+|V_\mu'(\xi)|\le C_\pm e^{-\Lambda_\pm|\xi|}\quad(\xi\to\pm\infty),
\]
uniformly for $|s|<\delta$ and $0<\mu<\delta$. All profiles are normalized by
$V_\mu(0)=(v_-+v_+)/2$, $V_\mu'(0)>0$.
\end{theorem}

\medskip
\begin{remark}

The fold on the negative-speed branch is nondegenerate, with fold speed
$s_f=-\mu\mathcal R+O(\mu^3)$ (see the end of the proof below). Hence,
for fixed $\mu>0$, left states sufficiently close to, but strictly below,
the fold value $v_-(s_f,\mu)$ admit exactly two negative speeds. The
positive-speed branch gives at most one speed for a prescribed left state,
and exactly one speed for each left state in the range of that branch.
\end{remark}

\subsection{Monotone viscous--capillary profiles}

\hspace{2em} We now turn to the existence of viscous--capillary phase-transition
shock solutions of \eqref{eq:NSK}. In this subsection we take
$s>0$; the reflected vapor-left configuration with $s<0$ is given by
\eqref{eq:reflection} and is not needed below. We fix
$v_-\in(b,\alpha_0)$ in the liquid region; the Rankine--Hugoniot
conditions \eqref{eq:rankine-hugoniot} then determine the subsonic vapor
root $v_+(s)$, characterized by
$F'(v_+(s);s)=s^2+p'(v_+(s))<0$, as in Theorem~\ref{thm:persist}. For
$s>0$ with $v_+(s)>\beta$, i.e., with $v_+$ in the vapor region
$(\beta,+\infty)$, we assume that the Rayleigh line meets the isotherm in
three distinct points in $[v_-,v_+(s)]$ (Figure~\ref{fig:H2}). Besides $v_-$ and
$v_+(s)$, there is then a third intersection, the intermediate root
$v_c$ of $F(\cdot;s)=0$ (cf.\ \eqref{eq:F}) in the spinodal interval
$(\alpha,\beta)$; it is unique under the assumption of three distinct intersections above, and
$F'(v_c;s)>0$ because the root is simple. This is recorded for later use:
\begin{equation}
v_c\in(\alpha,\beta),\qquad s^2(v_c-v_-)+p(v_c)-p(v_-)=0.
\end{equation}

\medskip
At the intermediate equilibrium $(v_c,0)$ of \eqref{eq:2Dsystem}, where $s>0$ and
$F'(v_c;s)>0$, the linearized characteristic equation is
\[
\lambda^2+\frac{\mu s}{\sigma}v_c^{3/2}\lambda+\frac{F'(v_c;s)}{\sigma}=0.
\]
The equilibrium is \emph{underdamped} when the roots are complex
conjugate, i.e., when
\begin{equation}
(\mu s)^2v_c^3<4\sigma(s^2+p'(v_c)),
\tag{H4}\label{eq:underdamped}
\end{equation}
and \emph{overdamped} when they are real, i.e., when
\begin{equation}
(\mu s)^2v_c^3\ge4\sigma(s^2+p'(v_c)).
\tag{H5}\label{eq:overdamped}
\end{equation}
Thus $(v_c,0)$ is a stable focus in the underdamped case and a stable node
in the overdamped case.
Inequalities \eqref{eq:underdamped} and \eqref{eq:overdamped} compare the viscous damping rate $(\mu s)^2v_c^3$ with the capillary restoring term $4\sigma F'(v_c;s)$. This focus--node distinction concerns only the local relaxation near $(v_c,0)$.

With $\Phi$ as in
\eqref{eq:PhiDef}, we assume $\Phi(v_+(0);0)<0$ and
$\Phi(v_+(s);s)>0$ for some $s>0$; these two assumptions are encoded in
the hypotheses of Theorem~\ref{thm:cross}, namely $v_-\in(b,\alpha_0)$ with
$p(v_-)<p(\beta)$ and the existence of the equal-area speed $s_{\mathrm{EA}}$. For a subcritical van der Waals
isotherm, $\Phi(v_+(0);0)<0$ is equivalent to $v_-<\alpha_0$, the
Maxwell liquid endpoint; the present construction is therefore restricted to
$v_-<\alpha_0$, while the case $v_->\alpha_0$ does not satisfy this sign
assumption and is left aside. Since
$s\mapsto\Phi(v_+(s);s)$ is
strictly increasing (see \eqref{eq:Phis}), the generalized Maxwell equal-area rule
\begin{equation}
\Phi(v_+(s_{\mathrm{EA}});s_{\mathrm{EA}})=0,
\label{eq:sEA}
\end{equation}
has a unique root $s_{\mathrm{EA}}>0$, the \emph{equal-area speed}. It is
the same object as the speed $s_0$ of Theorem~\ref{thm:persist}, both being
the unique positive root of $\Phi(v_+(s);s)=0$; we keep the notation
$s_{\mathrm{EA}}$ in this subsection, where the equal-area property is used
directly.
For $\mu>0$, a heteroclinic orbit of \eqref{eq:2Dsystem}--\eqref{eq:2DsystemBC}
from $(v_-,0)$ to $(v_+(s),0)$---and hence a viscous--capillary
phase-transition shock wave of \eqref{eq:NSK}---can exist only for
$s<s_{\mathrm{EA}}$. Indeed, at $\mu=0$ the traveling-wave system is
conservative, and a connection requires equal end-state energies, i.e.\
$\Phi(v_+(s);s)=0$, so the inviscid connection occurs at $s=s_{\mathrm{EA}}$; for $\mu>0$ the viscous term dissipates this energy
along the profile, so a connection forces $\Phi(v_+(s);s)<0$, which by the
strict monotonicity above is equivalent to $s<s_{\mathrm{EA}}$.

In the $(V,\eta_\mu)$ plane of \eqref{eq:2Dsystem}, $V_\mu$ is the
horizontal coordinate and $\eta_\mu$ the vertical coordinate. For an
equilibrium $(v_e,0)$, the unstable and stable sets are
\begin{equation}
\begin{aligned}
W^u(v_e)&:=\bigl\{(V,\eta)\in\mathbb R^2:\ \text{the solution through }
(V,\eta)\text{ tends to }(v_e,0)\text{ as }y\to-\infty\bigr\},\\
W^s(v_e)&:=\bigl\{(V,\eta)\in\mathbb R^2:\ \text{the solution through }
(V,\eta)\text{ tends to }(v_e,0)\text{ as }y\to+\infty\bigr\}.
\end{aligned}
\end{equation}
At the saddle endpoints these are one-dimensional manifolds.

\begin{figure}[!ht]
\centering
\includegraphics[width=0.82\textwidth]{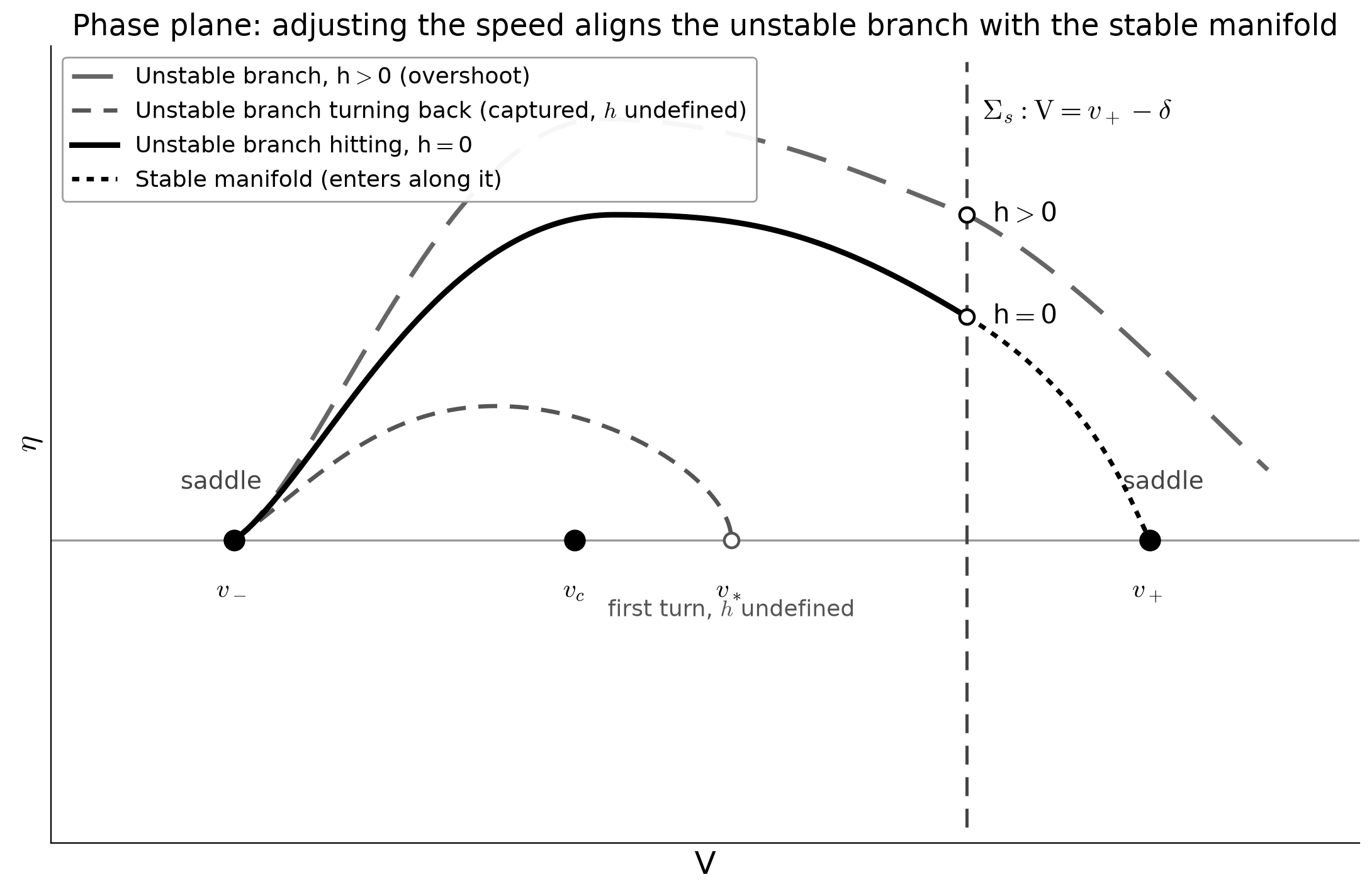}
\caption{Phase-plane shooting on the fixed section $\Sigma_s$. The sign of $h$ distinguishes overshoot ($h>0$), the heteroclinic connection ($h=0$), and capture ($h<0$); a branch turning before $\Sigma_s$ is captured with $h$ undefined. Schematic, not to scale.}
\label{fig:shooting}
\end{figure}

A monotone profile crosses the spinodal zone in a single pass. For fixed
$s>0$, we let $v_+=v_+(s)$. Since $F'(v_+;s)<0$, we may choose
$\delta=\delta(s)>0$ so small that
$F(V;s)>0$ for $V\in[v_+-\delta,v_+)$ (for instance the continuous
selection $\delta(s):=\min\{(v_+(s)-v_c(s))/2,\delta_0\}$ with
$\delta_0>0$ small). We set $\Sigma_s:=\{V=v_+-\delta\}$. The stable manifold $W^s(v_+)$ is a
one-dimensional curve and meets $\Sigma_s$ transversely at a point
$(v_+-\delta,\eta_s(s))$ with $\eta_s(s)>0$. Whenever the
$\eta_\mu>0$ branch of $W^u(v_-)$ reaches $\Sigma_s$, we denote its
intersection by $(v_+-\delta,\eta_u(s))$ and define the
\emph{shooting coordinate}
\begin{equation}
h(s;\mu,v_-):=\eta_u(s)-\eta_s(s).
\label{eq:hdef}
\end{equation}
If the branch does not reach the section, no value of $h$ is assigned;
this alternative is handled directly by the captured condition below.
On its domain, $h=0$ exactly when the unstable branch meets the stable
manifold of $v_+$ on $\Sigma_s$, i.e., when the branch is the
heteroclinic connection to $(v_+,0)$. Its sign records on which side of
the stable manifold the unstable branch crosses $\Sigma_s$.
Figure~\ref{fig:shooting} illustrates the construction.

For fixed $(\mu,v_-)$ and $s\in[0,s_{\mathrm{EA}}]$, let
$\Gamma_s$ denote the $\eta_\mu>0$ branch of $W^u(v_-)$; we extend this
notation by continuity to the two endpoint speeds $s=0$ and
$s=s_{\mathrm{EA}}$. All alternatives refer to the first time the branch
moves toward $\Sigma_s$, called its \emph{first excursion}. We call
$\Gamma_s$ of \emph{upper (overshoot) type} if, on first reaching
$\Sigma_s$, it has $\eta_u(s)>\eta_s(s)$. This condition is open in
$(\mu,v_-,s)$ because $\eta_u(s)>\eta_s(s)>0$ makes the section crossing
transverse. We call $\Gamma_s$ of \emph{captured type} if its first turn
occurs at $v_*\le v_+(s)-\delta$ (before or on $\Sigma_s$), if it enters
the compact positively invariant region $K_{\mathrm c}$ before reaching
$\Sigma_s$, or if, on first reaching $\Sigma_s$ transversely, it has
$0<\eta_u(s)<\eta_s(s)$. Here $K_{\mathrm c}$ is a closed, bounded set
such that the forward orbit of every point in it remains in the set,
because the vector field points into the set along its boundary;
$K_{\mathrm c}$ lies strictly inside $\{V<v_+(s)-\delta\}$ at a positive
distance from the section, and its existence and construction are
established in the proof of Lemma~\ref{lem:nonempty} below. In particular,
a first arrival tangent to $\Sigma_s$, for which
$\eta_u=0<\eta_s$ and $\dot\eta_u=-F(v_+(s)-\delta;s)/\sigma<0$, is
included as a turn on the section. Once the branch turns for the first time
at $v_*$, it cannot make a later transverse arrival at $\Sigma_s$. One
necessarily has $v_*>v_c$, hence
$\Phi(v_*)\le\Phi(v_+-\delta)$, with equality when the turn occurs on the
section. At the turn the energy is $\Phi(v_*)/\sigma$; at a later
transverse arrival it would be
$\Phi(v_+-\delta)/\sigma+\eta_\mu^2/2$, with $\eta_\mu>0$. Thus at least
one of the two comparisons is strict, contradicting the continued decrease
of energy after the turn.

These labels classify the branches $\Gamma_s$ that do not form a
connection: a branch is of upper type if its first excursion overshoots
$\Sigma_s$, and of captured type if it turns at or before $\Sigma_s$ or
crosses $\Sigma_s$ below the stable height. The remaining case, in which
the branch crosses $\Sigma_s$ exactly at the stable height, is the
heteroclinic connection itself. Work in
the parameter space
\[
\mathcal P:=\bigl\{(\mu,v_-,s):\mu>0,\ v_-\in(b,\alpha_0),\ s_{\mathrm{EA}}(v_-)\text{ exists},\ 0\le s\le s_{\mathrm{EA}}(v_-)\bigr\}.
\]
The subsets
\[
\mathcal P_{\rm up}:=\bigl\{(\mu,v_-,s)\in\mathcal P:\ \Gamma_s\text{ is of upper type}\bigr\},
\]
\[
\mathcal P_{\rm cap}:=\bigl\{(\mu,v_-,s)\in\mathcal P:\ \Gamma_s\text{ is of captured type}\bigr\}
\]
are open and disjoint; the captured alternatives include a nondegenerate
turn exactly on $\Sigma_s$ with $\eta_u=0<\eta_s$. Thus
$(\mu,v_-,s)\in\mathcal P_{\rm up}$ is exactly the statement that
$\Gamma_s$ is of upper type, and similarly
$(\mu,v_-,s)\in\mathcal P_{\rm cap}$ is exactly the statement that
$\Gamma_s$ is of captured type. The shooting set is obtained by
restricting these two classifications to the two endpoint speeds, $s=0$
and $s=s_{\mathrm{EA}}(v_-)$:
\begin{equation}
\mathcal U:=\bigl\{(\mu,v_-):\ (\mu,v_-,0)\in\mathcal P_{\rm up}
\ \text{and}\
(\mu,v_-,s_{\mathrm{EA}}(v_-))\in\mathcal P_{\rm cap}\bigr\}.
\label{eq:shooting}
\end{equation}
In words, $(\mu,v_-)\in\mathcal U$ when the branch at $s=0$ is of upper
type and the branch at $s=s_{\mathrm{EA}}(v_-)$ is of captured type.
By continuous dependence jointly on $(\mu,v_-,s)$, membership in
$\mathcal U$ implies that there are $s_*,s^*>0$ such that $\Gamma_s$ is
of upper type for $0<s\le s_*$ and of captured type for
$s_{\mathrm{EA}}-s^*\le s<s_{\mathrm{EA}}$. The shooting argument uses
only these two speed intervals; it does not require $h$ to be continuous
across the capture boundary. A heteroclinic connection occurs precisely in
the remaining case, $\eta_u=\eta_s$.

\medskip
\begin{lemma}
\label{lem:nonempty}
Let $p$ be the van der Waals pressure \eqref{eq:vdw_p} in the
subcritical range \eqref{thetarange}. Assume in addition that the
equal-area speed $s_{\mathrm{EA}}>0$ exists and that
$F(\cdot;s)=0$ has the unique intermediate root
$v_c\in(\alpha,\beta)$ for every $s\in(0,s_{\mathrm{EA}})$. Then the upper-type set and the
captured-type set are open and disjoint subsets of $(\mu,v_-,s)$, and the
shooting set $\mathcal U$ defined in \eqref{eq:shooting} is a nonempty
open subset of the domain
$\{(\mu,v_-):\ s_{\mathrm{EA}}(v_-)\ \text{exists}\}\subset
(0,\infty)\times(b,\alpha_0)$. Moreover, for every $v_-$ sufficiently
close to $\alpha_0$ with $p(\alpha)<p(v_-)<p(\beta)$ and every $\mu>0$,
one has $(\mu,v_-)\in\mathcal U$.
\end{lemma}

\medskip
\begin{theorem}\label{thm:cross}
Let $\sigma>0$ and $\mu>0$, and let $p$ be the van der Waals pressure
\eqref{eq:vdw_p} in the subcritical range \eqref{thetarange}. Fix the left
end state $v_-\in(b,\alpha_0)$ with $p(v_-)<p(\beta)$, and assume that the
equal-area speed $s_{\mathrm{EA}}>0$ of \eqref{eq:sEA} exists.
For each $s\in(0,s_{\mathrm{EA}})$, let $v_+(s)$ be the right end state
satisfying the Rankine--Hugoniot conditions \eqref{eq:rankine-hugoniot},
the phase-transition condition \eqref{inequality:v}, and the subsonic
condition \eqref{eq:H1}, and suppose that $F(\cdot;s)=0$ has the unique
intermediate root $v_c\in(\alpha,\beta)$. Assume $(\mu,v_-)\in\mathcal U$. Then there exists
a wave speed $s_{\mathrm{hit}}\in(0,s_{\mathrm{EA}})$ such that \eqref{eq:NSK} admits a viscous--capillary phase-transition
shock wave $(v,u)(x,t)=(V_\mu,U_\mu)(\xi)$, $\xi=x-s_{\mathrm{hit}}t$, with
\[
\lim_{\xi\to\pm\infty}(V_\mu,U_\mu)(\xi)=(v_\pm,u_\pm),
\qquad v_+:=v_+(s_{\mathrm{hit}}),\quad
u_+:=u_--s_{\mathrm{hit}}\bigl(v_+(s_{\mathrm{hit}})-v_-\bigr),
\]
and $V_\mu$ is strictly increasing across the spinodal interval. For this
speed the constructed monotone connection is unique up to spatial translation
among the connections that arise from the positive unstable branch of
$W^u(v_-)$ and the positive-height stable branch of $W^s(v_+)$; these two
branches meet at a single point of the transverse section
$\Sigma_{s_{\mathrm{hit}}}$, where the shooting coordinate
\eqref{eq:hdef} satisfies $h=0$.
There are positive constants $C_\pm$ and exponential rates
$\Lambda_\pm>0$ such that
\[
|V_\mu(\xi)-v_\pm|+|V_\mu'(\xi)|\le C_\pm e^{-\Lambda_\pm|\xi|}
\qquad(\xi\to\pm\infty).
\]
\end{theorem}

\medskip
The domain $\mathcal D$ introduced next identifies a
region in which the hypothesis $(\mu,v_-)\in\mathcal U$ holds for every
$\mu>0$; see Corollary~\ref{cor:kinetic}.
\begin{definition}
Let $\mathcal D$ be the set of left states $v_-\in(b,\alpha_0)$ for which the equal-area speed $s_{\mathrm{EA}}>0$ exists and, for every $s\in[0,s_{\mathrm{EA}}]$,
\begin{enumerate}[label=(\roman*)]
\item $v_+(s)$ depends smoothly on $s$, and the endpoint equilibria $(v_-,0)$ and $(v_+(s),0)$ remain saddle points throughout $s\in[0,s_{\mathrm{EA}}]$;
\item $F(\cdot;s)$ has exactly one simple intermediate root $v_c(s)\in(\alpha,\beta)$;
\item $F(V;s)<0$ on $(v_-,v_c(s))$ and $F(V;s)>0$ on $(v_c(s),v_+(s))$.
\end{enumerate}
\end{definition}

The defining conditions imply $\Phi(v_+(0);0)<0$ and $\Phi(v_+(s_{\mathrm{EA}});s_{\mathrm{EA}})=0$, and the root simplicity and strict signs make $\mathcal D$ open. Lemma~\ref{lem:nonempty} shows that $\mathcal D$ is nonempty and contains every left state $v_-$ sufficiently close to $\alpha_0$ with $p(\alpha)<p(v_-)<p(\beta)$.

\medskip
A \emph{kinetic relation} is a rule that, from the left state and the regularization ratio, determines the speed and the right state of the nonclassical wave. Within the general-damping traveling-wave framework, we identify an explicit nonempty state domain for this \NSK{} model, parameterize the monotone kinetic relation by the viscosity--capillarity ratio $r=\mu/\sqrt\sigma$, and connect it to the quantitative near-Maxwell and singular-limit results below.
\begin{corollary}[All-viscosity monotone kinetic relation]
\label{cor:kinetic}
Fix $\sigma>0$ and $v_-\in\mathcal D$. Then
$(0,\infty)\times\{v_-\}\subset\mathcal U$; more precisely,
\[
\mathcal U\cap\bigl((0,\infty)\times\mathcal D\bigr)
=(0,\infty)\times\mathcal D.
\]
For every $\mu>0$ there is exactly one speed
$s_{\mathrm{hit}}=s_{\mathrm{hit}}(\mu,\sigma)\in(0,s_{\mathrm{EA}})$
producing a strictly increasing connection from $v_-$ to $v_+(s_{\mathrm{hit}})$.
This uniqueness concerns monotone connections only; nonmonotone
connections at other speeds are not excluded. Moreover, at fixed $v_-$,
the selected speed is strictly decreasing in $r=\mu/\sqrt\sigma$. For
fixed $\sigma$ and sufficiently small $\mu>0$, the persistent branch of
Theorem~\ref{thm:persist} is this same monotone branch, so
$s(\mu)=s_{\mathrm{hit}}(\mu,\sigma)$.
\end{corollary}

\subsection{Singular limits and noncommuting iterated limits}

\hspace{2em} Throughout this subsection, \((V_0,\eta_0)\) is the zero-viscosity profile of Theorem~\ref{thm:mu0}, and \((V_\mu,U_\mu)\) is its small-viscosity perturbation of Theorem~\ref{thm:persist}.

\begin{theorem}
\label{thm:mu0limit}
Fix $\sigma>0$, and let $p$ be the van der Waals pressure \eqref{eq:vdw_p}
in the subcritical range \eqref{thetarange}. With the profiles $(V_0,\eta_0)$
and $(V_\mu,U_\mu)$ defined above, as $\mu\to0^+$:
\begin{enumerate}
\item[(i)] The wave speed and right endpoint satisfy
$s(\mu)\to s_0$, $v_+(\mu)\to v_+$, and after a suitable spatial translation of the profiles,
  \begin{equation}
  \sup_{\xi\in K}|V_\mu(\xi)-V_0(\xi)|\longrightarrow 0
  \qquad\text{as }\mu\to0^+
  \end{equation}
  for every compact set $K\subset\mathbb R$;
\item[(ii)] The spatial exponential decay rates
$\Lambda_-(\mu):=v_-^{5/2}|\lambda_-(\mu)|$ and
$\Lambda_+(\mu):=v_+(\mu)^{5/2}|\lambda_+(\mu)|$, where
$\lambda_-(\mu)>0$ is the unstable eigenvalue at $v_-$ and
$\lambda_+(\mu)<0$ is the stable eigenvalue at $v_+(\mu)$, satisfy
  \[
  \lim_{\mu\to0^+} \Lambda_\pm(\mu)
  =v_\pm^{5/2}\sqrt{-F'(v_\pm;s_0)/\sigma}.
  \]
  For each fixed $\sigma>0$, the preceding limit is taken as
  $\mu\to0^+$; the displayed formula then describes the dependence of that
  limiting rate on $\sigma$, which is of order $\sigma^{-1/2}$. Accordingly, the reciprocal of the limiting rate
  is an exponential decay length of order $\sqrt{\sigma}$, rather than a
  measure of the entire transition-zone width.
\end{enumerate}
\end{theorem}

\medskip
\begin{theorem}
\label{thm:sigma0limit}
Fix $\mu>0$ and $s>0$, and let $p$ be the van der Waals pressure
\eqref{eq:vdw_p} in the subcritical range \eqref{thetarange}, and let
$v_-\in(b,\alpha)$ and $v_+>\beta$ be the two intersections of the
Rayleigh line $F(\cdot;s)=0$.
\begin{enumerate}
\item[(i)] If $v_c\in(\alpha,\beta)$ is the unique root of
  $F(\cdot;s)$ in $(v_-,v_+)$ and the subsonic condition \eqref{eq:H1}
  holds at $v_-$ and $v_+$, then at
  $\sigma=0$ no purely viscous phase-transition traveling wave connecting
  $v_-$ to $v_+$ exists.
  For $0<\sigma<\sigma_0$, where
  $\sigma_0:=(\mu s)^2v_c^3/(4F'(v_c;s))$, the intermediate equilibrium is
  a stable node, i.e., the overdamped condition \eqref{eq:overdamped} holds;
  if $\Phi(v_+;s)\ge0$, then no connecting profile exists for any
  $\sigma>0$. Equivalently, a nonconstant connection requires
  $\Phi(v_+;s)<0$.
\item[(ii)] If, instead, $F(v;s)$ has no zero in $(v_-,v_+)$, with
  $F(v;s)<0$ there, and both endpoints are nondegenerate in the sense that
  $F'(v_-;s)<0$ and $F'(v_+;s)>0$, then
  at $\sigma=0$ the traveling-wave equation admits a strictly
  increasing classical viscous shock layer from $v_-$ to $v_+$, unique up to
  spatial translation, with spatial decay rate $v_+F'(v_+;s)/(\mu s)$ at the vapor end and,
  for fixed data, endpoint decay lengths of order $\mu s$ as $\sigma\to0^+$.
  If, in addition, $F(v;s)>0$ for $v>v_+$, then there exists
  $\sigma_*\in(0,\sigma_1]$, where
  \(
  \sigma_1:=\frac{(\mu s)^2v_+^3}{4F'(v_+;s)},
  \)
  such that for every $0<\sigma<\sigma_*$ the unstable branch
  converges to $(v_+,0)$, the connection is strictly monotone, and its
  endpoint decay lengths have the same fixed-data $\mu s$ scaling.
\end{enumerate}
\end{theorem}

\medskip
For fixed $\mu>0,\sigma>0$, write $V_\mu^{(\sigma)}$ for a viscous--capillary profile, and set
\[
\begin{aligned}
V_0^{(\sigma)}&=\lim_{\mu\to0^+}V_\mu^{(\sigma)}
&&\text{(fixed $\sigma$)},\\
V_\mu^{(0)}&=\lim_{\sigma\to0^+}V_\mu^{(\sigma)}
&&\text{(fixed $\mu$)}.
\end{aligned}
\]
Each profile is normalized so that its first upward midpoint crossing occurs at $\xi=0$, i.e. $V(0)=(v_-+v_+)/2$. The sharp-interface step is
\[
V_{\mathrm{step}}(\xi):=\begin{cases}
v_-,&\xi<0,\\
\dfrac{v_-+v_+}{2},&\xi=0,\\
v_+,&\xi>0;
\end{cases}
\]
the value at $\xi=0$ is fixed by normalization and does not affect any $L^q$ norm.

Now fix reference data $(v_-,v_+,s_0)$ as in Theorem~\ref{thm:mu0}; it satisfies \eqref{eq:H1}--\eqref{eq:H2} and has a unique intermediate spinodal root $v_c$. For each $\sigma>0$ and all $\mu>0$ sufficiently small, Theorem~\ref{thm:persist} supplies the persistent data $(s(\mu,\sigma),v_+(\mu,\sigma))$.

\begin{theorem}[Undercompressive sharp-interface limit]
\label{thm:under-forward}
For each $\sigma>0$, consider the persistent family with the reference data
$(v_-,v_+,s_0)$ and the persistent data
$(s(\mu,\sigma),v_+(\mu,\sigma))$ defined above. Then:
\begin{enumerate}
\item[(i)] the sharp-interface limit
\[
\lim_{\sigma\to0^+}\lim_{\mu\to0^+}V_\mu^{(\sigma)}(\xi)
=V_{\mathrm{step}}(\xi)
\]
holds pointwise and in $L^q_{\mathrm{loc}}(\mathbb R)$ for every
$1\le q<\infty$;
\item[(ii)] with $V_0^{(1)}$ denoting the profile $V_0^{(\sigma)}$ at
$\sigma=1$,
\[
V_0^{(\sigma)}(\xi)=V_0^{(1)}(\xi/\sqrt\sigma),\qquad
\|V_0^{(\sigma)}-V_{\mathrm{step}}\|_{L^q(\mathbb R)}
=\sigma^{1/(2q)}\|V_0^{(1)}-V_{\mathrm{step}}\|_{L^q(\mathbb R)}.
\]
\end{enumerate}
\end{theorem}

\begin{proposition}[Fixed-data obstruction at \(\sigma=0\)]
\label{prop:fixed-data}
Let \((v_-,v_+,s_0)\) be the reference data of
Theorem~\ref{thm:under-forward}, with \(v_+\) the reference right end
state, not the persistent endpoint \(v_+(\mu,\sigma)\), and let
\(v_c\in(\alpha,\beta)\) be the intermediate root of
\(F(\cdot;s_0)=0\); fix \(\mu>0\). Then the purely viscous first-order
equation at \(\sigma=0\) admits no connection from \(v_-\) to \(v_+\): the solution leaving \(v_-\) is attracted to the intermediate equilibrium \(v_c\) and cannot pass beyond it.
\end{proposition}

\medskip
\begin{theorem}[Classical noncommuting limits]
\label{thm:classical-limits}
Let $s>0$ and $b<v_-<v_+$ satisfy
\[
\begin{gathered}
F(v_\pm;s)=0,\qquad F'(v_-;s)<0<F'(v_+;s),\\
F(\cdot;s)<0\text{ on }(v_-,v_+),\qquad
F(\cdot;s)>0\text{ on }(v_+,\infty),
\end{gathered}
\]
and $\Phi(V;s)\to+\infty$ as $V\to\infty$. For every $\mu,\sigma>0$, there
exists a heteroclinic profile $V_\mu^{(\sigma)}$, unique up to spatial
translation, that leaves $(v_-,0)$ along its unstable branch with positive
slope. We fix its spatial translation by
\[
V_\mu^{(\sigma)}(0)=\frac{v_-+v_+}{2},\qquad (V_\mu^{(\sigma)})'(0)>0;
\]
if several points satisfy these two conditions, the one with smallest
$\xi$ is chosen. The profile may be nonmonotone. The one-parameter inner limits
\[
\lim_{\sigma\to0^+}V_\mu^{(\sigma)}=V_\mu^{(0)}
\quad(\mu>0\ \text{fixed}),\qquad
\lim_{\mu\to0^+}V_\mu^{(\sigma)}=V_0^{(\sigma)}
\quad(\sigma>0\ \text{fixed})
\]
hold in $C^1(K)$ for every compact $K\subset\mathbb R$. The subsequent outer
limits, taken in the displayed order, hold pointwise for $\xi\ne0$ and in
$L^q_{\mathrm{loc}}(\mathbb R)$ for every \(1\le q<\infty\):
\[
\lim_{\mu\to0^+}\lim_{\sigma\to0^+}V_\mu^{(\sigma)}(\xi)
=V_{\mathrm{step}}(\xi),\qquad
\lim_{\sigma\to0^+}\lim_{\mu\to0^+}V_\mu^{(\sigma)}(\xi)
=v_-\qquad(\xi\ne0).
\]
At $\xi=0$ both limits retain the midpoint value $(v_-+v_+)/2$.
\end{theorem}

\medskip
\begin{remark}
The fixed-data nonexistence of Theorem~\ref{thm:sigma0limit} concerns only a layer joining the two prescribed end states and does not preclude the iterated limits of Theorems~\ref{thm:under-forward}--\ref{thm:classical-limits}, where an end state may be lost.
\end{remark}

\medskip
The proofs use phase-plane shooting, transverse-section measurement, and energy and graph estimates; they are organized as follows. Section~\ref{sec:proofs} establishes the energy identity and spectral classification, then proves Theorems~\ref{thm:mu0}--\ref{thm:degenerate} by zero-energy level sets, transverse-section measurement, and a dynamic-pressure expansion at $s=0$. Section~\ref{sec:fixedvisc} proves Lemma~\ref{lem:nonempty} and uses the open upper/captured alternatives to obtain the shooting connection of Theorem~\ref{thm:cross} and the kinetic relation of Corollary~\ref{cor:kinetic}. Section~\ref{sec:limits} proves the singular limits of Theorems~\ref{thm:mu0limit}--\ref{thm:classical-limits} and Proposition~\ref{prop:fixed-data} by energy estimates, scaling, and heteroclinic/homoclinic rescalings.

\section{Proof of Theorems 3.1--3.3}
\label{sec:proofs}

\hspace{2em} We begin with the energy identity.

\medskip
\begin{lemma}
\label{lem:energy}
Let $s\in\mathbb R$, and let $\Phi$ and $H$ be as in \eqref{eq:PhiDef} and \eqref{H}. Along every
solution $(V_\mu(y),\eta_\mu(y))$ of \eqref{eq:2Dsystem},
\begin{equation}
\frac{d}{dy}H(V_\mu,\eta_\mu;s)
=-\frac{\mu s}{\sigma}\,V_\mu^{3/2}\eta_\mu^2.
\label{eq:dHdy}
\end{equation}
In particular, when $\mu=0$, the energy $H$ is conserved along every
solution of the Hamiltonian system \eqref{eq:ham}. If $\mu>0$ and a
heteroclinic orbit connects $(v_-,0)$ to $(v_+,0)$, then
\begin{equation}
\Phi(v_+;s)=-\mu s\int_{\mathbb R}V_\mu(y)^{3/2}\eta_\mu(y)^2\,dy,
\label{eq:energy}
\end{equation}
and the integral on the right-hand side is strictly positive. Hence
$\sgn\Phi(v_+;s)=-\sgn(\mu s)$.
\end{lemma}

\begin{proof}
Differentiating $H$ and using the equations of motion gives
\[
\frac{d}{dy}H(V_\mu,\eta_\mu;s)
=\eta_\mu\dot\eta_\mu+\frac{F(V_\mu;s)}{\sigma}\dot V_\mu
=\eta_\mu\Big(-\frac{F(V_\mu;s)}{\sigma}-\frac{\mu s}{\sigma}V_\mu^{3/2}\eta_\mu\Big)
+\frac{F(V_\mu;s)}{\sigma}\eta_\mu
=-\frac{\mu s}{\sigma}V_\mu^{3/2}\eta_\mu^2,
\]
which proves \eqref{eq:dHdy}. When $\mu=0$, the right-hand side vanishes and
$H$ is conserved.

To establish the integrated identity \eqref{eq:energy} for a heteroclinic orbit,
we integrate the pointwise identity \eqref{eq:dHdy} over $\mathbb R$.
The orbit converges to the two equilibria $(v_\pm,0)$; by continuity of $H$,
the limits $H(\pm\infty)=H(v_\pm,0)$ therefore exist and are finite. On each
finite interval $[-R,R]$, integration gives
\[
H(R)-H(-R)
=-\frac{\mu s}{\sigma}\int_{-R}^{R}V_\mu^{3/2}\eta_\mu^2\,dy.
\]
The integrand $V_\mu^{3/2}\eta_\mu^2$ is nonnegative, so its integral over
$[-R,R]$ is monotone in $R$. When $\mu s\neq0$, dividing the identity by
$\mu s$ bounds this monotone integral by the finite limiting left-hand
side, so the improper integral converges. When $s=0$ (the standing wave),
the orbit lies on the zero-energy level set, hence
$\eta_\mu^2=-2\Phi(V_\mu;0)/\sigma$ and, with $dy=dV/\eta_\mu$,
\[
\int_{\mathbb R}V_\mu^{3/2}\eta_\mu^2\,dy
=\int_{v_-}^{v_+}V^{3/2}\sqrt{-2\Phi(V;0)/\sigma}\,dV<\infty,
\]
because $\Phi(\cdot;0)$ is smooth and has double zeros at the endpoints
$v_\pm$. Using
$\eta_\mu(\pm\infty)=0$ and $\Phi(v_-;s)=0$, which gives $H(v_-,0)=0$,
we obtain
\[
\frac{1}{\sigma}\Phi(v_+;s)
=H(v_+,0)-H(v_-,0)
=-\frac{\mu s}{\sigma}\int_{-\infty}^{\infty}V_\mu^{3/2}\eta_\mu^2\,dy,
\]
which is \eqref{eq:energy}. Here $V_\mu>0$, so $V_\mu^{3/2}>0$. Since
$\eta_\mu$ cannot vanish identically (otherwise $V_\mu$ would be constant,
contradicting $v_-\ne v_+$), it is nonzero on some interval, on which the
integrand $V_\mu^{3/2}\eta_\mu^2$ is strictly positive; hence the integral
is strictly positive, which completes the proof.
\end{proof}

At $\mu=0$, $H$ is conserved by Lemma~\ref{lem:energy}, and
$H(v_-,0)=0$; hence any heteroclinic orbit leaving $(v_-,0)$ lies on the
zero-energy level set $\{H=0\}$. Passing to the limit at $(v_+,0)$ gives
$\Phi(v_+;s)=0$, i.e.\ \eqref{eq:H2}. Thus \eqref{eq:H2} is necessary for
a connection, but it does not by itself ensure that $\{H=0\}$ contains a
curve joining the two saddles; that is the role of the sign condition
\eqref{eq:H3}.

Lemma~\ref{lem:potential} gives a sufficient condition for \eqref{eq:H3}:
if the endpoint equilibria are saddles and every intermediate equilibrium
is a nondegenerate Hamiltonian center, then $\Phi$ is negative throughout
the interval; Corollary~\ref{cor:potential-vdw} verifies these hypotheses
for subcritical van der Waals isotherms. For a general nonconvex pressure,
\eqref{eq:H3} is imposed separately.

\medskip
\begin{lemma}
\label{lem:potential}
Let the end states $v_-$ and $v_+$ and the wave speed $s$ satisfy the
equal-area condition \eqref{eq:H2}, equivalently $\Phi(v_+;s)=0$. Suppose
further that both end states are saddle equilibria and that every
equilibrium point in the interval $(v_-,v_+)$ is a nondegenerate Hamiltonian
center. Then
\begin{equation}
\Phi(V;s)<0,\qquad \forall\,V\in(v_-,v_+).
\end{equation}
\end{lemma}

\begin{proof}
At the left endpoint $v_-$, the definitions of $\Phi$ and $F$ and the endpoint saddle condition give
\[
\Phi(v_-;s)=0,\qquad
\Phi'(v_-;s)=F(v_-;s)=0,\qquad
\Phi''(v_-;s)=F'(v_-;s)<0.
\]
Thus $v_-$ is a strict local maximum of $\Phi(\cdot;s)$, and $\Phi(V;s)<0$ immediately to the right of $v_-$. At the right endpoint, the equal-area condition \eqref{eq:H2} gives $\Phi(v_+;s)=0$. Since $v_+$ is also a saddle equilibrium,
\[
\Phi''(v_+;s)=F'(v_+;s)<0.
\]
Hence $v_+$ is a strict local maximum of $\Phi(\cdot;s)$, and $\Phi(V;s)<0$ immediately to the left of $v_+$.

We now translate the center hypothesis into a sign condition on $F(\cdot;s)$. An interior equilibrium $(V,0)$ is a nondegenerate Hamiltonian center precisely when
\[
F'(V;s)>0.
\]
Indeed, the linearized Hamiltonian system at $(V,0)$ has eigenvalues $\lambda=\pm\sqrt{-F'(V;s)/\sigma}$, which are purely imaginary exactly when $F'(V;s)>0$. Therefore every interior zero $V$ of $F(\cdot;s)$ satisfies $F'(V;s)>0$. Since $F(v_-;s)=0$ and $F'(v_-;s)<0$, we also have $F(V;s)<0$ immediately to the right of $v_-$.

If $F(\cdot;s)$ has an interior zero, let $v_c$ be the first such zero in $(v_-,v_+)$. By the choice of $v_c$ and continuity,
\[
F(V;s)<0,\qquad V\in(v_-,v_c).
\]
Moreover, $F'(v_c;s)>0$, so $F(\cdot;s)$ crosses transversely from negative to positive at $v_c$. Consequently,
\[
F(V;s)>0
\]
immediately to the right of $v_c$.

Any second zero $v_d>v_c$ would be the first zero after $v_c$. Since
$F(\cdot;s)>0$ immediately after $v_c$, it remains positive on
$(v_c,v_d)$; at $v_d$ it either crosses to negative, giving
$F'(v_d;s)<0$, or touches zero without changing sign, giving
$F'(v_d;s)=0$. Both contradict $F'(V;s)>0$ at every interior zero, so
$v_c$ is the only interior zero.

It remains to show that one interior zero must exist. If $F(\cdot;s)$ had no zero in $(v_-,v_+)$, then continuity and the inequality $F<0$ immediately to the right of $v_-$ would imply
\[
F(V;s)<0,\qquad V\in(v_-,v_+).
\]
Since $\Phi'(\cdot;s)=F(\cdot;s)$, the function $\Phi(\cdot;s)$ would be strictly decreasing on $(v_-,v_+)$. As $\Phi(v_-;s)=0$, this would give $\Phi(v_+;s)<0$, contradicting the equal-area condition \eqref{eq:H2}. Hence $F(\cdot;s)$ has exactly one interior zero $v_c$.

Finally, $F<0$ on $(v_-,v_c)$, while $F>0$ on $(v_c,v_+)$ because there are no further zeros and $F$ is positive immediately to the right of $v_c$. Thus $\Phi(\cdot;s)$ decreases from $0$ at $v_-$ to its unique interior minimum at $v_c$ and then increases back to $0$ at $v_+$. Therefore
\[
\Phi(V;s)<0,\qquad V\in(v_-,v_+).
\]
This completes the proof.
\end{proof}

\medskip
For a subcritical van der Waals isotherm, we now show that the center hypothesis in Lemma~\ref{lem:potential} follows from the properties of the pressure law together with the phase-transition and subsonic assumptions. The resulting implication is stated as Corollary~\ref{cor:potential-vdw}.

\medskip
\begin{corollary}
\label{cor:potential-vdw}
Let $p$ be a subcritical van der Waals isotherm in the range \eqref{thetarange}, with left end state $(v_-,u_-)$, right end state $(v_+,u_+)$, and wave speed $s$. Assume that these data satisfy the Rankine--Hugoniot conditions \eqref{eq:rankine-hugoniot}, the phase-transition condition \eqref{inequality:v}, the equal-area condition \eqref{eq:H2}, and the subsonic condition \eqref{eq:H1}. Then the potential $\Phi(\cdot;s)$ satisfies the sign condition \eqref{eq:H3}.
\end{corollary}

\begin{proof}
By Lemma~\ref{lem:potential}, the sign condition \eqref{eq:H3} follows if the two endpoint equilibria are saddles and every equilibrium in $(v_-,v_+)$ is a nondegenerate Hamiltonian center. We therefore verify these sufficient conditions. The Rankine--Hugoniot conditions give
\[
F(v_\pm;s)=0.
\]
By the subsonic condition \eqref{eq:H1},
\[
F'(v_\pm;s)=s^2+p'(v_\pm)<0,
\]
so the two phase-plane equilibria $(v_-,0)$ and $(v_+,0)$ are saddles. It remains to show that every interior zero $V$ of $F(\cdot;s)$ satisfies
\[
F'(V;s)>0,
\]
which is precisely the nondegenerate-center condition.
We first consider the spinodal interval, including its endpoints. On $[\alpha,\beta]$, one has $p'(V)\ge0$. If $s\neq0$, then
\[
F'(V;s)=s^2+p'(V)>0
\]
throughout $[\alpha,\beta]$. If $s=0$, the equal-area condition is the ordinary Maxwell construction. Since $\alpha$ and $\beta$ are the two pressure extrema, the Maxwell pressure satisfies
\[
p(\alpha)<p(v_-)=p(v_+)<p(\beta).
\]
Thus neither $F(\alpha;0)=p(\alpha)-p(v_-)$ nor $F(\beta;0)=p(\beta)-p(v_-)$ is zero, while
\[
F'(V;0)=p'(V)>0,\qquad V\in(\alpha,\beta).
\]
On the liquid branch, $p'<0$ is equivalent to
$R\theta v^4>2av(v-b)^2$; the subcritical bound
$R\theta<8a/(27b)$ gives $\alpha<3b$. We verify the sign of
$p''(v)=\dfrac{2R\theta}{(v-b)^3}-\dfrac{6a}{v^4}$. Put $t=b/v$ and
$t_\alpha=b/\alpha$; then $t_\alpha>1/3$, and the spinodal identity
$p'(\alpha)=0$ gives $R\theta=2a(1-t_\alpha)^2/\alpha$. The function
$t(1-t)^3$ is strictly decreasing for $t>1/4$, and $v<\alpha$ implies
$t>t_\alpha$; hence
$3t(1-t)^3<3t_\alpha(1-t_\alpha)^3<2t_\alpha(1-t_\alpha)^2$, the last
inequality being equivalent to $t_\alpha>1/3$. This is precisely the
sign condition for $p''(v)>0$. Hence $F'=s^2+p'$ is strictly increasing on $(v_-,\alpha)$.
Since $F'(v_-;s)<0\le F'(\alpha;s)=s^2$, there is a unique
$v_1\in(v_-,\alpha]$ such that $F'<0$ on $(v_-,v_1)$ and $F'>0$ on
$(v_1,\alpha)$. Because $F(v_-;s)=0$, any zero of $F$ in $(v_-,\alpha)$
lies in $(v_1,\alpha)$, where $F'>0$; the endpoint $\alpha$ was covered
above.

It remains to examine the vapor branch. On $(\beta,\infty)$, the pressure derivative decreases on $(\beta,v_m)$ and increases on $(v_m,\infty)$, where $v_m>\beta$ is the unique zero of $p''$ on this branch. We write
\[
p'(v_m)=-m,\qquad m>0.
\]
If $s=0$, then $F'=p'<0$ throughout $(\beta,\infty)$, so $F$ is strictly decreasing there. Since $F(v_+;0)=0$, it follows that $F(V;0)>0$ on $(\beta,v_+)$, and $F$ has no zero in that interval. Suppose now that $s\neq0$. On $(\beta,\infty)$, the function
\[
F'=s^2+p'
\]
decreases on $(\beta,v_m)$ and increases on $(v_m,\infty)$. Since $p'\ge -m$ on this branch and $F'(v_+;s)<0$ by the subsonic condition, we have
\[
s^2<-p'(v_+)\le m,
\]
so $s^2<m$. Therefore $F'$ has exactly two zeros, denoted by $v_a$ and $v_b$, with
\[
\beta<v_a<v_m<v_b,
\]
and
\[
F'>0\ \text{on }(\beta,v_a),\qquad
F'<0\ \text{on }(v_a,v_b),\qquad
F'>0\ \text{on }(v_b,\infty).
\]
Because $F'(v_+;s)<0$, we have $v_+\in(v_a,v_b)$. If $F(\beta;s)\ge0$, then $F>0$ on $(\beta,v_a)$ and $F$ is strictly decreasing on $(v_a,v_+)$ to $F(v_+;s)=0$. Hence $F>0$ on $(\beta,v_+)$, and there is no zero there. If $F(\beta;s)<0$, then $F$ is strictly increasing on $(\beta,v_a)$. Moreover,
\[
F(v_a;s)>0,
\]
because $F$ decreases on $(v_a,v_+)$ to $F(v_+;s)=0$. Thus $F$ has a unique zero $v_{\mathrm{vap}}\in(\beta,v_a)$, and
\[
F'(v_{\mathrm{vap}};s)>0.
\]
On $(v_a,v_+)$, the function $F$ remains positive and decreases to zero. Thus every zero of $F$ in $(\beta,v_+)$ occurs where $F'>0$, and the endpoint $\beta$ was covered above. We have therefore proved that every interior zero of $F(\cdot;s)$ satisfies $F'(V;s)>0$. Hence every interior equilibrium of the traveling-wave system is a nondegenerate Hamiltonian center. Lemma~\ref{lem:potential}, together with the equal-area condition, now applies and gives
\[
\Phi(V;s)<0,\qquad V\in(v_-,v_+),
\]
which is the sign condition \eqref{eq:H3}.
\end{proof}

\medskip
We will prove Theorem~\ref{thm:mu0} in the phase plane. On the conserved
level set $\{H=0\}$, we take square roots to reduce the Hamiltonian
system~\eqref{eq:ham} to a scalar equation and parametrize the resulting
curve to obtain a profile joining the two saddle equilibria; the stable
and unstable manifold theorem then yields its exponential decay.

\medskip
\begin{proof}[\textbf{Proof of Theorem~\ref{thm:mu0}}]
By the subsonic condition \eqref{eq:H1}, we have
\[
F'(v_\pm;s)=s^2+p'(v_\pm)<0.
\]
Thus the two phase-plane equilibria $(v_\pm,0)$ are saddles of the
Hamiltonian system \eqref{eq:ham}. We construct the connecting orbit on
the zero-energy level $H=0$. On this level,
\[
\eta^2=-\frac{2}{\sigma}\Phi(V;s).
\]
Corollary~\ref{cor:potential-vdw}, together with Lemma~\ref{lem:potential},
gives $\Phi(V;s)<0$ for every $V\in(v_-,v_+)$. Therefore the right-hand
side of the preceding identity is positive throughout $(v_-,v_+)$, and
taking square roots gives two smooth branches
\[
\eta_\pm(V)=\pm\sqrt{-\frac{2}{\sigma}\Phi(V;s)}.
\]
We use the upper branch $\eta_+(V)>0$. With the independent variable $y$
introduced in \eqref{eq:ydef}, the first Hamiltonian equation on this branch
is $dV/dy=\eta_+(V)$. Separating variables and integrating, with the origin fixed at the
midpoint, gives
\[
y(V)=\int_{\frac{v_-+v_+}{2}}^{V}\frac{dw}{\eta_+(w)}.
\]
The midpoint only fixes the spatial translation; any other base point in
$(v_-,v_+)$ gives the same profile after a translation of $y$, equivalently
of $\xi$. We next determine the range of $y$. Near $v_-$,
the identities $\Phi(v_-;s)=0$, $\Phi'(v_-;s)=F(v_-;s)=0$ and
$\Phi''(v_-;s)=F'(v_-;s)<0$ give
\[
\Phi(V;s)=\frac12F'(v_-;s)(V-v_-)^2+O((V-v_-)^3),
\]
and hence
\[
\eta_+(V)=\sqrt{-\frac{F'(v_-;s)}{\sigma}}\,(V-v_-)
+O((V-v_-)^2).
\]
It follows that
\[
\int_{v_-}^{v_-+\delta}\frac{dV}{\eta_+(V)}=+\infty,
\]
and this improper integral diverges logarithmically. Near $v_+$, we write
$V=v_+-Z$. Since
\[
\Phi(v_+;s)=0,\qquad \Phi'(v_+;s)=F(v_+;s)=0,\qquad
\Phi''(v_+;s)=F'(v_+;s)<0,
\]
we have
\[
\Phi(v_+-Z;s)=\frac12F'(v_+;s)Z^2+O(Z^3),
\]
and hence
\[
\eta_+(v_+-Z)=\sqrt{-\frac{F'(v_+;s)}{\sigma}}\,Z+O(Z^2).
\]
Since $dV=-dZ$, the corresponding integral is
\[
\int_{v_+-\delta}^{v_+}\frac{dV}{\eta_+(V)}
=\int_0^\delta\frac{dZ}{\sqrt{-F'(v_+;s)/\sigma}\,Z+O(Z^2)}=+\infty,
\]
so this improper integral also diverges logarithmically.
Because $y'(V)=1/\eta_+(V)>0$, the function $y$ is continuous and
strictly increasing, with
\[
\lim_{V\to v_-}y(V)=-\infty,\qquad
\lim_{V\to v_+}y(V)=+\infty.
\]
Hence $y$ is a bijection from $(v_-,v_+)$ onto $\mathbb R$; let $V(y)$
denote its inverse, and write the upper branch as
\[
\Gamma(y):=(V(y),\eta_+(V(y))).
\]
The first equation in
\eqref{eq:ham} follows from the definition of $y$. Differentiating
$\eta_+^2=-2\Phi(V;s)/\sigma$ with respect to $V$ gives
\[
\frac{d\eta_+}{dV}=-\frac{F(V;s)}{\sigma\eta_+},
\]
so
\[
\dot\eta=\frac{d\eta_+}{dV}\dot V=-\frac{F(V;s)}{\sigma}.
\]
Therefore $\Gamma$ satisfies \eqref{eq:ham}. Since $\eta_+(V)\to0$ as
$V\to v_\pm$, we have $\Gamma(y)\to(v_-,0)$ as $y\to-\infty$ and
$\Gamma(y)\to(v_+,0)$ as $y\to+\infty$. Hence $\Gamma$ is a heteroclinic
solution of \eqref{eq:ham}. Using the invertible change of variables
\eqref{eq:ydef}, we obtain the profile $V(\xi)$. Since
$\eta=V^{-5/2}V'$ and $d/dy=V^{-5/2}d/d\xi$, the equation
$\dot\eta=-F(V;s)/\sigma$ becomes
\[
V''=\frac52\frac{(V')^2}{V}-\frac{V^5}{\sigma}F(V;s),
\]
which is \eqref{eq:vode}. We set $U:=-sV+u_-+sv_-$. Then $U'=-sV'$, so $-sV'-U'=0$, and the mass equation
of \eqref{eq:EK} holds. Thus $(V,U)$ is a traveling wave of
\eqref{eq:EK}. Because $F$ and $\Phi$ are smooth, $\eta_+$ is smooth and
positive on $(v_-,v_+)$, and the change of variables in \eqref{eq:ydef} is
smooth; consequently $(V,U)\in C^\infty(\mathbb R)$. Finally,
$V'=V^{5/2}\eta_+(V)>0$, so $V$ is strictly increasing from $v_-$ to
$v_+$.

The connection is unique up to spatial translation. Let
$\widetilde\Gamma=(\widetilde V,\widetilde\eta)$ be any heteroclinic
solution of \eqref{eq:ham} from $(v_-,0)$ to $(v_+,0)$. Since
$H(v_-,0)=0$ and the energy $H$ is conserved, $\widetilde\Gamma$ lies on
the level $H=0$. By uniqueness for the initial value problem, a
nonconstant solution cannot reach an equilibrium at finite $y$. If its
$V$-component were to leave $[v_-,v_+]$, continuity would force it to
cross $v_-$ or $v_+$ at a finite time. At either crossing, the zero-energy
identity and $\Phi(v_\pm;s)=0$ would give $\widetilde\eta=0$, so the
crossing point would be an equilibrium, a contradiction. Hence
$\widetilde V(y)\in(v_-,v_+)$ for every finite $y$. We also claim that
$\widetilde\eta(y)\ne0$ at finite $y$. If $\widetilde\eta(y_0)=0$, then
the identity $H=0$ gives $\Phi(\widetilde V(y_0);s)=0$. Since
$\Phi(V;s)<0$ on $(v_-,v_+)$ and $\Phi(v_\pm;s)=0$, this would force
$\widetilde V(y_0)$ to be an endpoint, contradicting the preceding
statement. Thus $\widetilde\eta$ never vanishes and has constant sign.
Because the orbit is oriented from $v_-$ to $v_+$, we have
$\widetilde\eta>0$, so $\widetilde\Gamma$ lies on the upper branch
$\eta_+$. The lower branch is the time reversal of the upper branch and
connects $(v_+,0)$ to $(v_-,0)$. Since the upper branch is uniquely
determined and the choice of the base point only changes the spatial
translation, the profile is unique up to spatial translation.

It remains to establish the decay rates in the $\xi$-variable. We write
$V=v_e+z$ and $V'=w$, where $v_e\in\{v_-,v_+\}$. The linearized system
at the end equilibrium $(v_e,0)$ is
\[
\frac{dz}{d\xi}=w,\qquad
\frac{dw}{d\xi}=-\frac{v_e^5}{\sigma}F'(v_e;s)\,z.
\]
The quadratic term $\frac52(V')^2/V$ has no linear part because $w=0$ at
the equilibrium. The characteristic equation is
\[
\lambda^2+\frac{v_e^5}{\sigma}F'(v_e;s)=0.
\]
Since $F'(v_\pm;s)<0$, the eigenvalues at the two endpoints are
\[
\lambda=\pm\Lambda_\pm,\qquad
\Lambda_\pm:=v_\pm^{5/2}\sqrt{-\frac{s^2+p'(v_\pm)}{\sigma}}>0.
\]
The heteroclinic profile lies on the one-dimensional unstable branch
leaving $(v_-,0)$ and the one-dimensional stable branch entering
$(v_+,0)$. By the stable and unstable manifold theorem~\cite{guckenheimerholmes1983},
at a hyperbolic equilibrium each such branch is tangent to the eigenspace
of the corresponding linearized eigenvalue: the unstable branch is tangent
to the eigenspace of $+\Lambda_-$ at $(v_-,0)$ and the stable branch to
that of $-\Lambda_+$ at $(v_+,0)$. A trajectory on either branch therefore
converges to the corresponding equilibrium at the rate of that eigenvalue.
Thus the profile satisfies the decay estimate in the statement, with rate
$\Lambda_-$ as $\xi\to-\infty$ and rate $\Lambda_+$ as $\xi\to+\infty$.
This completes the proof of Theorem~\ref{thm:mu0}.
\end{proof}

\medskip
We now turn to the phase-transition shock wave solution of the \NSK\ system \eqref{eq:NSK} in the viscous case $\mu>0$. In the zero-viscosity case, the
energy $H$ is conserved; the endpoint condition $H=0$ therefore gives
$\Phi(v_+;s)=0$, and this equal-area equation determines the equal-area
speed $s_{\mathrm{EA}}$. When $\mu>0$, the energy identity
\eqref{eq:dHdy} shows that $H$ changes along a nonconstant profile. Thus
the connecting speed is not determined by the equal-area equation. It is
selected by the shooting condition that the unstable branch leaving $(v_-,0)$
meets the stable branch entering $(v_+,0)$, so we determine $s$ together with the profile. As the first step in the shooting construction,
we classify the equilibria of the traveling-wave system \eqref{eq:2Dsystem}.
A point $(v_e,0)$ is an equilibrium precisely when $F(v_e;s)=0$. We
consider perturbations $(\delta V,\delta\eta)$ about such an equilibrium.
Differentiating the right-hand side of \eqref{eq:2Dsystem} at $(v_e,0)$,
and using $\eta=0$ and $F(v_e;s)=0$, gives the linearized system
\begin{equation}
\begin{cases}
\displaystyle\frac{d}{dy}\delta V=\delta\eta,\\[4pt]
\displaystyle\frac{d}{dy}\delta\eta
=-\frac{F'(v_e;s)}{\sigma}\,\delta V
-\frac{\mu s}{\sigma}v_e^{3/2}\,\delta\eta,
\end{cases}
\end{equation}
or, in vector form,
\[
\frac{d}{dy}(\delta V,\delta\eta)^\top
=\mathcal{A}(v_e)(\delta V,\delta\eta)^\top,
\]
where
\begin{equation}
\mathcal{A}(v_e):=\begin{pmatrix}
0 & 1\\
-\dfrac{F'(v_e;s)}{\sigma} & -\dfrac{\mu s}{\sigma}v_e^{3/2}
\end{pmatrix},
\qquad
F'(v;s)=s^2+p'(v).
\label{eq:Jacobian}
\end{equation}
Its trace and determinant are
\[
\operatorname{tr}\mathcal{A}(v_e)
=-\frac{\mu s}{\sigma}v_e^{3/2},\qquad
\det\mathcal{A}(v_e)=\frac{F'(v_e;s)}{\sigma}.
\]
The following lemma classifies the equilibrium according to the eigenvalues
of $\mathcal{A}(v_e)$.

\begin{lemma}
\label{lem:spectrum}
Let $(v_e,0)$ be an equilibrium of \eqref{eq:2Dsystem}, and let
$\mathcal{A}(v_e)$ be the linearization at this equilibrium as defined in
\eqref{eq:Jacobian}. The eigenvalues of $\mathcal{A}(v_e)$ classify
$(v_e,0)$ as follows.
\begin{enumerate}
\item[(i)] If $F'(v_e;s)<0$, then the equilibrium is a saddle.
\item[(ii)] If $F'(v_e;s)>0$, $s>0$, $\mu>0$, and
$(\mu s)^2v_e^3<4\sigma F'(v_e;s)$, then the equilibrium is a stable
focus.
\item[(iii)] If $F'(v_e;s)>0$, $s>0$, $\mu>0$, and
$(\mu s)^2v_e^3\ge 4\sigma F'(v_e;s)$, then the equilibrium is a stable
node, possibly degenerate.
\item[(iv)] If $F'(v_e;s)>0$, $s<0$, and $\mu>0$, then the equilibrium is
an unstable focus or an unstable node, possibly degenerate, according as
the discriminant is negative or nonnegative.
\item[(v)] If $F'(v_e;s)>0$ and $\mu s=0$, then the equilibrium is a
linear center; since the energy $H$ is conserved in this case, the
equilibrium is also a nonlinear center.
\end{enumerate}
If $F'(v_e;s)=0$, at least one eigenvalue is zero; this degenerate case
is not classified in this lemma.
\end{lemma}

\begin{proof}
The characteristic polynomial of the matrix $\mathcal{A}(v_e)$ is
\[
\lambda^2+\frac{\mu s}{\sigma}v_e^{3/2}\lambda
+\frac{F'(v_e;s)}{\sigma}=0.
\]
Let its roots be $\lambda_{1,2}$. By Vieta's formulas,
\[
\lambda_1+\lambda_2=-\frac{\mu s}{\sigma}v_e^{3/2},
\qquad
\lambda_1\lambda_2=\frac{F'(v_e;s)}{\sigma}.
\]
If $F'(v_e;s)<0$, the product of the roots is negative. Hence the roots
are real and have opposite signs, and the equilibrium is a saddle. For
the case $F'(v_e;s)>0$, $\mu>0$, and $s\ne0$, the discriminant of the
characteristic polynomial is
\[
\Delta=\left(\frac{\mu s}{\sigma}v_e^{3/2}\right)^2
-\frac{4F'(v_e;s)}{\sigma}
=\frac{(\mu s)^2v_e^3-4\sigma F'(v_e;s)}{\sigma^2}.
\]
If $\Delta<0$, the roots are complex conjugates, with real part
\[
\operatorname{Re}\lambda_{1,2}
=-\frac{\mu s}{2\sigma}v_e^{3/2}.
\]
If $\Delta>0$, the roots are real, and their common sign is the sign of
their sum, which is opposite to the sign of $s$. Thus, when $s>0$,
$\Delta<0$ gives a stable focus and $\Delta>0$ gives a stable node; when $s<0$,
the corresponding equilibria are an unstable focus and an unstable
node. The conditions $\Delta<0$ and $\Delta>0$ are equivalent to
$(\mu s)^2v_e^3<4\sigma F'(v_e;s)$ and the reverse inequality,
respectively. If $\Delta=0$, the two real roots coincide. Since the
off-diagonal entry of $\mathcal{A}(v_e)$ is $1$, the matrix is not a
scalar matrix, and the repeated eigenvalue gives a degenerate node.

If $\mu s=0$, the trace of $\mathcal{A}(v_e)$ is zero. Since
$F'(v_e;s)>0$, the roots are purely imaginary,
\[
\lambda_{1,2}=\pm i\sqrt{\frac{F'(v_e;s)}{\sigma}},
\]
so the equilibrium is a linear center. The energy identity
\eqref{eq:dHdy} shows that $H$ is conserved when $\mu s=0$. Moreover,
$\nabla H(v_e,0)=0$ and the Hessian at the equilibrium is
\[
D^2H(v_e,0)=\operatorname{diag}\!\left(\frac{F'(v_e;s)}{\sigma},1\right),
\]
which is positive definite. By the Morse lemma, sufficiently small
nonzero level sets of $H$ are therefore closed curves surrounding
$(v_e,0)$. They are invariant under the flow, so the equilibrium is a
nonlinear center. This proves all the cases in the statement.
\end{proof}

\medskip
\begin{proof}[\textbf{Proof of Theorem~\ref{thm:persist}}]

For $\mu=0$ the system \eqref{eq:2Dsystem}
reduces to the Hamiltonian system \eqref{eq:ham}. Since \eqref{eq:H1}
and \eqref{eq:H2} hold at $s=s_0$, the sign condition \eqref{eq:H3} follows by
Corollary~\ref{cor:potential-vdw}; hence $\Phi(v;s_0)<0$ on
$(v_-,v_+)$, and the level set $\{H=0\}$ splits into the two branches
\[
\eta=\pm\sqrt{-2\Phi(v;s_0)/\sigma}.
\]
The upper branch is a strictly
increasing heteroclinic orbit $\Gamma_0:\mathbf{q}_0(y)=(V_0(y),\eta_0(y))$
of \eqref{eq:ham}, the capillarity profile of Theorem~\ref{thm:mu0}; by
the subsonic condition \eqref{eq:H1} and
Lemma~\ref{lem:spectrum}(i) its endpoints are saddle equilibria.

Since \eqref{eq:2Dsystem} is linear in $\mu$, we write it exactly as the unperturbed Hamiltonian field plus a perturbation of order $\mu$,
\[
\dot{\mathbf{x}}=\mathbf{f}_0(\mathbf{x};s)+\mu\,\mathbf{g}(\mathbf{x};s)
\]
with $\mathbf{x}=(V,\eta)$ and
\[
\mathbf{f}_0=\begin{pmatrix}\eta\\ -\frac1\sigma F(V;s)\end{pmatrix},
\qquad
\mathbf{g}=\begin{pmatrix}0\\ -\frac{s}{\sigma} V^{3/2}\eta\end{pmatrix}.
\]
We determine the shifted wave speed by measuring the two branches on a
fixed transverse section. Choose the section
\[
\Sigma_*=\{V=V_*\},\qquad V_*:=v_+(s_0)-\delta
\]
with $\delta>0$ small enough that both branches cross $\Sigma_*$ transversely
for $s$ near $s_0$ and small $\mu$; in this persistent regime neither
branch turns, so both heights are positive. Write $\eta_s(s,\mu)$ and
$\eta_u(s,\mu)$ for the heights at which the stable manifold of $v_+(s)$ and
the unstable branch from $v_-$ meet $\Sigma_*$, and define the splitting
function
\[
E(s,\mu):=\frac12\bigl(\eta_s(s,\mu)^2-\eta_u(s,\mu)^2\bigr).
\]
On the region where both heights are positive, the heteroclinic connection exists
exactly when $E=0$. Indeed, $E=0$ gives $\eta_s=\eta_u$, so the two branches
coincide at the section and, by uniqueness of the solutions of the planar
system, the unstable branch follows the stable manifold into $v_+(s)$;
conversely, a heteroclinic orbit has the two branches coincident and hence
$E=0$.

We first evaluate $E$ at $\mu=0$. The unperturbed system is Hamiltonian, so
the unstable branch runs on the level $H=0$ and the stable branch on the
level $H_0(s)$, where
\[
H_0(s):=H(v_+(s),0)-H(v_-,0)=\frac1\sigma\Phi(v_+(s);s);
\]
here $v_+(s)$ is the subsonic vapor root of $F(v_+;s)=0$, and $H_0(s)=0$ is
exactly the generalized Maxwell equal-area rule \eqref{eq:H2}. At the common section, write the two conservation laws $H(V_*,\eta_u)=0$ and $H(V_*,\eta_s)=H_0(s)$. Substituting the definition $H(V,\eta;s)=\frac12\eta^2+\frac1\sigma\Phi(V;s)$ and solving for $\frac12\eta^2$ gives
\[
\frac12\eta_u^2=-\frac{\Phi(V_*;s)}{\sigma},\qquad
\frac12\eta_s^2=H_0(s)-\frac{\Phi(V_*;s)}{\sigma},
\]
and subtraction gives
\[
E(s,0)=H_0(s).
\]

We next compute the first-order dependence on $\mu$. At $\Sigma_*$ one has
$E=H_s-H_u$, where $H_s$ and $H_u$ denote the energy levels of the stable
and unstable branches at the section; the potential parts cancel because
both branches are evaluated at the same $V_*$. Fix $s=s_0$, and let
$\mathbf q^u(y;\mu)$ and $\mathbf q^s(y;\mu)$ parametrize the perturbed
unstable and stable branches. Their transverse section crossings occur at
$y=Y_u(\mu)$ and $y=Y_s(\mu)$, respectively, with
$Y_u(0)=Y_s(0)=y_*$, where $y_*$ is the point at which $\Gamma_0$ meets
the section. Both parametrizations reduce to $\mathbf q_0$ at $\mu=0$.
Along either perturbed branch,
\[
\frac{dH}{dy}=\mu\,\nabla_{\mathbf x}H\cdot\mathbf g.
\]
The unstable branch starts at $(v_-,0)$, where $H=0$, while the stable
branch terminates at $(v_+,0)$, where $H=0$ because $s_0$ satisfies the
equal-area condition. Consequently, the exact energy levels at the section
are
\[
H_u(\mu)=\mu\int_{-\infty}^{Y_u(\mu)}
\nabla_{\mathbf x}H(\mathbf q^u;s_0)\cdot
\mathbf g(\mathbf q^u;s_0)\,dy,
\]
and
\[
H_s(\mu)=-\mu\int_{Y_s(\mu)}^{\infty}
\nabla_{\mathbf x}H(\mathbf q^s;s_0)\cdot
\mathbf g(\mathbf q^s;s_0)\,dy.
\]
These are integrals along the perturbed branches, not exact integrals along
$\Gamma_0$. The parameter-dependent saddle-manifold theorem gives smooth
dependence on compact intervals and uniform exponential tail bounds for
small $\mu$. Hence the improper integrals may be differentiated at
$\mu=0$. The derivatives of $Y_u$ and $Y_s$ make no contribution at
$\mu=0$, because the energy derivative in both integrals already contains
the factor $\mu$. It follows that
\[
\partial_\mu H_u(0)=\int_{-\infty}^{y_*}
\nabla_{\mathbf x}H(\mathbf q_0;s_0)\cdot
\mathbf g(\mathbf q_0;s_0)\,dy,
\]
and
\[
\partial_\mu H_s(0)=-\int_{y_*}^{\infty}
\nabla_{\mathbf x}H(\mathbf q_0;s_0)\cdot
\mathbf g(\mathbf q_0;s_0)\,dy.
\]
Since $E=H_s-H_u$, subtraction gives
\[
\partial_\mu E(s_0,0)
=-\int_{-\infty}^{\infty}\nabla_{\mathbf x}H(\mathbf q_0;s_0)\cdot
\mathbf g(\mathbf q_0;s_0)\,dy.
\]
The integral on the right is the first-order Melnikov integral~\cite{melnikov1963}, denoted $M_1(s_0)$ to emphasize the reference speed.
Since $\nabla_{\mathbf x}H=(F(V;s_0)/\sigma,\eta_0)$ along $\Gamma_0$,
\[
\nabla_{\mathbf x}H\cdot\mathbf g
=-\frac{s_0}{\sigma}V^{3/2}\eta_0^2,\qquad
M_1(s_0)=-\frac{s_0}{\sigma}\mathcal I_0,
\]
with $\mathcal I_0$ as defined in \eqref{eq:Idef}. We therefore have
\[
\partial_\mu E(s_0,0)=-M_1(s_0)=\frac{s_0}{\sigma}\mathcal I_0>0,
\]
because $M_1(s_0)<0$.

Combining the two contributions by a first-order Taylor expansion in $\mu$ about $\mu=0$,
\[
E(s,\mu)=E(s,0)+\mu\,\partial_\mu E(s,0)+O(\mu^2),
\]
where $E(s,0)=H_0(s)$ and, by smooth dependence,
\[
\partial_\mu E(s,0)=\partial_\mu E(s_0,0)+O(s-s_0)=-M_1(s_0)+O(s-s_0).
\]
Substitution gives
\[
E(s,\mu)=H_0(s)-\mu M_1(s_0)+O\bigl(\mu^2,\mu(s-s_0)\bigr),
\]
so a persistent heteroclinic connection requires
\[
H_0(s)-\mu M_1(s_0)+O\bigl(\mu^2,\mu(s-s_0)\bigr)=0.
\]
This equation is nondegenerate. Since $v_+(s)$ solves $F(v_+;s)=0$,
differentiating $\Phi(v_+(s);s)$ with respect to $s$ gives
\[
\frac{d}{ds}\Phi(v_+(s);s)
=\underbrace{F(v_+;s)v_+'(s)}_{=0}
+\int_{v_-}^{v_+}2s(\tilde v-v_-)\,d\tilde v,
\]
where the boundary term vanishes because $F(v_+(s);s)=0$ for every $s$. Hence
\[
\frac{dH_0}{ds}(s_0)=\frac{s_0}{\sigma}(v_+-v_-)^2\neq0,
\]
and consequently
\[
\partial_s E(s_0,0)=\frac{dH_0}{ds}(s_0)\neq0.
\]

Since $\partial_s E(s_0,0)=\frac{dH_0}{ds}(s_0)\neq0$, the implicit
function theorem applied to $E(s,\mu)=0$ gives a unique smooth function
$s=s(\mu)$ near $\mu=0$ with $s(0)=s_0$ and $E(s(\mu),\mu)=0$. Setting
the expansion of $E$ above equal to zero and solving for $s-s_0$ yields
\[
s(\mu)=s_0-\frac{\mu\,\mathcal I_0}{(v_+-v_-)^2}+O(\mu^2),
\]
which is \eqref{eq:smu}. To see how the right end state moves, set $\Delta v=v_+(\mu)-v_+$ and $\Delta s=s(\mu)-s_0$. Expanding the identity $F(v_+(\mu);s(\mu))=0$ at $(v_+,s_0)$ by the two-variable first-order Taylor formula and using $F(v_+;s_0)=0$ gives
\[
0=\partial_vF(v_+;s_0)\Delta v+\partial_sF(v_+;s_0)\Delta s
+O(\Delta v^2,\Delta v\,\Delta s,\Delta s^2).
\]
Since $\partial_vF(v_+;s_0)<0$ is nonzero, the implicit function theorem gives a smooth solution $v=g(s)$ with $g(s_0)=v_+$. Its one-variable expansion is
\[
\Delta v=g'(s_0)\Delta s+O(\Delta s^2),\qquad
g'(s_0)=-\frac{\partial_sF(v_+;s_0)}{\partial_vF(v_+;s_0)}.
\]
Hence $\Delta v=O(\Delta s)$. Consequently $\Delta v^2$ and $\Delta v\,\Delta s$ are both $O(\Delta s^2)$ and may be absorbed into the remainder, so
\[
v_+(\mu)-v_+
=-\frac{\partial_sF(v_+;s_0)}{\partial_vF(v_+;s_0)}(s(\mu)-s_0)
+O((s(\mu)-s_0)^2).
\]
By \eqref{eq:smu}, $s(\mu)-s_0=O(\mu)$, hence $v_+(\mu)-v_+=O(\mu)$.

More precisely, differentiating $F(v_+(\mu);s(\mu))=0$ and using
\eqref{eq:smu} gives
\begin{equation}
\left.\frac{dv_+(\mu)}{d\mu}\right|_{\mu=0}
=\frac{2s_0\mathcal I_0}
{\partial_vF(v_+;s_0)(v_+-v_-)}<0.
\end{equation}
The Rankine--Hugoniot relation
$u_+(\mu)=u_--s(\mu)(v_+(\mu)-v_-)$ then yields
$u_+(\mu)-u_+=O(\mu)$.

It remains to justify the uniqueness in the theorem. Since $\partial_s E(s_0,0)\neq0$, the implicit function theorem applied to $E(s,\mu)=0$ yields a locally unique zero, namely the speed $s(\mu)$ in \eqref{eq:smu}; thus the connection speed is unique near $s_0$. Once this speed is fixed, the unstable and stable manifolds coincide along the heteroclinic orbit: in an autonomous planar system two solutions meeting at one point coincide by uniqueness of the initial-value problem, and the only remaining freedom is the translation $y\mapsto y+y_0$, which leaves the system invariant. Hence the profile is unique up to translation among profiles near $V_0$.

After shrinking $\mu_0$ if necessary, the persistent heteroclinic connection is
strictly increasing. Indeed, $\eta_0$ is bounded below by a positive
constant on any fixed compact middle arc of $\Gamma_0$, so smooth
dependence gives $\eta_\mu>0$ there; near the two endpoints, the local
unstable and stable manifold graphs have positive heights. These three
arcs cover the whole connection, and hence
$V_\xi=V^{5/2}\eta_\mu>0$.

Finally, the exponential decay follows from the linearization at the
endpoints. Setting \(V=v_\pm(\mu)+z\) in the second-order equation
\eqref{eq:twODE}, with \(v_-(\mu):=v_-\), and retaining the viscous
first-derivative term gives the characteristic equation
\[
\lambda^2+\frac{\mu s(\mu)}{\sigma}v_\pm(\mu)^4\lambda
+\frac{v_\pm(\mu)^5}{\sigma}F'(v_\pm(\mu);s(\mu))=0.
\]
Define
\[
P_\pm(\mu):=\frac{\mu s(\mu)}{\sigma}v_\pm(\mu)^4,\qquad
Q_\pm(\mu):=-\frac{v_\pm(\mu)^5}{\sigma}
F'(v_\pm(\mu);s(\mu)).
\]
For small \(\mu\), \(Q_\pm(\mu)>0\), so the two roots
\(-P_\pm/2\pm\sqrt{P_\pm^2/4+Q_\pm}\) are real and have opposite signs.
The unstable rate at the left endpoint and the stable decay rate at the
right endpoint are respectively
\[
\Lambda_-(\mu)=-\frac{P_-(\mu)}2+
\sqrt{\frac{P_-(\mu)^2}{4}+Q_-(\mu)},\qquad
\Lambda_+(\mu)=\frac{P_+(\mu)}2+
\sqrt{\frac{P_+(\mu)^2}{4}+Q_+(\mu)},
\]
and both are strictly positive. The stable and unstable manifold theorem at
the hyperbolic saddles therefore gives the asserted exponential decay in
the \(\xi\)-variable. This completes the proof of Theorem~\ref{thm:persist}.
\end{proof}

The proof of Theorem~\ref{thm:persist} applies the implicit function theorem at $(s,\mu)=(s_0,0)$, where the required nondegeneracy is the simple zero
\[
E(s_0,0)=0,\qquad \partial_s E(s_0,0)\neq0.
\]
This holds for $s_0\neq0$. At $s_0=0$ it fails: the Hamiltonian system depends on $s$ only through $s^2$, so $\partial_s E(0,0)=0$, whereas the damped system has no such reflection symmetry. Near $s=0$ the vector field depends on $(s,\mu)$ only through $\gamma=s^2$ and $d=s\mu$, so the degeneracy is confined to the wave-speed direction. We therefore follow Lin~\cite{lin1990} and take the Rayleigh-line intercept $\varpi$ as the unknown, writing the splitting function as $E(\varpi,\gamma,d)$ and verifying $\partial_\varpi E(\bar p,0,0)\neq0$.

\medskip
\begin{proof}[\textbf{Proof of Theorem~\ref{thm:degenerate}}]
We measure the separation between the two branches on a transverse
section, that is, a curve in the phase plane crossed transversely by both
branches; the precise section is fixed below. Near $(s,\mu)=(0,0)$ (the
stationary inviscid capillarity phase-transition solution), the vector field
depends on the two independent combinations
\[
\gamma:=s^2,\qquad d:=s\mu.
\]
Writing the Rayleigh-line intercept as
\[
\varpi:=\gamma v_-+p(v_-),
\]
the function $F$ defined in~\eqref{eq:F} is reparametrized as
\[
G_\gamma(v;\varpi):=\gamma v+p(v)-\varpi=F(v;s),
\]
where the Rayleigh line reads $p=\varpi-\gamma v$. At
$(\gamma,d,\varpi)=(0,0,\bar p)$, the endpoints
are $\alpha_0,\beta_0$, and they satisfy $G_\gamma(\alpha_0;\bar p)=G_\gamma(\beta_0;\bar p)=0$.
Since
\[
\partial_v G_\gamma(v;\varpi)=\gamma+p'(v),
\]
this derivative equals $p'(\alpha_0)$ and $p'(\beta_0)$ at
$(\gamma,v)=(0,\alpha_0)$ and $(0,\beta_0)$, hence is nonzero. The implicit
function theorem therefore gives, in a neighborhood of $(0,\bar p)$, unique
smooth functions $v_\pm(\varpi,\gamma)$ with
\[
v_-(\bar p,0)=\alpha_0,\qquad v_+(\bar p,0)=\beta_0,\qquad
G_\gamma(v_\pm(\varpi,\gamma);\varpi)=0.
\]
Differentiating with respect to $\varpi$, the identity
$G_\gamma(v_\pm(\varpi,\gamma);\varpi)=0$ gives
\[
\partial_\varpi v_\pm(\varpi,\gamma)=\frac{1}{\gamma+p'(v_\pm(\varpi,\gamma))},
\]
which is finite for $(\varpi,\gamma)$ near $(\bar p,0)$. For sufficiently small
$(\gamma,d)$, the traveling-wave system is
\begin{equation}
\dot V=\eta,\qquad
\sigma\dot\eta=-G_\gamma(V;\varpi)-dV^{3/2}\eta.
\end{equation}
We measure the two branches on the transverse section
\[
\Sigma_*:=\{V=V_*\},\qquad V_*:=\frac{\alpha_0+\beta_0}{2},
\]
where $V_*$ is a specific volume strictly between the two reference end states, $\alpha_0<V_*<\beta_0$; taking the midpoint is merely a convenient choice. At $(\varpi,\gamma,d)=(\bar p,0,0)$ the stationary profile meets $\Sigma_*$ with $\dot V=\eta>0$, hence transversely because the tangent of $\Sigma_*$ points in the $\eta$-direction. By the parameter-dependent stable and unstable manifold theorem~\cite{guckenheimerholmes1983}, the two branches persist and depend smoothly on the parameters. As transversality is an open condition, preserved under $C^1$ perturbation, both branches still cross $\Sigma_*$ transversely at positive heights for small $(\gamma,d)$. We denote their heights at this section by $\eta_u(\varpi,\gamma,d)$ and
$\eta_s(\varpi,\gamma,d)$, and define the separation function
\[
E(\varpi,\gamma,d):=\frac12\bigl(\eta_s^2-\eta_u^2\bigr).
\]
The heights depend smoothly on $(\varpi,\gamma,d)$. Since both heights are
positive, $E=0$ is equivalent to $\eta_s=\eta_u$ at the section; uniqueness
for the planar ordinary differential equation then shows that this
condition is equivalent to a heteroclinic connection. At $d=0$ the system is Hamiltonian and its energy is conserved. Since
$\Phi(v_-;s)=0$, the unstable branch leaving $(v_-,0)$ lies on the level
$H=0$, while the stable branch entering $(v_+,0)$ lies on the level
$\frac1\sigma\mathcal J(\varpi,\gamma)$, where
\[
\mathcal J(\varpi,\gamma):=
\int_{v_-(\varpi,\gamma)}^{v_+(\varpi,\gamma)}G_\gamma(q;\varpi)\,dq=\Phi(v_+;s).
\]
At the common section $V=V_*$, conservation of energy gives
\[
\frac12\eta_u^2=-\frac1\sigma\Phi(V_*;s),\qquad
\frac12\eta_s^2=\frac1\sigma\mathcal J(\varpi,\gamma)-\frac1\sigma\Phi(V_*;s).
\]
Subtracting these two identities, the common potential term cancels and yields
\[
E(\varpi,\gamma,0)=\frac1\sigma\mathcal J(\varpi,\gamma).
\]
Differentiating $\mathcal J$ with respect to $\varpi$, and using $G_\gamma(v_\pm;\varpi)=0$ and $\partial_\varpi G_\gamma=-1$, we obtain
\[
\partial_\varpi\mathcal J
=G_\gamma(v_+;\varpi)\,\partial_\varpi v_+-G_\gamma(v_-;\varpi)\,\partial_\varpi v_-
+\int_{v_-}^{v_+}\partial_\varpi G_\gamma(q;\varpi)\,dq=-(v_+-v_-).
\]
At $(\varpi,\gamma,d)=(\bar p,0,0)$, where $v_-=\alpha_0$ and $v_+=\beta_0$,
\[
\partial_\varpi E(\bar p,0,0)
=\frac1\sigma\partial_\varpi\mathcal J(\bar p,0)
=-\frac{\beta_0-\alpha_0}{\sigma}\neq0.
\]
We apply the implicit function theorem to the scalar equation $E(\varpi,\gamma,d)=0$ at the point $(\varpi,\gamma,d)=(\bar p,0,0)$, regarding $\varpi$ as the unknown and $(\gamma,d)$ as the parameters; the nondegeneracy condition is precisely $\partial_\varpi E(\bar p,0,0)\neq0$ established above. Hence there is a unique smooth function $\widehat\varpi(\gamma,d)$ near $(\gamma,d)=(0,0)$ such that
$E(\widehat\varpi(\gamma,d),\gamma,d)=0$. The endpoints
$\widehat v_\pm(\gamma,d):=v_\pm(\widehat\varpi(\gamma,d),\gamma)$ and the heteroclinic orbit joining them
depend smoothly on $(\gamma,d)$. Thus $(s,\mu)$ can be prescribed locally,
whereas $\varpi$ is selected by the connection condition $E(\varpi,\gamma,d)=0$ that the two branches coincide. Returning to the original parameters by the substitution $\gamma=s^2$, $d=s\mu$, the functions $\widehat\varpi(\gamma,d)$, $\widehat v_\pm(\gamma,d)$ and the heteroclinic orbit become smooth functions of $(s,\mu)$; this proves the existence and smooth dependence asserted in Theorem~\ref{thm:degenerate}. Strict monotonicity follows by covering the orbit with three overlapping arcs, as in the proof of Theorem~\ref{thm:persist}. On a fixed compact middle arc of the unperturbed orbit, $\bar\eta$ has a positive lower bound, so smooth dependence on $(\gamma,d)$ gives $\eta>0$ on that arc after shrinking the parameter neighborhood. Near the two hyperbolic saddle endpoints, the selected unstable and stable manifolds are smooth graphs whose positive heights and positive spatial slopes persist for small $(\gamma,d)$. These endpoint graphs and the compact middle arc cover the entire connection. Since $V_\xi=V^{5/2}\eta$ and $V>0$, it follows that $V_\xi>0$ everywhere, so the profile is strictly increasing.

We next expand $\widehat\varpi$ and the endpoints to first order in
$(\gamma,d)$, using only the exact splitting function and the endpoint algebraic
equations. No global Taylor expansion of the heteroclinic profile is needed.
The identity $E(\varpi,\gamma,0)=\mathcal J(\varpi,\gamma)/\sigma$ gives two of the
required derivatives. Since the boundary terms vanish when
$G_\gamma(v_\pm;\varpi)=0$, the $\gamma$-derivative is
\[
\partial_\gamma\mathcal J=\int_{v_-}^{v_+}q\,dq
=\frac{v_+^2-v_-^2}{2},
\]
so at $(\varpi,\gamma,d)=(\bar p,0,0)$,
\[
\partial_\gamma E=\frac{\beta_0^2-\alpha_0^2}{2\sigma};
\]
the value of $\partial_\varpi E$ was computed above.
To compute the $d$-derivative, fix $(\varpi,\gamma)=(\bar p,0)$ and write the
system as the stationary Hamiltonian field plus $d\mathbf g_d$, where
\[
\mathbf g_d(V,\eta):=
\begin{pmatrix}0\\-\dfrac{V^{3/2}\eta}{\sigma}\end{pmatrix}.
\]
The same first-order Melnikov computation on a transverse section as in
the proof of Theorem~\ref{thm:persist}, with $d$ playing the role of the
perturbation parameter and with the midpoint section fixing the time
translation, gives
\[
\partial_dE(\bar p,0,0)
=-\int_{\mathbb R}\nabla H(\bar V,\bar\eta)\cdot
\mathbf g_d(\bar V,\bar\eta)\,dy
=\frac1\sigma\int_{\mathbb R}\bar V^{3/2}\bar\eta^2\,dy
=\frac{\mathcal I(\bar V)}{\sigma}.
\]
The implicit function theorem yields
\[
\partial_\gamma\widehat\varpi(0,0)
=-\frac{\partial_\gamma E}{\partial_\varpi E}
=\frac{\alpha_0+\beta_0}{2},
\qquad
\partial_d\widehat\varpi(0,0)
=-\frac{\partial_dE}{\partial_\varpi E}
=(\beta_0-\alpha_0)\mathcal R,
\]
where $\mathcal I(\bar V)=\mathcal R(\beta_0-\alpha_0)^2$ by definition.
Hence
\begin{equation}
\widehat\varpi(\gamma,d)=\bar p+\varpi_1+O((|\gamma|+|d|)^2),
\qquad
\varpi_1:=\frac{\gamma}{2}(\alpha_0+\beta_0)
+d(\beta_0-\alpha_0)\mathcal R.
\label{eq:piB}
\end{equation}
The endpoint functions $\widehat v_\pm(\gamma,d)$ are smooth by the
implicit-function construction above. Denote their first-order Taylor terms
by
\[
A_\pm:=\gamma\,\frac{\partial\widehat v_\pm}{\partial\gamma}(0,0)
+d\,\frac{\partial\widehat v_\pm}{\partial d}(0,0),
\]
so that
\[
\widehat v_-(\gamma,d)=\alpha_0+A_-+O((|\gamma|+|d|)^2),\qquad
\widehat v_+(\gamma,d)=\beta_0+A_++O((|\gamma|+|d|)^2).
\]
These expansions use only the smoothness of the finite-dimensional endpoint
functions. Substituting them into
$\gamma\widehat v_\pm+p(\widehat v_\pm)=\widehat\varpi$, using
$p(\alpha_0)=p(\beta_0)=\bar p$ and retaining first-order terms gives
\[
p'(\alpha_0)A_-+\gamma\alpha_0=\varpi_1,\qquad
p'(\beta_0)A_++\gamma\beta_0=\varpi_1.
\]
Solving these two equations for $A_\pm$ and substituting \eqref{eq:piB}
gives
\begin{align*}
\widehat v_-(\gamma,d)-\alpha_0
&=\frac{\beta_0-\alpha_0}{-p'(\alpha_0)}
\Bigl(-\frac\gamma2-d\mathcal R\Bigr)+O((|\gamma|+|d|)^2),\\
\widehat v_+(\gamma,d)-\beta_0
&=\frac{\beta_0-\alpha_0}{-p'(\beta_0)}
\Bigl(\frac\gamma2-d\mathcal R\Bigr)+O((|\gamma|+|d|)^2).
\end{align*}
Substituting $\gamma=s^2$ and $d=s\mu$ into the two expansions above gives
remainders $O((s^2+|s\mu|)^2)$, which proves
\eqref{eq:vmexpand}--\eqref{eq:vpexpand}. Finally, we fix a sufficiently small $\mu>0$ and differentiate the
left-endpoint expansion with respect to $s$:
\[
\frac{\partial v_-}{\partial s}
=\frac{\beta_0-\alpha_0}{-p'(\alpha_0)}(-s-\mu\mathcal R)
+O\bigl((s^2+|s\mu|)(|s|+\mu)\bigr).
\]
After we shrink the parameter neighborhood, this derivative is negative for
$0<s<\delta$; thus the positive-speed solution is unique as $s\to0^+$. On the negative-speed branch it vanishes at
$s_f=-\mu\mathcal R+O(\mu^3)$: for $s=O(\mu)$ the derivative remainder
$O((s^2+|s\mu|)(|s|+\mu))$ above is $O(\mu^3)$. At this speed,
\[
\frac{\partial^2v_-}{\partial s^2}(s_f,\mu)
=\frac{\beta_0-\alpha_0}{p'(\alpha_0)}+O(\mu^2)<0,
\]
so the fold on the negative-speed branch is nondegenerate; with
$C_0:=(\beta_0-\alpha_0)/(-p'(\alpha_0))>0$, its value is
$v_-(s_f,\mu)=\alpha_0+\tfrac12C_0\mathcal R^2\mu^2+O(\mu^4)$.
Uniform exponential decay
follows by the same endpoint argument as at the end of the proof of
Theorem~\ref{thm:persist}, with every profile fixed at its first upward
midpoint crossing $V(0)=(v_-+v_+)/2$, $V'(0)>0$: for small $(s,\mu)$, each endpoint
characteristic equation has one positive and one negative root, and the
corresponding exponential decay rates in the spatial variable stay in a
compact interval bounded away from zero on the stated parameter range.
This completes the proof of Theorem~\ref{thm:degenerate}.
\end{proof}

\section{Proof of Lemma 3.1, Theorem 3.4, and Corollary 3.1}
\label{sec:fixedvisc}

\hspace{2em}We begin with the spectral restriction on the left end state of a saddle--saddle heteroclinic orbit.

\begin{lemma}
\label{lem:endpoint}
The left end state of a heteroclinic orbit connecting two saddle equilibria
of \eqref{eq:2Dsystem} cannot lie in the spinodal zone $(\alpha,\beta)$.
\end{lemma}

\begin{proof}
By Lemma~\ref{lem:spectrum}, a saddle equilibrium satisfies
$F'(v_e;s)<0$, i.e., $s^2+p'(v_e)<0$. Since $s^2\ge0$, this implies
$p'(v_e)<0$. For a subcritical van der Waals isotherm, the spinodal
structure gives $p'<0$ on the two hyperbolic branches
$(b,\alpha)\cup(\beta,+\infty)$, and $p'>0$ throughout the spinodal zone
$(\alpha,\beta)$. Hence no equilibrium in $(\alpha,\beta)$ can be a
saddle, and a saddle--saddle heteroclinic orbit cannot have its left end
state in $(\alpha,\beta)$.
\end{proof}

\medskip
Together with the phase-transition condition, Lemma~\ref{lem:endpoint} places the left endpoint on the liquid branch; we keep it fixed from now on. We prove that $\mathcal U$ is nonempty and open, and then construct the connection.

\begin{proof}[\textbf{Proof of Lemma~\ref{lem:nonempty}}]
The argument distinguishes four first-encounter alternatives of the unstable branch: a transverse section crossing above the stable manifold (upper type), a crossing below it (captured), a first turn before the section, and entry into the compact positively invariant region $K_{\mathrm c}$. We first establish openness and disjointness, then verify the two endpoint speeds and the LaSalle alternative.
We first prove that $\mathcal P_{\rm up}$ and $\mathcal P_{\rm cap}$ are open and disjoint. Since the vector field is smooth, the flow depends continuously (indeed $C^1$) on $(\mu,v_-,s)$. Upper type persists because the transverse section crossing and the strict inequality $\eta_u-\eta_s>0$ both persist. The same argument applies to a captured branch that reaches $\Sigma_s$ transversely with $0<\eta_u<\eta_s$. Entry into $K_{\mathrm c}$ also persists because the field points strictly inward along its boundary. At a first finite turn before the section, $v_*>v_c$ and hence $\dot\eta_\mu=-F(v_*;s)/\sigma<0$; the turn is therefore nondegenerate and persists under small perturbations.

The boundary case of a first turn exactly on $\Sigma_s$ requires a separate observation. There $F(v_+(s)-\delta;s)>0$, so
\[
\eta_\mu=0<\eta_s,\qquad
\dot\eta_\mu=-\frac{F(v_+(s)-\delta;s)}{\sigma}<0.
\]
Thus the turning time and turning point depend smoothly on the parameters by the implicit function theorem applied to $\eta_\mu=0$, whose time derivative is nonzero. If the perturbed turn lies on or to the left of the perturbed section, the branch is captured by the turning alternative. If it lies to the right, the branch first crosses the section transversely with a small positive height; continuity gives $0<\eta_u<\eta_s$, so it is again captured. Hence this tangent boundary case also belongs to the interior of $\mathcal P_{\rm cap}$. Consequently both $\mathcal P_{\rm up}$ and $\mathcal P_{\rm cap}$ are open in $(\mu,v_-,s)$. They are disjoint: a first section crossing has one height, which cannot lie both above and below the stable manifold, and a branch whose first turn occurs before or on $\Sigma_s$ cannot subsequently make a first transverse arrival there.

We now restrict to the two endpoint speeds. The condition at $s=0$ is the slice of an open set at the fixed value $s=0$, hence is open in $(\mu,v_-)$. At the other endpoint, $s=s_{\mathrm{EA}}(v_-)$ is a smooth function of $v_-$; pulling the open set back along the smooth embedding $(\mu,v_-)\mapsto(\mu,v_-,s_{\mathrm{EA}}(v_-))$ again gives an open subset of $(\mu,v_-)$. The intersection of these two open subsets is precisely the shooting
set $\mathcal U$ defined in \eqref{eq:shooting}, which is therefore
open; no condition at an interior value of $s$ enters.

For $\mu>0$ and $s>0$, direct computation of the characteristic polynomial of
the matrix $\mathcal{A}(v_c)$ obtained by linearizing the phase-plane system
\eqref{eq:2Dsystem} at the intermediate equilibrium $(v_c,0)$ gives
\[
\lambda^2+\frac{\mu s}{\sigma}v_c^{3/2}\lambda+\frac{F'(v_c;s)}{\sigma}=0.
\]
Because $F'(v_c;s)>0$, the product of the two roots is positive,
whereas their sum $-\frac{\mu s}{\sigma}v_c^{3/2}$ is negative; the
roots are hence either both real and negative, or a complex-conjugate
pair with common negative real part. In either case both eigenvalues
have strictly negative real part, and $(v_c,0)$ is a stable node or
focus (including a repeated-eigenvalue node). A compact
positively invariant region $K_{\mathrm c}$ exists for every such
equilibrium. Indeed, write the field near $(v_c,0)$ as $Az+R(z)$ with
$z=(V-v_c,\eta)$ and $R(z)=O(|z|^2)$, and choose
$Q=Q^{\mathsf T}>0$ with $A^{\mathsf T}Q+QA=-I$. Along a solution,
\[
\frac{d}{dy}\bigl(z^{\mathsf T}Qz\bigr)
=z^{\mathsf T}(A^{\mathsf T}Q+QA)z+2z^{\mathsf T}QR(z)
=-|z|^2+2z^{\mathsf T}QR(z).
\]
The last term is $O(|z|^3)$ and, on a sufficiently small elliptical level
set of $z^{\mathsf T}Qz$, is strictly dominated by $-|z|^2$; the derivative
is then negative, so the ellipse is positively invariant.
Shrinking it places $K_{\mathrm c}$ inside $\{V<v_+(s)-\delta\}$, with
uniform choice for nearby parameters: the coefficients of the linearization
and the quadratic form depend continuously on the parameters, so a fixed
small elliptical sublevel set works in a neighborhood. Thus an orbit converging to
$(v_c,0)$ enters this region; a first finite turn is already counted as
captured by the definition above.

\medskip
We show that $\mathcal U$ is nonempty. At $s=0$ the unstable branch is
the zero-energy branch. We first verify the existence of the equal-area
speed; negativity at $s=0$ and strict monotonicity alone would not
suffice. Fix $s_1>0$ sufficiently small. At the Maxwell liquid endpoint
$v_-=\alpha_0$, one has $\Phi(v_+(0);0)=0$ and, by \eqref{eq:Phis},
\[
\Phi(v_+(s_1);s_1)
=\int_0^{s_1}s\,(v_+(s)-\alpha_0)^2\,ds>0.
\]
By smooth dependence of the subsonic vapor root on $(v_-,s)$, for
$v_-\in(b,\alpha_0)$ sufficiently close to $\alpha_0$ the root
$v_+(s_1)$ still exists and $\Phi(v_+(s_1);s_1)>0$, whereas the
Maxwell construction gives $\Phi(v_+(0);0)<0$. Continuity and the
strict monotonicity \eqref{eq:Phis} therefore give a unique
$s_{\mathrm{EA}}\in(0,s_1)$ satisfying \eqref{eq:sEA}. After shrinking
$s_1$ and the neighborhood of $\alpha_0$ if necessary, the subsonic
condition \eqref{eq:H1} holds for all $0<s\le s_{\mathrm{EA}}$, and
$F(\cdot;s)$ has a unique root $v_c\in(\alpha,\beta)$. We also choose
$v_-$ so close to $\alpha_0$ that $p(\alpha)<p(v_-)<p(\beta)$.

At $s=0$ the damping coefficient $\mu s$ vanishes, so the system reduces
to the conservative Hamiltonian system \eqref{eq:ham}, and $H$ is conserved
along each branch. The unstable branch leaves $(v_-,0)$ with
$H=\Phi(v_-;0)/\sigma=0$, while the stable branch terminates at
$(v_+(0),0)$ with $H=\Phi(v_+(0);0)/\sigma$. On the common section
$\Sigma_0=\{V=v_+(0)-\delta\}$ the two branches therefore satisfy
\[
\frac12\eta_u(0)^2+\frac{\Phi(v_+(0)-\delta;0)}{\sigma}=0,
\qquad
\frac12\eta_s(0)^2+\frac{\Phi(v_+(0)-\delta;0)}{\sigma}
=\frac{\Phi(v_+(0);0)}{\sigma}.
\]
Since $F>0$ on $(v_+(0)-\delta,v_+(0))$, one has
$\Phi(v_+(0)-\delta;0)<\Phi(v_+(0);0)$, and hence
\[
\eta_s(0)^2=\frac{2}{\sigma}\bigl(\Phi(v_+(0);0)-\Phi(v_+(0)-\delta;0)\bigr)>0;
\]
the unstable height is positive because $\Phi(v_+(0)-\delta;0)<0$. Subtracting the two
identities cancels the common potential term and gives
\[
\eta_u(0)^2-\eta_s(0)^2
=-\frac{2}{\sigma}\Phi(v_+(0);0)>0,
\]
because $\Phi(v_+(0);0)<0$ by the Maxwell construction. Therefore $\eta_u(0)>\eta_s(0)$, and $\Gamma_0$ is of upper type for every $\mu>0$.

\medskip
We now fix any $\mu>0$. At $s=s_{\mathrm{EA}}$, strict energy dissipation
gives $H<0$ on every non-equilibrium point of the unstable branch,
whereas $H(v_+,0)=\Phi(v_+;s_{\mathrm{EA}})/\sigma=0$. If the branch
reaches the section, let $V_*:=v_+(s_{\mathrm{EA}})-\delta$ and compare
its energy with that of the stable branch at $V_*$. Since energy
decreases strictly along the stable branch toward $H(v_+,0)=0$, the
stable-branch energy $H_s$ is positive at $V_*$. At the common value
$V_*$ the two branches share the same potential, so
\[
H_u=\frac{\eta_u^2}{2}+\frac{\Phi(V_*)}{\sigma}<0,
\qquad
H_s=\frac{\eta_s^2}{2}+\frac{\Phi(V_*)}{\sigma}>0,
\]
and hence $\eta_u^2<\eta_s^2$. If the arrival is transverse, both heights
are positive and therefore $\eta_u<\eta_s$, the captured alternative; a
tangent arrival has $\eta_u=0<\eta_s$ and is captured by the turning
alternative. Equality would give a heteroclinic connection and contradict
strict energy decrease.

\medskip
For the chosen $v_-$ the only equilibrium of \eqref{eq:2Dsystem} in
$(v_-,v_+)$ is $(v_c,0)$: $p(\alpha)<p(v_-)<p(\beta)$ gives
$F(\beta;s)>0$, and the sign analysis of $F$ in the proof of
Corollary~\ref{cor:potential-vdw} yields $F>0$ on $(\beta,v_+)$ and
$F<0$ on $(v_-,v_c)$. Hence, if the branch does not reach the
section, it remains in $V<v_+-\delta$. Along the branch $H<0$. Since
$\Phi(v_-;s_{\mathrm{EA}})=\Phi(v_+;s_{\mathrm{EA}})=0$, the orbit cannot
reach or cross either endpoint: at either one,
$H=\Phi/\sigma+\eta^2/2\ge0$. Thus $v_-<V<v_+-\delta$, and
$\eta^2\le-2\Phi(V;s_{\mathrm{EA}})/\sigma$ is bounded on this interval;
the forward orbit is therefore bounded. A periodic orbit is impossible because $H$ strictly decreases along every non-equilibrium solution. By the LaSalle invariance principle~\cite{guckenheimerholmes1983}\footnote{The $\omega$-limit set of a forward orbit consists of the points it approaches along some sequence of times tending to infinity, its long-term accumulation points. LaSalle's invariance principle states that, when such an orbit stays in a compact set and an energy $H$ is nonincreasing along it, the $\omega$-limit set is a compact invariant set on which $H$ is constant. Here $\dot H=0$ only when $\eta=0$, so the invariant set is an equilibrium.} the $\omega$-limit of this bounded orbit is therefore an equilibrium. After any finite time $y_0$, the strict decrease of $H$ gives $H(y)\le H(y_0)<0$ for all $y\ge y_0$, which excludes the left equilibrium $(v_-,0)$, where $H=0$; the only equilibrium remaining is $(v_c,0)$. Thus the branch turns, enters $K_{\mathrm c}$, or has $(v_c,0)$ as its
$\omega$-limit; the last alternative is again
captured: in the nodal case the orbit eventually enters the compact positively invariant region
$K_{\mathrm c}$, while convergence to a focus forces a finite turn.
Thus $\Gamma_{s_{\mathrm{EA}}}$ is of captured type. Consequently the
chosen $v_-$ and every $\mu>0$ satisfy the two endpoint conditions in
\eqref{eq:shooting}; in particular, $\mathcal U$ is nonempty. This completes the proof of Lemma~\ref{lem:nonempty}.
\end{proof}

\medskip

\begin{proof}[\textbf{Proof of Theorem~\ref{thm:cross}}]
By the phase-transition condition \eqref{inequality:v} and
Lemma~\ref{lem:endpoint}, the left endpoint lies on the liquid branch, so
we take $v_-\in(b,\alpha_0)$ throughout. Since $F$ is strictly increasing on
$(\alpha,\beta)$ with $F(v_c;s)=0$ and $v_c$ is the unique intermediate
root, we have $F(v;s)<0$ on $(v_-,v_c)$ and $F(v;s)>0$ on $(v_c,v_+)$.
On $(v_-,v_c)$, at any point where $\eta_\mu=0$ the damping term vanishes
and $\dot\eta_\mu=-F(v;s)/\sigma>0$; hence the branch leaving with
$\eta_\mu>0$ remains positive there. On $(v_c,v_+)$, as long as
$\eta_\mu>0$ one has $\dot\eta_\mu<0$, so $\eta_\mu$ decreases strictly and
can meet the axis $\{\eta_\mu=0\}$ at most once. A first-excursion
connection to $(v_+,0)$ along this positive branch is therefore monotone
and crosses the spinodal zone once; nonmonotone connections that overshoot
the section and turn back are not classified here.

By Lemma~\ref{lem:energy}, the energy $H$ is strictly decreasing along
every nonconstant orbit, so a heteroclinic connection can exist only if
$\Phi(v_+;s)<0$. By \eqref{eq:Phis}, $\Phi(v_+;\cdot)$ is strictly
increasing. Since
$\Phi(v_+(0);0)<0$ (equivalently $v_-<\alpha_0$ for a subcritical van der
Waals isotherm) and $\Phi(v_+(s);s)>0$ for some $s>0$, the equation
$\Phi(v_+(s);s)=0$ of the generalized Maxwell equal-area rule has a unique
root
$s_{\mathrm{EA}}>0$; hence the necessary condition $\Phi(v_+;s)<0$ is
equivalent to $s<s_{\mathrm{EA}}$.

Since $(\mu,v_-)\in\mathcal U$, $\Gamma_0$ is of upper type and
$\Gamma_{s_{\mathrm{EA}}}$ is of captured type. By openness jointly in
$(\mu,v_-,s)$, there are $s_*>0$ and $s^*>0$ such that the branch is of
upper type at $s_*$ and of captured type at $s_{\mathrm{EA}}-s^*$. On the
closed interval $I=[s_*,s_{\mathrm{EA}}-s^*]$, the upper-type and
captured-type sets are disjoint relatively open subsets (see
Lemma~\ref{lem:nonempty}), each containing
one endpoint and hence nonempty. Since an interval is connected, it
cannot be the union of two disjoint nonempty relatively open subsets; the
two types therefore leave a point $s_{\mathrm{hit}}\in I$ outside their
union. At this speed the branch cannot reach $\Sigma_s$ with
$\eta_u>\eta_s$, cannot make a transverse arrival with
$0<\eta_u<\eta_s$, cannot have its first turn before or on $\Sigma_s$
(including the tangent case $\eta_u=0<\eta_s$), and cannot enter the
compact positively invariant region. If it reaches $\Sigma_s$, its height
must therefore satisfy $\eta_u=\eta_s>0$, which is the connection
condition. The alternative in which the branch never reaches $\Sigma_s$ is
in fact impossible. Indeed, any turning before a first arrival would occur
before or on $\Sigma_s$ and would therefore be of captured type, so turning
is excluded and the branch remains in $V<v_+-\delta$ with $\eta_\mu>0$. Thus $V$ would be increasing and
bounded. Set
\[
W_{\max}:=\max_{v_-\le V\le v_+-\delta}\frac{-F(V;s)}{\mu sV^{3/2}}<+\infty,
\]
which is finite because $F$ is continuous and $\mu sV^{3/2}>0$ on the compact interval.
Whenever $\eta_\mu\ge W_{\max}$, one has
$\mu sV^{3/2}\eta_\mu\ge-F(V;s)$ for every $V$ in the interval, and the
second equation in \eqref{eq:2Dsystem} then gives $\dot\eta_\mu\le0$.
Thus $\eta_\mu$ cannot increase beyond $W_{\max}$, which supplies a uniform
upper bound. The bounded
forward orbit, with $V$ strictly increasing, therefore has a limit
$L\le v_+-\delta$. Its $\omega$-limit is the equilibrium $(L,0)$, the
only invariant point on the line $V=L$, which gives $\eta_\mu\to0$ and
$F(L;s)=0$; since $V>v_-$ and $v_c$ is the only
zero of $F$ in $(v_-,v_+-\delta]$, this forces $L=v_c$. This is impossible.
Indeed, because $V$ is strictly increasing, a branch that has already passed
$v_c$ cannot converge back to it. The only remaining possibility is that the
branch converges to $(v_c,0)$ without crossing $v_c$, which is of captured
type: in the nodal case it eventually enters the compact positively invariant region
$K_{\mathrm c}$, while convergence to a focus forces a finite turning. Either
way we contradict the choice of $s_{\mathrm{hit}}$ outside the captured set. Consequently
the branch reaches $\Sigma_s$ with $\eta_u=\eta_s$, and
$\eta_\mu>0$ throughout; the profile is monotone and crosses the
spinodal zone once.

It remains to justify uniqueness of the constructed monotone connection
on the selected branches. For the fixed speed $s_{\mathrm{hit}}$, both end
states are hyperbolic saddles. The shooting construction uses the positive
unstable branch of $W^u(v_-)$ and the left, positive-height stable branch of
$W^s(v_+)$. On the transverse section $\Sigma_{s_{\mathrm{hit}}}$, where
$\dot V=\eta_\mu>0$ and $\delta$ is small, each of these branches has
exactly one intersection point (the unstable branch because
$\eta_\mu>0$, and the stable branch because, by the stable manifold theorem
and $F'(v_+;s_{\mathrm{hit}})<0$, $W^s(v_+)$ is a graph over
$V$ near $v_+$), and the condition
$h=0$ says that these two points coincide. The
selected branches are thus joined at that point into one heteroclinic orbit,
and uniqueness of the initial value problem for the traveling-wave ODE fixes
that orbit from the common point. Since the system is autonomous, a spatial
translation leaves the phase-plane curve unchanged and is the only remaining
freedom on these branches. Other global branches or multi-turn connections
are not addressed by this uniqueness statement.

Finally, the exponential decay toward the endpoints follows from the
linearization at the hyperbolic saddles (Lemma~\ref{lem:spectrum}) and the
stable and unstable manifold theorem. As in the proof of
Theorem~\ref{thm:persist}, the characteristic equation at $v_\pm$, now
evaluated at $s=s_{\mathrm{hit}}$, has two real roots of opposite signs; the
positive root at the left state and the negative root at the right state give
strictly positive decay rates. The stable and unstable manifold theorem
therefore yields exponential decay. Moreover, since
$V_\mu'=V_\mu^{5/2}\eta_\mu$ and $V_\mu$ remains in the compact interval
$[v_-,v_+]$, the derivative $V_\mu'$ decays at the same exponential rate as
$\eta_\mu$. This completes the proof.
\end{proof}

\medskip

It remains to prove the kinetic relation for the explicit domain $\mathcal D$, valid for every viscosity.

\begin{proof}[\textbf{Proof of Corollary~\ref{cor:kinetic}}]
The proof proceeds in three steps: the kinetic relation at every viscosity, uniqueness of the monotone speed at fixed $(\mu,\sigma)$, and strict decrease of the selected speed in $r=\mu/\sqrt\sigma$ at fixed $s$.
The two endpoint conditions follow for every $\mu>0$ exactly as in the
second part of Lemma~\ref{lem:nonempty}: at $s=0$ the height comparison
$\eta_u-\eta_s$ is positive because $\Phi(v_+(0);0)<0$, while at
$s=s_{\mathrm{EA}}$ strict dissipation makes the outgoing energy negative
and the stable-branch energy at the section positive. The root and sign
conditions defining $\mathcal D$ ensure that the only remaining
alternative before the section is a first turn or entry into the compact
positively invariant region $K_{\mathrm c}$. This proves the kinetic relation for every viscosity.

\medskip
For uniqueness, we write the positive branch leaving the saddle as a graph
$\eta=\eta(V;s)$. It satisfies
\[
\frac{d\eta}{dV}
=-\frac{F(V;s)}{\sigma\eta}
-\frac{\mu s}{\sigma}V^{3/2}.
\]
At the left saddle its slope $\lambda_u(s)$ satisfies
\[
\sigma\lambda_u^2+\mu sv_-^{3/2}\lambda_u+s^2+p'(v_-)=0,
\qquad
\frac{\partial\lambda_u}{\partial s}
=-\frac{2s+\mu v_-^{3/2}\lambda_u}
{2\sigma\lambda_u+\mu sv_-^{3/2}}<0.
\]
The denominator is positive because $\lambda_u>0$. Thus, if $s_2>s_1$, the $s_2$-graph starts strictly below the
$s_1$-graph. At a hypothetical first contact, their derivative difference
would be
\[
-\frac{(s_2^2-s_1^2)(V-v_-)}{\sigma\eta}
-\frac{\mu(s_2-s_1)V^{3/2}}{\sigma}<0,
\]
which is incompatible with contact from below. On the other hand,
\[
v_+'(s)=-\frac{2s(v_+(s)-v_-)}{F'(v_+(s);s)}>0.
\]
If both graphs were monotone connections, $v_+(s_1)$ would be an
interior point of the $s_2$-connection because
$v_+(s_2)>v_+(s_1)$. Hence the $s_2$-graph would be strictly positive
there, whereas the $s_1$-graph would tend to zero. Starting below the
$s_1$-graph and ending above it would force a first contact on
$(v_-,v_+(s_1))$, contradicting the derivative comparison. This proves
uniqueness of the monotone speed and, together with
Theorem~\ref{thm:cross}, existence.

\medskip
To establish the strict ordering, rewrite \eqref{eq:2Dsystem} using
\[
z=\frac{y}{\sqrt\sigma},\qquad w=\sqrt\sigma\,\eta,\qquad
r=\frac{\mu}{\sqrt\sigma}.
\]
Then
\begin{equation}
V_z=w,\qquad w_z=-F(V;s)-rsV^{3/2}w.
\end{equation}
This is the reduced equation used by
Bedjaoui--Chalons--Coquel--LeFloch~\cite{bedjaoui2005}, their
equation~(1.9) with $q=0$, $\lambda=s$, damping parameter $r$,
$\beta(V)=V^{3/2}$, and potential $G=-\Phi$; a positive spatial
reparameterization preserves bounded connections, monotonicity, and the
number of turns, and their pressure hypotheses hold for the subcritical
van der Waals law. Put $\chi=rs$. If $r_2>r_1$ and the selected speeds
satisfied $s_2\ge s_1$, then
$\chi_2=r_2s_2>r_1s_1=\chi_1$. The outgoing slope at the left saddle is strictly
decreasing in $(s,\chi)$, so the second graph starts strictly below the first.
If $s_2>s_1$, the endpoint argument above forces a first interior contact.
The same conclusion holds when $s_2=s_1=:s$. Indeed, at the common right
saddle the stable graph has slope
\[
\lambda_{\mathrm{st}}(\chi)
=\frac{-\chi v_+(s)^{3/2}-\sqrt{\chi^2 v_+(s)^3-4F'(v_+(s);s)}}{2}<0,
\qquad \lambda_{\mathrm{st}}'(\chi)<0.
\]
Since $w\sim\lambda_{\mathrm{st}}(\chi)(V-v_+(s))$ as $V\uparrow v_+(s)$ and
$V-v_+(s)<0$, the second graph lies strictly above the first near the common
right endpoint. Thus a first interior contact exists in either case. At such
a contact the graph derivative difference would be
\[
-\frac{(s_2^2-s_1^2)(V-v_-)}{w}-(\chi_2-\chi_1)V^{3/2}<0,
\]
which is incompatible with contact from below. This contradiction proves
$s_2<s_1$.

\medskip
Finally, the persistent heteroclinic connection in Theorem~\ref{thm:persist} has
positive $\eta$ on its compact middle arc by smooth dependence and in its
two hyperbolic tails by the local invariant-manifold graphs. It is
therefore strictly increasing for all sufficiently small $\mu$. Monotone
speed uniqueness identifies it with the shooting connection.
\end{proof}

\section{Proof of Theorems 3.5--3.8 and Proposition 3.1}
\label{sec:limits}

\hspace{2em} We begin with the vanishing-viscosity limit. When convenient, we write $W=\eta$ for the second phase-plane coordinate.

\medskip
\begin{proof}[\textbf{Proof of Theorem~\ref{thm:mu0limit}}]
We first recall the convergence and first-order expansion of the wave
speed. By Theorem~\ref{thm:persist}, for each $\mu\in(0,\mu_0)$ there exists a
unique smooth speed $s(\mu)$ for which the heteroclinic connection exists, and
the expansion \eqref{eq:smu} gives
\[
s(\mu)=s_0-\frac{\mu \mathcal{I}_0}{(v_+-v_-)^2}+O(\mu^2).
\]
Consequently $s(\mu)\to s_0$ as $\mu\to0^+$. The right endpoint is determined by the Rankine--Hugoniot equation
$F(v_+;s)=0$. At $(v_+,s_0)$ we have $F(v_+;s_0)=0$ and, by the subsonic
condition \eqref{eq:H1},
\[
\partial_v F(v_+;s_0)=s_0^2+p'(v_+)<0.
\]
The implicit function theorem therefore yields a smooth function
$v_+=v_+(s)$ defined near $s_0$, and we set $v_+(\mu):=v_+(s(\mu))$. Since
$s(\mu)\to s_0$, it follows that $v_+(\mu)\to v_+$. The left endpoint $v_-$
is independent of $\mu$.

We next verify hyperbolicity and the smooth dependence of the invariant
manifolds. In the profile coordinate $y$ (defined by $dy=V^{5/2}d\xi$), the
traveling-wave system for $(V,W)$, where $W=dV/dy=\eta$ by \eqref{eq:eta} and \eqref{eq:ydef}, is
\[
\frac{dV}{dy}=W,\qquad
\sigma\frac{dW}{dy}=-F(V;s(\mu))-\mu s(\mu)V^{3/2}W.
\]
At an equilibrium $(V_*,0)$, $F(V_*;s(\mu))=0$, the linearization has the
characteristic equation
\[
\lambda^2+\frac{\mu s(\mu)}{\sigma}V_*^{3/2}\lambda
+\frac{F'(V_*;s(\mu))}{\sigma}=0.
\]
For the left equilibrium $V_*=v_-$, the subsonic condition \eqref{eq:H1}
gives $F'(v_-;s_0)<0$; for the right equilibrium $V_*=v_+(\mu)$, continuity
of $F'$ and the convergence $v_+(\mu)\to v_+$, $s(\mu)\to s_0$ imply
$F'(v_+(\mu);s(\mu))<0$ for all sufficiently small $\mu$. In both cases the
product of the characteristic roots is $F'(V_*;s(\mu))/\sigma<0$, so the
equilibrium is a hyperbolic saddle with one positive and one negative root.
By the parameter-dependent stable and unstable manifold theorem, the unstable
manifold $W^u(v_-;\mu)$ and the stable manifold $W^s(v_+(\mu);\mu)$ are
one-dimensional curves depending smoothly on $\mu$. By Theorem~\ref{thm:persist}, for every $\mu\in(0,\mu_0)$ there exists a
unique heteroclinic connection from $(v_-,0)$ to $(v_+(\mu),0)$, and the
connection depends smoothly on $\mu$. Choose a cross-section
$\Sigma=\{V=\zeta\}$ with $\zeta\in(v_-,v_+)$, and denote by
$(\zeta,W_*(\mu))$ the intersection of the connection with $\Sigma$. Then
$W_*(\mu)$ is smooth in $\mu$. By the smooth dependence in
Theorem~\ref{thm:persist}, $W_*(\mu)$ extends continuously to $\mu=0$;
its limiting value is the cross-section height $W_*(0)$ of the
capillarity profile $V_0$, and $W_*(0)>0$ because $V_0$ lies on the branch
$W>0$.

It remains to establish the locally uniform convergence of the profiles. The
inviscid capillarity profile of
Theorem~\ref{thm:mu0} in the same profile coordinate is $(V_0,\eta_0)$. The $\mu=0$ limit of the
persistent orbit is a heteroclinic orbit of the Euler--Korteweg system
from $(v_-,0)$ to $(v_+,0)$: by the smooth dependence of $W^u(v_-;\mu)$ and
$W^s(v_+(\mu);\mu)$ on $\mu$, the limiting orbit lies on both
$W^u(v_-;0)$ and $W^s(v_+;0)$. By the uniqueness statement in
Theorem~\ref{thm:mu0}, this limit must coincide with $(V_0,\eta_0)$. By the
translation invariance of the traveling-wave ODE, we normalize both profiles
so that they cross $\Sigma$ at $y=0$; then
\[
V_\mu(0)=V_0(0)=\zeta,\qquad
W_\mu(0)=W_*(\mu)\to W_*(0)=\eta_0(0).
\]
Fix $L_y>0$ (arbitrary). Choose $\epsilon>0$ and $M>0$ so that the
limiting profile $(V_0,\eta_0)$ lies in the interior of
$K=[v_-,v_++\epsilon]\times[-M,M]$ for $|y|\le L_y$. This is possible because
$V_0<v_+$ on the finite interval and $\eta_0$ is bounded there. On $K$ the
vector fields are Lipschitz in $(V,W)$ with a constant $L>0$ independent
of $\mu$ for small $\mu$. Their difference at a common point $(V,W)\in K$
is
\[
\begin{pmatrix}0\\ -\frac{\mu s(\mu)}{\sigma}V^{3/2}W
-\frac1\sigma[F(V;s(\mu))-F(V;s_0)]\end{pmatrix},
\]
and both terms are $O(\mu)$ uniformly on $K$, because $s(\mu)-s_0=O(\mu)$
and $F$ is smooth; denote their $O(\mu)$ bound by $C\mu$.

Let $\tau_\mu^+>0$ be the first forward time at which $(V_\mu,W_\mu)$
leaves $K$, and let $\tau_\mu^->0$ be the first backward time at which it
leaves $K$; the Gronwall estimate applies on $(-\tau_\mu^-,\tau_\mu^+)$.
Since $V_\mu(0)=V_0(0)=\zeta$, the initial error in the
second component is $W_*(\mu)-W_*(0)$, and the $O(\mu)$ perturbation
estimate gives, for almost every $y\in(-\tau_\mu^-,\tau_\mu^+)$,
\[
\frac{d}{dy}\|(V_\mu(y),W_\mu(y))-(V_0(y),\eta_0(y))\|
\le L\|(V_\mu(y),W_\mu(y))-(V_0(y),\eta_0(y))\|+C\mu.
\]
For $y\ge0$, Gronwall's inequality applied to this forward differential
inequality gives the bound on $[0,\tau_\mu^+)$; for $y<0$, the same
Lipschitz estimate applied to the time-reversed equation, written in the
variable $-y$, gives the analogous bound on $(-\tau_\mu^-,0]$. Together
they yield
\[
\|(V_\mu(y),W_\mu(y))-(V_0(y),\eta_0(y))\|
\le C_{L_y}\bigl(|W_*(\mu)-W_*(0)|+\mu\bigr)e^{L|y|}.
\]
The right-hand side tends to zero uniformly for \(|y|\le L_y\). Since
$(V_0,\eta_0)$ stays a positive distance from the complement of $K$ on
\([-L_y,L_y]\), it follows that $\tau_\mu^\pm>L_y$ for all sufficiently small
$\mu$: if, say, $\tau_\mu^+\le L_y$, then at $y=\tau_\mu^+$ the $\mu$-orbit lies on
$\partial K$ and is separated from $(V_0,\eta_0)(\tau_\mu^+)$ by a positive
distance, while the Gronwall bound gives
$\|\delta(\tau_\mu^+)\|\le C_{L_y}(|W_*(\mu)-W_*(0)|+\mu)e^{LL_y}\to0$, a
contradiction; the backward case $\tau_\mu^-\le L_y$ is identical. Thus the
profiles remain in $K$ and the same bound holds on
\([-L_y,L_y]\).

It remains to pass from the profile coordinate $y$ to the spatial coordinate
$\xi$. On \(|y|\le L_y\), both $V_\mu$ and $V_0$ lie in the compact
interval $[v_-,v_++\epsilon]$, which lies strictly inside $(0,\infty)$
and is bounded away from zero, so there
exist constants $0<c_1<c_2<\infty$, independent of $\mu$, such that
$c_1\le dy_\mu/d\xi=V_\mu^{5/2}\le c_2$ and $c_1\le dy_0/d\xi=V_0^{5/2}\le c_2$. Define
\[
\xi_\mu(y):=\int_0^y V_\mu(y')^{-5/2}\,dy',\qquad
\xi_0(y):=\int_0^y V_0(y')^{-5/2}\,dy'.
\]
The uniform convergence $V_\mu\to V_0$ on $[-L_y,L_y]$ implies
$\xi_\mu\to\xi_0$ uniformly on the same interval. Moreover,
$d\xi_\mu/dy=V_\mu^{-5/2}\ge c_2^{-1}>0$ uniformly in $\mu$, so $\xi_\mu$ is
invertible with inverse $y_\mu(\xi)$ having uniformly bounded derivative. By
the standard inverse-function stability estimate, $y_\mu\to y_0$ uniformly
on every compact subset of $\xi_0([-L_y,L_y])$. Since $L_y$ is arbitrary and
$d\xi_\mu/dy\ge c_2^{-1}$ uniformly in $\mu$, every compact
$K\subset\mathbb R$ is contained in $\xi_\mu([-L_y,L_y])$ for all small
$\mu$ once $L_y>c_2\max_{K}|\xi|$. Hence
\[
V_\mu(\xi)=V_\mu(y_\mu(\xi))\longrightarrow V_0(y_0(\xi))=V_0(\xi)
\]
for every compact $K\subset\mathbb R$.

It remains to read off the endpoint decay rates and their decay-length scaling. By the characteristic
equation above, the eigenvalues converge as $\mu\to0^+$, because
$\mu s(\mu)\to0$ and $F'(v_\pm(\mu);s(\mu))\to F'(v_\pm;s_0)$:
\[
\lambda_-(\mu)\longrightarrow\sqrt{-\frac{F'(v_-;s_0)}{\sigma}},
\qquad
\lambda_+(\mu)\longrightarrow-\sqrt{-\frac{F'(v_+;s_0)}{\sigma}}.
\]
Since $dy_\mu/d\xi=V_\mu^{5/2}$ and $V_\mu(\xi)$ tends to $v_-$ on the left
and to $v_+(\mu)$ on the right, the spatial decay rates are
$\Lambda_-(\mu)=v_-^{5/2}|\lambda_-(\mu)|$ and
$\Lambda_+(\mu)=v_+(\mu)^{5/2}|\lambda_+(\mu)|$, hence
\[
\Lambda_\pm(\mu)\longrightarrow v_\pm^{5/2}\sqrt{-\frac{F'(v_\pm;s_0)}{\sigma}}.
\]
For each fixed $\sigma>0$, this gives the zero-viscosity limiting rate.
Its $\sigma^{-1/2}$ scaling shows that the reciprocal limiting exponential
decay length scales as $\sqrt{\sigma}$; this does not assert that the entire
transition region has that width. In particular, the limiting tails do not
shrink when $\mu\to0^+$ at fixed $\sigma>0$. Setting $\mu=0$ recovers the Euler--Korteweg equation
\eqref{eq:EK}, whose unique smooth heteroclinic traveling wave is
$V_0(\xi)$. This completes the proof of Theorem~\ref{thm:mu0limit}.
\end{proof}

\medskip
We now turn to the dual limit $\sigma\to0^+$ with $\mu>0$ fixed, where the
traveling-wave equation becomes first order. The undercompressive and
classical regimes are treated separately; in the classical regime the proof
uses a compact positively invariant region (Lemma~\ref{lem:sigma-star}) and
a graph comparison with the reduced $\sigma=0$ curve
(Lemma~\ref{lem:sigma-graph}), which we prove first.

\medskip
\begin{lemma}
\label{lem:sigma-star}
Under the hypotheses of Theorem~\ref{thm:sigma0limit}(ii), there exists
$\sigma_*\in(0,\sigma_1]$ such that for every $0<\sigma<\sigma_*$ the
positive unstable branch of $(v_-,0)$ converges to $(v_+,0)$, and the
resulting connection is strictly increasing. At $\sigma=0$, the reduced
first-order equation likewise has a strictly increasing connection from
$v_-$ to $v_+$. In both cases the endpoint decay lengths are of order $\mu s$ as $\sigma\to0^+$ for fixed data.
\end{lemma}

\begin{proof}
We construct a compact positively invariant region $D_*$; on each boundary
piece the vector field must point inward. Write
\[
\kappa(V):=\mu sV^{3/2},\qquad W_0(V):=-\frac{F(V;s)}{\kappa(V)},
\]
and set $W_{\max}:=\max_{v_-\le V\le v_+}W_0(V)$. By hypothesis $W_0>0$ on
$(v_-,v_+)$ and $W_0(v_\pm)=0$. Fix a constant $A>W_{\max}$. For small
$\delta>0$ put
\[
k:=\frac{A}{\delta},\qquad V_\delta:=v_+-\delta,
\]
and define the continuous upper boundary
\[
\overline W(V):=
\begin{cases}
A,&v_-\le V\le V_\delta,\\
k(v_+-V),&V_\delta\le V\le v_+.
\end{cases}
\]
The two expressions agree at $V_\delta$, where both equal $A$. Consider
\[
D_*:=\{(V,W):v_-\le V\le v_+,\ 0\le W\le\overline W(V)\}.
\]

On the horizontal part $W=A$, $V\le V_\delta$, we have
\[
\sigma\dot W=-F(V;s)-\kappa(V)A=\kappa(V)\bigl(W_0(V)-A\bigr)<0,
\]
because $W_0(V)\le W_{\max}<A$. Thus the vector field points strictly below
this part of the boundary. On the lower boundary $W=0$ and
$v_-<V<v_+$, $\sigma\dot W=-F(V;s)>0$, so the vector field points into
$D_*$. The remaining lower-boundary points $(v_-,0)$ and
$(v_+,0)$ are equilibria and require no strict inward inequality. On the
vertical segment $V=v_-$ with $0<W\le A$, one has $\dot V=W>0$, so the
vector field points into $D_*$. At $V=v_+$ the boundary shrinks to the
equilibrium corner.

It remains to check the sloping part $\overline W=k(v_+-V)$. Put $z=V-v_+<0$, so that $\overline W=-kz$. On $W=\overline W$,
\[
\begin{aligned}
\sigma\bigl(\dot W-\overline W'\,\dot V\bigr)
&=-F(V;s)+\mu sV^{3/2}kz-\sigma k^2z\\
&=z\biggl(-\frac{F(V;s)}z+\mu sV^{3/2}k-\sigma k^2\biggr).
\end{aligned}
\]
At $V=v_+$ the expression in parentheses is
\[
Q_0:=-F'(v_+;s)+\mu sv_+^{3/2}k-\sigma k^2.
\]
The quadratic $\sigma k^2-\mu sv_+^{3/2}k+F'(v_+;s)$ has two positive
roots $k_-(\sigma)<k_+(\sigma)$ in the overdamped regime, with
\[
k_-(\sigma)\to\frac{F'(v_+;s)}{\mu sv_+^{3/2}},\qquad
k_+(\sigma)\sim\frac{\mu sv_+^{3/2}}{\sigma}.
\]
Since $k=A/\delta$ is fixed once $\delta$ is fixed, we choose $\delta$
first, with $\delta<A\mu sv_+^{3/2}/F'(v_+;s)$, and then take $\sigma$
small enough that $k_-(\sigma)<k<k_+(\sigma)$; this two-step choice is
used consistently below. The first inequality holds for small $\delta$
because $k_-(\sigma)\to F'/(\mu sv_+^{3/2})$. The
quadratic is then negative, and hence $Q_0>0$. Moreover, on the sloping
segment the difference between the parenthesized expression and $Q_0$ is
\[
-\frac{F(V;s)}z+F'(v_+;s)
+\mu sk\bigl(V^{3/2}-v_+^{3/2}\bigr)
=O(\delta)+O(k\delta)=O(\delta)+O(A).
\]
After choosing $\delta$ small and then $\sigma$ small, the positive
term $Q_0$, of order $k$, dominates this remainder: for small $\sigma$
one has $Q_0\ge\frac12\mu sv_+^{3/2}k$, while the remainder is at most
$C(\delta+A)$, and $\frac12\mu sv_+^{3/2}A/\delta>C(A+\delta)$ once
$\delta$ is small. Since $z<0$, the
vector field therefore points strictly below the sloping boundary. At
the corner $V=V_\delta$, both one-sided boundary inequalities point into
the same region. Consequently $D_*$ is positively invariant.

The positive unstable branch of the saddle $(v_-,0)$ enters the interior
of $D_*$: near $v_-$ it has $W>0$, $V>v_-$, and $W<A$. It must
therefore remain in $D_*$, with $W>0$ and $\dot V=W>0$ for every
finite time. In particular, $V$ is strictly increasing and bounded by
$v_+$. Its $\omega$-limit set is a nonempty compact invariant subset of
$D_*$ on which $V$ is constant; hence it consists of an
equilibrium. There is no equilibrium with $v_-<V<v_+$, and the branch
cannot return to $(v_-,0)$ in forward time. The only possible limit is
therefore $(v_+,0)$. This proves existence and strict monotonicity for
all sufficiently small $\sigma>0$.

At the vapor endpoint the fast stable eigendirection has a $(V,W)$-graph
slope of magnitude asymptotic to $\mu s v_+^{3/2}/\sigma$, while the
connecting orbit lies below the sloping boundary of $D_*$, whose slope
$-k$ has fixed magnitude and satisfies $k<k_+(\sigma)$; the orbit
therefore approaches along the slow stable direction. At the liquid
endpoint only one positive eigenvalue occurs, so no selection is needed.
Linearizing at the two end states gives the spatial decay rates
\[
\Lambda_-(\sigma)=-\frac{v_-F'(v_-;s)}{\mu s}+O(\sigma),\qquad
\Lambda_+(\sigma)=\frac{v_+F'(v_+;s)}{\mu s}+O(\sigma),
\]
so the characteristic decay lengths $1/\Lambda_\pm$ are $O(\mu s)$
uniformly for small $\sigma$, and the same estimate holds at $\sigma=0$ for the reduced
first-order equation. Together with the reduced connection at $\sigma=0$,
this proves the lemma.
\end{proof}

\medskip
It remains to compare the small-$\sigma$ connecting profile with the
reduced profile at $\sigma=0$. Since $V$ is strictly increasing, write the
connecting orbit as a graph $W=h_\sigma(V)$ and the reduced orbit as
$W_0(V)=-F(V;s)/\kappa(V)$, with $\kappa(V)=\mu sV^{3/2}$. Set
\[
\kappa_*=\min_{v_-\le V\le v_+}\kappa(V)>0,\qquad
M=\max_{v_-\le V\le v_+}|W_0'(V)|,
\]
and use the upper bound $A$ from the construction above. Each profile is
normalized so that the midpoint $V=(v_-+v_+)/2$ lies at the origin.

\begin{lemma}
\label{lem:sigma-graph}
Under the hypotheses of Lemma~\ref{lem:sigma-star}, the connecting graph satisfies, on the whole interval $v_-\le V\le v_+$,
\begin{equation}
|h_\sigma(V)-W_0(V)|\le\frac{\sigma MA}{\kappa_*}.
\label{eq:sigma-graph-bound}
\end{equation}
After the midpoint normalization, the profiles $V_\mu^{(\sigma)}$ and $V_\mu^{(0)}$ moreover satisfy, on every compact interval $K\subset\mathbb R$,
\[
\|V_\mu^{(\sigma)}-V_\mu^{(0)}\|_{C^1(K)}\le C_K\sigma.
\]
The constants depend only on the fixed $\mu,s$ and the end states and are not uniform as $\mu\to0$.
\end{lemma}

\begin{proof}
Set $Z=W-W_0(V)$ along the connecting orbit. The traveling-wave equation
gives
\[
\sigma\dot Z=-\kappa(V)Z-\sigma W_0'(V)W.
\]
Since $0<W\le A$, variation of constants yields, for $y\ge y_0$,
\[
|Z(y)|\le e^{-\kappa_*(y-y_0)/\sigma}|Z(y_0)|
+\frac{\sigma MA}{\kappa_*}.
\]
At the left saddle $(v_-,0)$ both $W$ and $W_0$ vanish with finite slopes,
so $Z(y_0)$ is bounded as $y_0\to-\infty$; the exponential factor then
makes the first term tend to zero, and \eqref{eq:sigma-graph-bound}
follows.
Choose a compact interval $J\subset(v_-,v_+)$ containing $(v_-+v_+)/2$ in its
interior. Then $W_0\ge c_J>0$ on $J$, and the graph bound gives
$h_\sigma\ge c_J/2$ for small $\sigma$. Define on $J$
\begin{equation}
\Xi_\sigma(V):=\int_{(v_-+v_+)/2}^V\frac{dr}{r^{5/2}h_\sigma(r)},
\qquad
\Xi_0(V):=\int_{(v_-+v_+)/2}^V\frac{dr}{r^{5/2}W_0(r)}.
\end{equation}
Both functions are strictly increasing, and
$\Xi_\sigma-\Xi_0=O(\sigma)$ uniformly on $J$. On any common compact
spatial interval in their ranges, the mean value theorem applied to
$\Xi_0^{-1}$ therefore gives uniform $O(\sigma)$ convergence of the
midpoint-normalized inverse profiles. Enlarging $J$ covers any prescribed
compact $K\subset\mathbb R$ for all sufficiently small $\sigma$.
Finally,
\[
(V_\mu^{(\sigma)})'=V_\mu^{(\sigma)\,5/2}h_\sigma(V_\mu^{(\sigma)}),
\qquad
(V_\mu^{(0)})'=V_\mu^{(0)\,5/2}W_0(V_\mu^{(0)}),
\]
so uniform convergence and the graph bound yield the $C^1(K)$ estimate.
\end{proof}

\medskip
With the small-capillarity connecting profiles and their quantitative convergence to the reduced profile now established, we turn to the proof of the limiting theorem.
\begin{proof}[\textbf{Proof of Theorem~\ref{thm:sigma0limit}}]
We begin with the undercompressive case. The intermediate equilibrium
$(v_c,0)$ is a focus if and only if the underdamped condition
\[
(\mu s)^2v_c^3<4\sigma F'(v_c;s)
\]
holds. With $\mu>0$, $s>0$, $v_c>0$, and
$F'(v_c;s)=s^2+p'(v_c)>0$ fixed, the left-hand side is a positive
constant while the right-hand side tends to zero as $\sigma\to0^+$.
Thus there exists
$\sigma_0=(\mu s)^2v_c^3/[4F'(v_c;s)]>0$ such that for
$\sigma<\sigma_0$ the inequality is reversed; the eigenvalues change
from a complex conjugate pair to two negative real numbers, and
$(v_c,0)$ becomes a stable node. On $(v_c,v_+)$, an orbit that meets the axis $\{\eta_\mu=0\}$ has
$\eta_\mu$ changing from positive to negative, crossing from the upper
half-plane to the lower half-plane, and, on the first excursion across $(v_c,v_+)$, it cannot cross back, as shown in
the proof of Theorem~\ref{thm:cross}; in particular, an orbit lying
below this axis inside $(v_c,v_+)$ cannot cross it upward there again. The unstable branch
therefore either turns, is captured by the node $(v_c,0)$, or reaches the
target level $v_+$ on its first target passage. Passage beyond $v_+$ and
other nonmonotone alternatives that overshoot the target are not classified
by the local node criterion. The energy argument below excludes a
$v_-\to v_+$ connection whenever $\Phi(v_+;s)\ge0$.

At $\sigma=0$, system~\eqref{eq:NSK} reduces to the purely viscous
Navier--Stokes equations. For a traveling wave, the mass equation gives
$u=-sV_\mu+C$; substituting into the momentum equation and integrating once
from $-\infty$ to $\xi$, using $V_\mu'(-\infty)=0$ and
$V_\mu(-\infty)=v_-$, yields
\[
F(V_\mu;s)=-\frac{\mu s}{V_\mu}V_\mu',
\qquad\text{that is,}\qquad
V_\mu'=-\frac{V_\mu}{\mu s}F(V_\mu;s).
\]
By the subsonic conditions, $F'(v_-;s)<0$ and $F'(v_+;s)<0$, so $F<0$
immediately to the right of $v_-$ and $F>0$ immediately to the left of $v_+$;
since $v_c$ is the only root of $F(\cdot;s)$ in $(v_-,v_+)$, these signs
persist, and $F(v;s)<0$ on $(v_-,v_c)$ while $F(v;s)>0$ on $(v_c,v_+)$.
Hence
\[
V_\mu'=-\frac{V_\mu}{\mu s}F(V_\mu;s)
\begin{cases}
>0,&V_\mu\in(v_-,v_c),\\
=0,&V_\mu=v_c,\\
<0,&V_\mu\in(v_c,v_+).
\end{cases}
\]
For the first-order equation $V_\mu'=f(V_\mu)$ with
$f(V):=-VF(V;s)/(\mu s)$, the point $v_c$ is an equilibrium and
$f'(v_c)=-v_cF'(v_c;s)/(\mu s)<0$, so $v_c$ is asymptotically stable.
Since $f>0$ on $(v_-,v_c)$, the solution starting from $v_-$ is strictly
increasing and confined to $(v_-,v_c)$; it satisfies
$\lim_{\xi\to+\infty}V_\mu(\xi)=v_c$ and never reaches $v_+>v_c$.
Hence at $\sigma=0$ no phase-transition traveling wave exists. For any
$\sigma>0$, the energy identity gives a necessary condition: along a
connecting orbit in the $\xi$-coordinate,
$H=\eta^2/2+\Phi(V;s)/\sigma$ satisfies
$\frac{dH}{d\xi}=-\frac{\mu s}{\sigma}V^{4}\eta^2\le0$, strictly decreasing
wherever $\eta\neq0$, and $H(v_-,0)=0$. Thus $\Phi(v_+;s)\le0$. Equality
is also impossible: it would force the initial and final energies to be
equal, so $H$ would be constant along the connection, forcing $\eta\equiv0$
and hence $V\equiv v_-$, a contradiction. Therefore a nonconstant
connection requires $\Phi(v_+;s)<0$, and no connection exists when
$\Phi(v_+;s)\ge0$.

We now turn to the classical case, in which $F(v;s)$ has no zero in
$(v_-,v_+)$. The hypotheses give $F'(v_-;s)<0$, $F'(v_+;s)>0$, and
$F(v;s)<0$ throughout $(v_-,v_+)$ (in contrast to the undercompressive
case, where $F'(v_+;s)<0$). At $\sigma=0$ the first-order equation gives
$V_\mu'=-V_\mu F(V_\mu;s)/(\mu s)>0$. Since the autonomous scalar vector
field is smooth and $v_-$ admits a single unstable outgoing direction, the
connecting solution from $v_-$ to $v_+$ is unique up to spatial translation;
it increases monotonically from $v_-$ to $v_+$. Linearizing near $v_+$ gives
\[
|V_\mu-v_+|\sim C\exp\Bigl(-\frac{v_+F'(v_+;s)}{\mu s}\,\xi\Bigr),
\]
and the vapor-end decay length is $O(\mu s)$ for the fixed data.

Linearizing \eqref{eq:2Dsystem} at $(v_+,0)$ gives the characteristic equation
\[
\lambda^2+\frac{\mu s\,v_+^{3/2}}{\sigma}\lambda+\frac{F'(v_+;s)}{\sigma}=0.
\]
Its discriminant is nonnegative precisely when
\[
\sigma\le\frac{(\mu s)^2v_+^3}{4F'(v_+;s)}=\sigma_1.
\]
Hence, for $0<\sigma\le\sigma_1$, the two eigenvalues are real and negative: the vapor end state is a stable node. The exterior assumption $F(v;s)>0$ for $v>v_+$ is not used by the
invariant-region argument on $[v_-,v_+]$; it is needed in
Theorem~\ref{thm:classical-limits} to guarantee the turning point
$V_t>v_+$. Lemma~\ref{lem:sigma-star}, whose boundary argument uses only the signs on
$[v_-,v_+]$, provides
$\sigma_*\in(0,\sigma_1]$ such that, for every $0<\sigma<\sigma_*$, the
positive unstable branch of $(v_-,0)$ remains in the compact positively
invariant region constructed there and converges to $(v_+,0)$ from below. This
proves existence and strict monotonicity on the small-capillarity range;
no assertion is made here for the whole interval
$0<\sigma\le\sigma_1$.

By the invariant-region argument in Lemma~\ref{lem:sigma-star}, the
connection approaches $v_+$ along the slow stable direction, so
\[
\Lambda_+=\frac{v_+F'(v_+;s)}{\mu s}+O(\sigma),
\]
i.e.\ the decay length is $O(\mu s)$ for small $\sigma$; together with
the left-endpoint rate this proves the tail estimate for every
$0\le\sigma<\sigma_*$. The $C^1_{\mathrm{loc}}$ convergence to the reduced
layer, with an $O(\sigma)$ estimate on each compact interval, follows from
Lemma~\ref{lem:sigma-graph}. For $\sigma>\sigma_1$ the eigenvalues at
$v_+$ are a complex conjugate pair with negative real part; any existing
connection approaching $(v_+,0)$ must therefore oscillate near that focus.
No existence or monotonicity assertion is made in this parameter range.
This completes the proof.
\end{proof}

\medskip
The proof below treats the undercompressive sharp-interface limit and the
classical noncommutation of the two-parameter family separately.

\begin{proof}[\textbf{Proof of Theorem~\ref{thm:under-forward}}]
For each fixed $\sigma>0$,
Theorem~\ref{thm:mu0limit} gives locally uniform convergence of the
persistent profiles to the inviscid reference profile
$V_0^{(\sigma)}$, with data $(v_-,v_+,s_0)$. Writing
$A(s):=\Phi(v_+(s);s)$, the energy identity gives
$A(s(\mu,\sigma))=-\mu s(\mu,\sigma)\mathcal I(V_\mu^{(\sigma)})$ for the
moving positive-viscosity data; equal area holds only at $\mu=0$.
On the zero-energy reference branch, $H=0$ gives
\[
\eta=\frac{1}{\sqrt\sigma}\sqrt{-2\Phi(V;s)}.
\]
In the $\xi$-coordinate $V'=V^{5/2}\eta$, hence
\[
\frac{dV}{V^{5/2}\sqrt{-2\Phi(V;s)}}=\frac{d\xi}{\sqrt\sigma}.
\]
The left-hand side does not depend on $\sigma$. After the midpoint normalization fixes the integration constant, the profile at $\sigma$ is therefore a horizontally rescaled copy of the profile at $\sigma=1$:
\[
V_0^{(\sigma)}(\xi)=V_0^{(1)}(\xi/\sqrt\sigma).
\]
For every fixed $\xi<0$, $\xi/\sqrt\sigma\to-\infty$ and $V_0^{(1)}(\xi/\sqrt\sigma)\to v_-$ as $\sigma\to0^+$; for $\xi>0$ the limit is $v_+$. At $\xi=0$, the midpoint normalization gives $V_0^{(\sigma)}(0)=(v_-+v_+)/2=V_{\mathrm{step}}(0)$ for every $\sigma>0$. Thus $V_0^{(\sigma)}$ converges pointwise to $V_{\mathrm{step}}$ on all of $\mathbb R$. The same rescaling makes the endpoint decay rates proportional to $\sigma^{-1/2}$ and the decay length $O(\sqrt\sigma)$. To compute the global $L^q$ norm, note that $V_{\mathrm{step}}(\xi)=V_{\mathrm{step}}(\xi/\sqrt\sigma)$, hence
\[
V_0^{(\sigma)}(\xi)-V_{\mathrm{step}}(\xi)
=\bigl(V_0^{(1)}-V_{\mathrm{step}}\bigr)(\xi/\sqrt\sigma).
\]
The change of variables $\zeta=\xi/\sqrt\sigma$, for which $d\xi=\sqrt\sigma\,d\zeta$, gives
\[
\|V_0^{(\sigma)}-V_{\mathrm{step}}\|_{L^q}^q
=\sqrt\sigma\,\|V_0^{(1)}-V_{\mathrm{step}}\|_{L^q}^q,
\]
and therefore
\[
\|V_0^{(\sigma)}-V_{\mathrm{step}}\|_{L^q}
=\sigma^{1/(2q)}\|V_0^{(1)}-V_{\mathrm{step}}\|_{L^q}.
\]
The profile $V_0^{(1)}$ approaches $v_-$ and $v_+$ exponentially at the two ends, so the norm on the right is finite and the global $L^q$ error tends to zero as $\sigma\to0^+$. Boundedness and pointwise convergence also give the stated $L^q_{\mathrm{loc}}$ convergence. This completes the proof of Theorem~\ref{thm:under-forward}.
\end{proof}

\begin{proof}[\textbf{Proof of Proposition~\ref{prop:fixed-data}}]
At $\sigma=0$ the equation is
\[
V'=-\frac{VF(V;s_0)}{\mu s_0}.
\]
By Theorem~\ref{thm:sigma0limit}(i), the solution leaving $v_-$ is attracted to the intermediate equilibrium $v_c$ and therefore cannot reach $v_+$.
\end{proof}

\medskip
We now turn to the classical case of Theorem~\ref{thm:classical-limits}, for which the two iterated limits do not commute: their order changes the limiting profile.
\begin{proof}[\textbf{Proof of Theorem~\ref{thm:classical-limits}}]
Since $\Phi(v_-;s)=0$, $\Phi(\cdot;s)$ decreases on $(v_-,v_+)$ and then increases to
$+\infty$, there is a unique $V_t>v_+$ with $\Phi(V_t;s)=0$ and
$\Phi(\cdot;s)<0$ on $(v_-,V_t)$. At the left saddle $(v_-,0)$, $\Phi(v_-;s)=0$ and hence $H=0$. Along the positive unstable branch,
\[
\frac{dH}{dy}=-\frac{\mu s}{\sigma}V^{3/2}\eta^2<0
\]
whenever $\eta\ne0$, so the energy is strictly negative once the branch leaves the saddle. Because both $v_-$ and $V_t$ are zeros of $\Phi$, reaching either point would give $H=\eta^2/2\ge0$, contradicting $H<0$; hence $v_-<V<V_t$. The inequality $H<0$ also gives
\[
\eta^2\le-\frac{2}{\sigma}\min_{V\in[v_-,V_t]}\Phi(V;s).
\]
These two bounds keep the point $(V,\eta)$ in a fixed compact set and prevent it from escaping in finite time, so the solution exists for all forward times. By the LaSalle invariance principle~\cite{guckenheimerholmes1983}, its
$\omega$-limit is contained in the set where $\eta=0$ and $F(V;s)=0$, and $H$ is constant on this limit set. After any finite time $y_0$, the strict decrease of $H$ gives $H(y)\le H(y_0)<0$ for all $y\ge y_0$; the constant value of $H$ on the $\omega$-limit set is therefore negative, which excludes the left equilibrium $(v_-,0)$, where $H=0$. Since $v_+$ is the only other equilibrium in $[v_-,V_t]$, the branch converges to $(v_+,0)$. Oscillation near a focal right
endpoint is allowed. Moreover, the first turn cannot occur in
$(v_-,v_+)$, because $\sigma\dot\eta=-F>0$ on the axis there. Hence, while the profile is increasing, its first passage through $(v_-+v_+)/2$ is transverse and provides the common normalization $V(0)=(v_-+v_+)/2$, $V'(0)>0$.

We first take $\sigma\to0$ with $\mu>0$ fixed.
Lemma~\ref{lem:sigma-star} makes the outgoing connection monotone for
small $\sigma$, and Lemma~\ref{lem:sigma-graph} gives $C^1_{\mathrm{loc}}$
convergence to the reduced viscous layer $V_\mu^{(0)}$. Its equation and
midpoint normalization yield the exact scaling
\[
V_\mu^{(0)}(\xi)=P\Bigl(\frac{\xi}{\mu s}\Bigr),\qquad
P'=-PF(P),\qquad P(0)=(v_-+v_+)/2,\qquad P(\pm\infty)=v_\pm.
\]
Sending $\mu\to0$ therefore gives $V_{\mathrm{step}}$ pointwise for $\xi\ne0$; at $\xi=0$, the value remains $(v_-+v_+)/2=V_{\mathrm{step}}(0)$ by the normalization. Every profile takes values in the fixed interval $[v_-,v_+]$. On any compact set $K$, the quantity $|V_\mu^{(0)}-V_{\mathrm{step}}|^q$ is therefore bounded by a constant, which is integrable on $K$ because $K$ has finite measure. The dominated convergence theorem applied to this quantity gives convergence in $L^q(K)$; as $K$ is arbitrary, the convergence holds in $L^q_{\mathrm{loc}}$ for every $1\le q<\infty$.

We next take $\mu\to0$ with $\sigma>0$ fixed. The left saddle
and its local positive unstable branch depend smoothly on $\mu$. Its
first intersection with $V=(v_-+v_+)/2$ approaches the Hamiltonian zero-energy
intersection, whose height is $\sqrt{-2\Phi((v_-+v_+)/2;s)/\sigma}>0$. The
family is uniformly bounded in $[v_-,V_t]\times[-M,M]$; since the vector field is bounded on this compact set, the trajectories have a uniform
Lipschitz bound on each compact $y$-interval, and Arzel\`a--Ascoli therefore
gives a convergent subsequence, and the energy identity identifies its
limit as the zero-energy homoclinic. Every such subsequential limit has the
same midpoint data and hence coincides with the unique zero-energy homoclinic
orbit. The limit is therefore independent of the chosen subsequence, so the
whole family converges. With the phase fixed by this intersection,
continuous dependence and the Gronwall estimate
used in the proof of Theorem~\ref{thm:mu0limit} give uniform convergence
of $(V,\eta)$ on every bounded $y$-interval. The uniformly nondegenerate
coordinate change $dy=V^{5/2}d\xi$, with the same inverse-function estimate as
in that proof, transfers this convergence to every compact $\xi$-interval.
Since $V'=V^{5/2}\eta$, the first derivatives converge as well; hence the
convergence to the zero-energy profile $Q_\sigma$ holds in $C^1(K)$ for every
compact $K\subset\mathbb R$. This profile leaves $v_-$, rises to $V_t$, turns there since
$F(V_t)>0$, and returns to $v_-$; it is homoclinic, not a heteroclinic
connection to $v_+$. In particular, the local limit exists but loses the
positive-viscosity right end state.

It remains to send $\sigma\to0$ in this homoclinic profile. At zero viscosity, the
spatial energy identity is
\[
(Q_\sigma')^2=-\frac{2}{\sigma}Q_\sigma^5\Phi(Q_\sigma;s).
\]
With the same normalization, it follows that
$Q_\sigma(\xi)=Q_1(\xi/\sqrt\sigma)$. Since
$Q_1(\pm\infty)=v_-$, sending $\sigma\to0$ gives $v_-$ at every
$\xi\ne0$ and retains $(v_-+v_+)/2$ at $\xi=0$. All profiles take values in $[v_-,V_t]$, so on each compact set the $q$-th power of the difference from the pointwise limit is bounded by an integrable constant. The dominated convergence theorem again gives the stated $L^q_{\mathrm{loc}}$ limits. The two iterated limits are therefore different. This completes the proof of Theorem~\ref{thm:classical-limits}.
\end{proof}

\section*{Funding}
Yazhou Chen acknowledges support from National Natural Science Foundation of China (NSFC) (Nos. 12471207 and 12371434).\\
Boqiang L\"u acknowledges support from National Natural Science Foundation of China (NSFC) (No. 12371219), and the Double-Thousand Plan of Jiangxi Province (No. jxsq2023201115).\\
Xiaoding Shi acknowledges support from Beijing Natural Science Foundation (No. 1252004).\\
Xiaoping Wang acknowledges support from National Natural Science Foundation of China (NSFC) (No. 12271461), the Key Program of NSFC (No. 12131010), the University Development Fund from The Chinese University of Hong Kong, Shenzhen (UDF01002028), and Hetao Shenzhen-Hong Kong Science and Technology Innovation Cooperation Zone Project (No. HZQSWS-KCCYB-2024016).

\section*{Conflict of Interest}
The authors declare that they have no conflict of interest.

\section*{Data Availability}
Not applicable.

\section*{Ethics Approval}
Not applicable.

\section*{References}
\renewcommand{\refname}{}

\end{document}